\documentclass[final,onefignum,onetabnum]{siamart251216}
\usepackage{amssymb,mathtools,booktabs,array,tabularx,graphicx,microtype}
\usepackage{enumitem,needspace,placeins,adjustbox,xurl}
\usepackage{tikz,pgfplots}
\usetikzlibrary{arrows.meta,calc,positioning}
\pgfplotsset{compat=1.18}
\newsavebox{\tubeimage}
\definecolor{ink}{HTML}{14344B}
\definecolor{sea}{HTML}{00756E}
\definecolor{ochre}{HTML}{B44923}
\definecolor{blue}{HTML}{2D659F}
\definecolor{slate}{HTML}{4B6274}
\definecolor{mist}{HTML}{EAF4F3}
\newcommand{\eps}{\varepsilon}
\newcommand{\R}{\mathbb R}
\newcommand{\dd}{\,\mathrm d}
\newcommand{\tr}{\mathsf T}
\newcommand{\Span}{\operatorname{span}}
\newcommand{\GG}{\mathcal G}
\newcommand{\HH}{\mathcal H}
\newcommand{\WW}{\mathcal W}
\newcommand{\QQ}{\mathcal Q}
\newcommand{\BB}{\mathcal B}
\newcommand{\TT}{\mathcal T}
\newcommand{\EE}[2]{#1\times 10^{#2}}
\pgfplotsset{panel/.style={width=.448\linewidth,height=5.7cm,tick align=outside,
 axis line style={ink!65},tick label style={font=\scriptsize},label style={font=\small},
 grid=major,major grid style={slate!16},legend style={font=\scriptsize,draw=none,fill=white,inner sep=2pt},
 every axis plot/.append style={line width=1.05pt,mark size=1.7pt}}}
\newcommand{\calS}{\mathcal S}
\newcommand{\calP}{\mathcal P}

\headers{Flux-oriented micro--macro neural Galerkin methods}{C. Cui}
\title{Flux-Oriented Micro--Macro Neural Galerkin Methods for Strongly Anisotropic Diffusion}
\author{Chen Cui\thanks{Yau Mathematical Sciences Center, Tsinghua University, Beijing 100084, China\newline (\email{chencui@mail.tsinghua.edu.cn}).
}}
\hypersetup{pdftitle={Flux-Oriented Micro--Macro Neural Galerkin Methods for Strongly Anisotropic Diffusion},
pdfauthor={Chen Cui},pdfsubject={Approximation and preconditioning for anisotropic diffusion},
pdfkeywords={parallel heat flux, micro--macro decomposition, neural Galerkin method, local enrichment}}
\begin{document}
\maketitle

\begin{abstract}
In strongly anisotropic diffusion, energy estimates for the temperature do not uniformly control the scaled parallel flux error.
Even a small global flux error can mask large local errors near walls or concentrated heat sources.
We develop a flux-oriented micro--macro neural Galerkin method in field-line coordinates.
First, we decompose the parallel flux error orthogonally into microscopic approximation and transverse error transfer, quantify the persistent near-wall error caused by a shared layer profile, and characterize how transverse source approximation limits the flux difference between equal-power heating profiles.
Second, guided by these estimates, we construct geometry-adapted wall modes and residual-driven nonseparable neural basis functions, while reusing background operators through dimensionwise quadrature and cross moments.
Third, we show that the microscopic transverse gradient orthogonal to macroscopic gradients controls both error transfer and the transverse energy of the Schur complement, yielding a projected preconditioner with spectral bounds independent of anisotropy and discretization size.
Numerical tests confirm substantial gains in near-wall and interior flux accuracy and reduced total cost at a prescribed accuracy for a curved heating band.
\end{abstract}


\section{Introduction}\label{sec:intro}

Strongly anisotropic diffusion arises in subsurface transport, geophysics, and plasma physics.
A particularly demanding example is heat conduction in magnetically confined plasmas, where the thermal diffusivity $\chi_\parallel$ along magnetic field lines exceeds the transverse diffusivity $\chi_\perp$ by several orders of magnitude and even small directional errors can distort estimates of cross-field heat loss \cite{gunter,meier,wimmeropen}.
Let $b$ be the unit magnetic field direction, $P=bb^\tr$ the orthogonal projection onto $b$, and $I$ the identity.
For constant diffusivities and unit volumetric heat capacity, the steady temperature rise $u^\eps$ above a constant wall temperature satisfies the singularly perturbed elliptic problem
\[
 -\nabla\cdot\bigl[(I-P+\eps^{-1}P)\nabla u^\eps\bigr]=f_\eps
 \quad\text{in }\Omega,\qquad
 0<\eps=\chi_\perp/\chi_\parallel\ll1,
\]
where $\Omega$ is the plasma domain and $f_\eps$ is the volumetric heating rate divided by $\chi_\perp$.
We write $D=b\cdot\nabla$ for the parallel derivative and $\nabla_\perp=(I-P)\nabla$ for the transverse gradient.
This equation presents three coupled difficulties.
First, as $\eps\downarrow0$ the dominant operator degenerates onto the infinite-dimensional kernel of $D$.
Discretizations that fail to represent this kernel can suffer from numerical locking \cite{locking} and cross-field pollution, which has motivated field-aligned meshes, high-order schemes, and stabilized or mixed discretizations \cite{chaconheat,gunter,wimmeropen,wimmersupg}.
At the same time, $O(\eps)$ errors in $Du^\eps$ induce $O(1)$ errors in the scaled parallel flux $p=\eps^{-1}Du^\eps$.
Second, thin $O(\sqrt\eps)$ wall layers and concentrated interior heat sources introduce sharp spatial scales, so global accuracy in temperature, or even in the parallel flux, can mask large local errors.
Third, strong anisotropy can make the discrete system severely ill-conditioned and costly to solve \cite{green,wimmeropen}.

An open magnetic flux tube with insulated ends and an isothermal lateral wall illustrates the first difficulty.
When two heating profiles heat opposite ends of the tube while depositing equal power along each bundle of field lines (\Cref{fig:tubesources}), the two steady temperatures approach the same limit as $\eps\downarrow0$ at fixed $\chi_\perp$.
Yet the difference in the physical parallel heat flux $Q_\parallel=-\chi_\perp p$ converges in $L^2(\Omega)$ to a nonzero function.
Accurate heat fluxes therefore require resolving a temperature difference that vanishes in the limit.
Asymptotic-preserving methods address this singular limit directly.
Micro--macro schemes exploit the kernel structure by decomposing the temperature into a function constant along field lines and a scaled fluctuation \cite{average,degond}.
Their numerical analysis is developed in \cite{lozinski}, and a broader survey of asymptotic preservation is given in \cite{jinAP}.
Related approaches use two-field iteration and integration along field lines \cite{twofield,tang}, while accuracy pollution and recovery of the scaled parallel gradient are examined in \cite{accuracy}.
We denote by $(\cdot,\cdot)$ and $\|\cdot\|$ the $L^2(\Omega)$ inner product and norm of scalar or vector fields.
For a conforming approximation $u_N$ with $N$ degrees of freedom and $p_N=\eps^{-1}Du_N$, the energy norm of the temperature error $e=u^\eps-u_N$ satisfies
\[
 \|e\|_\eps^2
 =\|\nabla_\perp e\|^2+\eps^{-1}\|De\|^2
 =\|\nabla_\perp e\|^2+\eps\|p-p_N\|^2 .
\]
An energy estimate alone therefore gives progressively less control of the parallel flux as anisotropy increases.

Even global convergence of the parallel flux can conceal a persistent error near a wall.
In a straight field on the unit square, the boundary layer expansion \cite{linzhou} gives the decay length $\sqrt\eps/(j\pi)$ for the $j$th longitudinal mode, $j\ge1$.
For fixed $j$, a pointwise error of order one confined to this layer contributes only $O(\eps^{1/4})$ to the global $L^2$ error.
Anisotropic elements and local mesh refinement increase resolution in thin regions \cite{narski,vogl}.
Enriched spectral spaces and neural networks can incorporate a known layer profile directly \cite{chekrounLayer,jungLayer}.
How much error remains if several modes share one profile, and which part of the discrete space should be enlarged to remove it?

For a source concentrated along a narrow oblique or curved band, tensor product refinement introduces many degrees of freedom far from the band.
Neural network function classes offer a flexible alternative for PDE discretization \cite{heReLU,xuFNM} in which the positions, orientations, and scales of trial functions can adapt to local features \cite{greif}.
Once the hidden parameters are fixed, Galerkin projection of a linear PDE yields a linear system for the output coefficients \cite{maoLNN}.
Effective linearized neural Galerkin methods must address three computational challenges.
They must construct a compact basis that resolves the quantity of interest, assemble or apply the Galerkin operator efficiently, and solve the resulting linear system robustly.
Basis construction strategies include variational optimization \cite{bao2026projected}, random sampling \cite{huWuInterface,mei,shang}, greedy selection \cite{siegelgreedy}, and enrichment guided by error estimates \cite{ainsworth,ainsworthExtended} or residuals \cite{yangAdaptive}.
For anisotropic diffusion, micro--macro relations have also been incorporated into a neural loss \cite{apfos}.
When the target is the parallel flux, the source of the error guides the choice between enriching the macroscopic space, the microscopic space, or both.

Local enrichment also complicates assembly and preconditioning.
Neural functions fitted to curved bands generally couple the transverse coordinates, so entrywise quadrature can offset the savings from fewer unknowns.
Near dependence among basis functions can exacerbate ill-conditioning due to anisotropy.
Overlapping Schwarz methods have been developed for randomized neural networks \cite{shangSchwarz}.
Preconditioners for anisotropic diffusion use Schur complements \cite{block}, multigrid for transport subproblems \cite{wimmeropen}, hybrid iterations \cite{cuiFourier,cuiHybrid,wangRichardson}, or multiscale coarse spaces \cite{vasilyeva}.
Even one new macroscopic function can change the projection onto macroscopic gradients and hence every entry of the microscopic Schur complement.
How can we update the preconditioner while reusing the background solver?

\Needspace{4\baselineskip}
In this paper, we develop a flux-oriented micro--macro neural Galerkin method for strongly anisotropic diffusion in field-line coordinates.
The key observation is that the same orthogonal projection onto macroscopic gradients underlies both the analysis of the parallel flux error and the construction of a robust preconditioner.
Given field-line labels, we construct a conforming Galerkin space $\HH\oplus\WW$, where the macroscopic space $\HH$ consists of functions constant along field lines and the parallel derivative $D$ is injective on the microscopic space $\WW$.
We write $u_N=g_N+\eps w_N$ with $(g_N,w_N)\in\HH\times\WW$, so that $p_N=Dw_N$.
Let $P_{\HH}$ denote the $L^2$ orthogonal projection onto $\nabla_\perp\HH$ and $S_\eps$ the Schur complement obtained by eliminating $g_N$.
For $w\in\WW$ with coefficient vector $\mathbf w$, Galerkin orthogonality and macroscopic elimination under exact integration yield, respectively,
\[
 \begin{aligned}
 (p_N-p,Dw)&=(\nabla_\perp(u^\eps-u_N),(I-P_{\HH})\nabla_\perp w),\\
 \mathbf w^\tr S_\eps\mathbf w
   &=\|Dw\|^2+\eps\|(I-P_{\HH})\nabla_\perp w\|^2 .
 \end{aligned}
\]
The orthogonal remainder $(I-P_{\HH})\nabla_\perp w$ governs both the transfer of transverse errors to the parallel flux and the transverse energy remaining after macroscopic elimination.
In flux coordinates, the inverse Schur complement appears explicitly in the error transfer operator.
This connection provides a common foundation for adaptive space enrichment and preconditioning.
The main contributions of this paper are summarized as follows.
\begin{itemize}[leftmargin=1.55em]
 \item \textbf{Parallel flux error and local approximation limits.}
 We separate microscopic best approximation from transverse error transfer.
 For a single higher mode in a straight field, we consider transverse amplitudes in a fixed finite-dimensional space that contains constants and has injective restriction to an interior interval. When this mode uses the first mode's wall profile and the flux converges globally, we derive the explicit positive limit of the relative error near the wall.
 For equal-power heating in a sheared tube, we determine when the relative best approximation error of the transverse source gives the exact limiting relative error in the heat flux difference.
 \item \textbf{Geometry-adapted wall modes and local neural enrichment.}
 We pair each wall mode with a decay length by freezing the metric at the wall.
 In the interior we mark cells using residual corrections and estimate the location, orientation, and width of a band from local observations.
 We add the resulting neural functions in batches while preserving the discrete kernel.
 \item \textbf{Structured integration and assembly.}
 We apply the background stiffness operator by one-dimensional matrix products and assemble new couplings from cross moments.
 We bound the truncation error for rotating Gaussian loads, and we show that under fixed quadrature the rank of the update to the existing microscopic block of the Schur complement cannot exceed the number of independent macroscopic gradients added.
 \item \textbf{Projected preconditioning.}
 We construct a projected preconditioner by eliminating the same macroscopic space in the physical and reference energies, obtaining spectral bounds that depend only on geometric distortion.
 We prove that omitting this projection on a family of layered meshes with a one-sided constraint causes the condition number to grow linearly with axial resolution, and that a second elimination preserves the bounds when the coupling to the new functions is included.
\end{itemize}

The remainder of the paper is organized as follows.
\Cref{sec:model} formulates the heat transport problem.
\Cref{sec:theory} develops the error analysis and enrichment procedure, and \Cref{sec:implementation} treats assembly and solution.
\Cref{sec:global} tests the predictions in straight and curved fields, an open flux tube, and a periodic NIMROD equilibrium.
\Cref{sec:conclusion} summarizes the implications for flux approximation.

\Needspace{6\baselineskip}
\section{Heat transport and the quantities of interest}\label{sec:model}

\subsection{Conduction in a magnetized plasma}
Let $\Omega\subset\R^d$, $d\in\{2,3\}$, be a bounded, connected Lipschitz domain.
A smooth, nonvanishing magnetic field $\boldsymbol B$ defines the unit direction $b=\boldsymbol B/|\boldsymbol B|$ and the orthogonal projection $P=bb^\tr$.
We retain the conductive part of the heat transport equation \cite{chaconheat,wimmersupg}, neglect advection, and normalize the volumetric heat capacity to one.
The temperature $T$, heat flux $\boldsymbol Q$, and volumetric heating rate $S$ satisfy
\begin{equation}\label{eq:heat}
 \partial_{t_{\mathrm{phys}}}T+\nabla\cdot\boldsymbol Q=S,\qquad
 \boldsymbol Q=-\big[\chi_\parallel P+\chi_\perp(I-P)\big]\nabla T .
\end{equation}
Here $t_{\mathrm{phys}}$ denotes time. The parallel and transverse diffusivities are positive constants, with $\chi_\parallel\gg\chi_\perp$ in the strongly anisotropic regime.

In the open-line setting, the boundary consists of a lateral wall $\Gamma_D$ and two end faces whose union is $\Gamma_N$, up to their common edges.
Each field line in the interior connects the two end faces.
The wall has positive surface measure and is a magnetic surface, so $b\cdot\nu=0$ there for the outward unit normal $\nu$.
We impose the mixed boundary conditions of \cite{degond},
\[
 T=T_w\quad\text{on }\Gamma_D,\qquad
 \boldsymbol Q\cdot\nu=0\quad\text{on }\Gamma_N ,
\]
where $T_w$ is constant. In steady state all deposited power leaves through the lateral wall.
For closed field lines and time-dependent problems see \cite{koshkarov,narskiParabolic}.
The periodic equilibrium test in \Cref{sec:nimperiodic} uses separate boundary conditions.

\subsection{Steady problem and singular limit}
In steady state set $u^\eps=T-T_w$, $f_\eps=S/\chi_\perp$, and $\eps=\chi_\perp/\chi_\parallel\in(0,1]$.
We keep $\chi_\perp$ fixed and allow the source $S$ to depend on $\eps$.
For the parallel derivative $Dv=b\cdot\nabla v$ and the transverse gradient $\nabla_\perp v=(I-P)\nabla v$, define
\[
 A_\eps=I-P+\eps^{-1}P,\qquad
 p=\eps^{-1}Du^\eps,\qquad
 q^\eps=A_\eps\nabla u^\eps=\nabla_\perp u^\eps+bp .
\]
The steady form of \eqref{eq:heat} is the mixed boundary value problem~\cite{degond,accuracy}
\begin{equation}\label{eq:pde}
 -\nabla\cdot q^\eps=f_\eps\ \text{in }\Omega,\qquad
 u^\eps=0\ \text{on }\Gamma_D,\qquad q^\eps\cdot\nu=0\ \text{on }\Gamma_N .
\end{equation}
The elliptic flux $q^\eps$ and its parallel component $p=b\cdot q^\eps$ are related to the physical heat fluxes by
\begin{equation}\label{eq:sign}
 \boldsymbol Q=-\chi_\perp q^\eps,\qquad Q_\parallel=b\cdot\boldsymbol Q=-\chi_\perp p .
\end{equation}
We call $p$ the parallel flux and suppress its dependence on $\eps$. Its relative error equals that of $Q_\parallel$ whenever the reference norm is nonzero.

Let $V=\{v\in H^1(\Omega):v|_{\Gamma_D}=0\}$ with its $H^1$ norm, let $V'$ be its dual, and set $\GG=\{v\in V:Dv=0\}$.
For $f_\eps\in L^2(\Omega)$ define the load $\ell_\eps\in V'$ by $\ell_\eps(v)=(f_\eps,v)$.
The weak problem is to find $u^\eps\in V$ such that
\begin{equation}\label{eq:weak}
 (\nabla_\perp u^\eps,\nabla_\perp v)+\eps^{-1}(Du^\eps,Dv)=\ell_\eps(v),\qquad v\in V .
\end{equation}
The bilinear form $a_\eps$ on the left induces the energy norm $\|v\|_\eps^2=a_\eps(v,v)$.
Since $0<\eps\le1$, we have $a_\eps(v,v)\ge\|\nabla v\|^2$.
If $\ell_\eps\to\ell_0$ in the norm of $V'$ as $\eps\downarrow0$, then $u^\eps$ converges strongly in $V$ to the unique $g^0\in\GG$ satisfying
\begin{equation}\label{eq:limit}
 (\nabla_\perp g^0,\nabla_\perp h)=\ell_0(h),\qquad h\in\GG .
\end{equation}
Indeed, testing \eqref{eq:weak} with $u^\eps$ and using Poincar\'e's inequality gives $\|u^\eps\|_{H^1}\le C$ and $\|Du^\eps\|\le C\sqrt\eps$, with $C$ independent of $\eps$.
Every weak limit belongs to $\GG$, where $\nabla_\perp h=\nabla h$.
Testing with $h\in\GG$ identifies this limit uniquely by \eqref{eq:limit}.
Thus $u^\eps\rightharpoonup g^0$ in $V$ and $\ell_\eps(u^\eps)\to\ell_0(g^0)$.
Uniform coercivity now gives strong convergence from the identity
\begin{equation}\label{eq:energylimit}
 \|u^\eps-g^0\|_\eps^2
 =\ell_\eps(u^\eps)-2\ell_\eps(g^0)+\ell_0(g^0)\longrightarrow0 .
\end{equation}
For the parallel flux this argument gives only $\sqrt\eps\,\|p\|\to0$.

\subsection{Equal-power heating in an open flux tube}\label{sec:tubeheat}
Let $\Sigma\subset\R^{d-1}$ be a bounded Lipschitz cross section.
Use $\xi$ as a longitudinal parameter and $\tau\in\Sigma$ as a field-line label.
We assume a known smooth bi-Lipschitz map
\[
 F:(0,1)\times\Sigma\to\Omega,\qquad
 (\xi,\tau)\mapsto F(\xi,\tau),\qquad b\circ F=F_\xi/|F_\xi| .
\]
Here $F_\xi=\partial_\xi F$ is tangent to the field line with label $\tau$.
The boundary extension of $F$ maps $(0,1)\times\partial\Sigma$ to $\Gamma_D$ and $\{0,1\}\times\Sigma$ to $\Gamma_N$.
We identify functions with their pullbacks and assume exact field-line labels. Then
\[
 Dv=|F_\xi|^{-1}\partial_\xi v,\qquad
 \GG=\{v\in V:v(\xi,\tau)=G(\tau),\ G\in H^1_0(\Sigma)\}.
\]

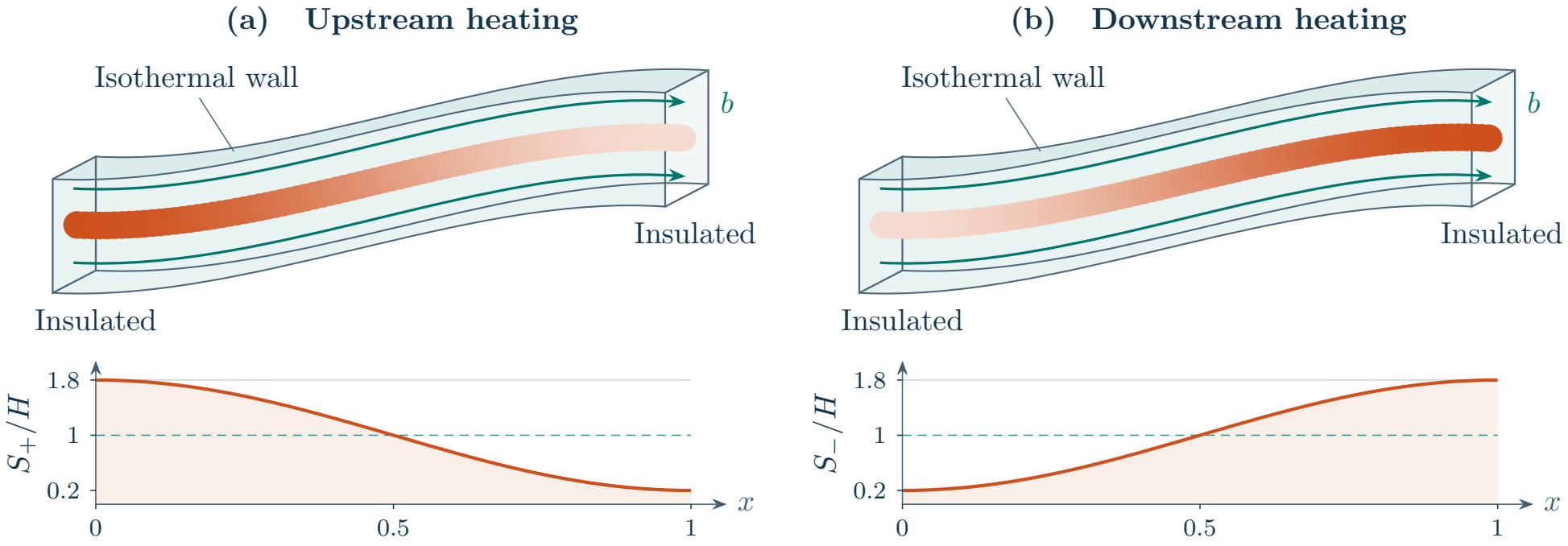
\begin{figure}[htbp]
\centering
\begingroup
\definecolor{ink}{HTML}{13354D}
\definecolor{sea}{HTML}{00766D}
\definecolor{fire}{HTML}{CE501D}
\definecolor{grid}{HTML}{BED0D8}

\begin{lrbox}{\tubeimage}%
\begin{tikzpicture}[text=ink,font=\normalsize,>=Stealth]
\foreach \shift/\sgn/\pmname/\ttl in {0/1/+/{(a)\quad Upstream heating},9.35/-1/-/{(b)\quad Downstream heating}}{
\begin{scope}[shift={(\shift,0)}]
\node[font=\bfseries] at (3.55,5.60) {\ttl};
\begin{scope}[shift={(0,2.71)}]
\path[fill=sea!6] (0,0) .. controls (2.3,-.12) and (4.8,1.16) .. (7.1,1)
 -- (7.1,2.32) .. controls (4.8,2.48) and (2.3,1.20) .. (0,1.32) --cycle;
\path[fill=sea!14] (0,1.32) .. controls (2.3,1.20) and (4.8,2.48) .. (7.1,2.32)
 -- (6.6,2.06) .. controls (4.3,2.22) and (1.8,.94) .. (-.5,1.06)--cycle;
\path[fill=sea!9] (-.5,-.26) .. controls (1.8,-.38) and (4.3,.90) .. (6.6,.74)
 --(6.6,2.06) .. controls (4.3,2.22) and (1.8,.94) .. (-.5,1.06)--cycle;
\foreach \dx/\dy in {0/0,0/1.32,-.5/-.26,-.5/1.06}{
\draw[ink!75,line width=.55pt,shift={(\dx,\dy)}] (0,0) .. controls (2.3,-.12) and (4.8,1.16) .. (7.1,1);}
\foreach \xx/\yy in {0/0,7.1/1}{
\draw[ink!75,line width=.6pt,shift={(\xx,\yy)}] (-.5,-.26)--(0,0)--(0,1.32)--(-.5,1.06)--cycle;}
\foreach \height in {.09,.95}{
\draw[sea,line width=.85pt,-{Stealth[length=2mm]},shift={(-.26,\height)}] (0,0) .. controls (2.3,-.12) and (4.8,1.16) .. (7.1,1);}
\begin{scope}[shift={(-.26,.53)}]
\foreach \i in {0,...,79}{
\pgfmathsetmacro{\xx}{(\i+.5)/80}
\pgfmathsetmacro{\yy}{-.36*\xx*(1-\xx)^2+3*1.16*\xx^2*(1-\xx)+\xx^3}
\pgfmathsetmacro{\xp}{6.9*\xx*(1-\xx)^2+14.4*\xx^2*(1-\xx)+7.1*\xx^3}
\pgfmathsetmacro{\fraction}{(1+\sgn*.8*cos(180*\xx))/1.8}
\pgfmathsetmacro{\heat}{10+90*\fraction}
\fill[fire!\heat!white] (\xp,\yy) circle[radius=.16cm];}
\end{scope}
\node[sea,anchor=west] at (7.12,1.95) {$b$};
\draw[ink!75,thin] (1.2,2.0)--(1.6,1.38);
\node[anchor=south] at (1.17,2.0) {Isothermal wall};
\node[anchor=north] at (0,-.32) {Insulated};
\node[anchor=north] at (6.95,.68) {Insulated};
\end{scope}
\begin{scope}[x=6.9cm,y=.80cm]
\fill[fire!10] (0,0) -- plot[domain=0:1,samples=65] (\x,{1+\sgn*0.8*cos(180*\x)}) --(1,0)--cycle;
\draw[grid] (0,1.8)--(1,1.8);
\draw[sea!80,densely dashed] (0,1)--(1,1);
\draw[fire,line width=1.1pt] plot[domain=0:1,samples=65] (\x,{1+\sgn*0.8*cos(180*\x)});
\draw[ink!80,thin,->] (0,0)--(1.06,0) node[right] {$x$};
\draw[ink!80,thin,->] (0,0)--(0,2.08);
\node[rotate=90] at (-.125,1.03) {$S_{\pmname}/H$};
\foreach \i/\lab in {0/0,.5/{0.5},1/1}{\draw[ink] (\i,0)--(\i,-.07) node[below,font=\footnotesize] {$\lab$};}
\foreach \i/\lab in {.2/{0.2},1/1,1.8/{1.8}}{\draw[ink] (0,\i)--(-.009,\i) node[left,font=\footnotesize] {$\lab$};}
\end{scope}
\end{scope}}
\end{tikzpicture}%
\end{lrbox}
\resizebox{.995\linewidth}{!}{\usebox{\tubeimage}}
\endgroup
\caption{Equal power deposited at different locations along an open field line. Arrows indicate the field direction and darker orange indicates stronger heating. For $H(\tau)>0$, the curves show $S_\pm/H$ with $a=0.8$. The dashed lines mark the common mean.}\label{fig:tubesources}
\end{figure}

For the three-dimensional heating problem write $x=\xi$ and $\tau=(t,s)\in\Sigma=(0,1)^2$.
A smooth translation $\boldsymbol d(x)=(d_1(x),d_2(x))^\tr$ of each cross section defines a sheared tube,
\begin{equation}\label{eq:tubemap}
 \begin{aligned}
 F(x,t,s)&=(x,t+d_1(x),s+d_2(x)),\\
 \boldsymbol B\circ F&=F_x=(1,d_1'(x),d_2'(x))^\tr,\qquad \lambda(x)=|F_x| .
 \end{aligned}
\end{equation}
The field $\boldsymbol B$ is divergence free. The factor $\lambda$ converts axial distance to arclength, so $D=\lambda^{-1}\partial_x$ at fixed $\tau$.
Since the Jacobian determinant of $F$ is one, the volume element is $\dd x\dd\tau$.
We orient each line from $x=0$ to $x=1$ and prescribe
\begin{equation}\label{eq:tubesources}
 S_\pm=H(\tau)(1\pm a\cos\pi x),\qquad 0<a<1,\quad
 0\le H\in L^2(\Sigma),\quad H\not\equiv0 .
\end{equation}
The amplitude $a$ controls the axial modulation. The sources $S_+$ and $S_-$ favor upstream and downstream heating, respectively (\Cref{fig:tubesources}).
Both deposit the same power per unit label area, $\int_0^1 S_\pm(x,\tau)\dd x=H(\tau)$.
We use subscripts $+$ and $-$ for the corresponding temperatures, loads, and fluxes.
For every $h\in\GG$, the load difference $(S_+-S_-,h)/\chi_\perp$ vanishes, so \eqref{eq:limit} gives the same limiting temperature.
Since the ends are insulated, the net heat loss through the wall is
\[
 \langle\boldsymbol Q_\pm\cdot\nu,1\rangle_{\partial\Omega}
 =\int_\Omega S_\pm=\int_\Sigma H(\tau)\dd\tau .
\]
The pairing evaluates the outward normal trace on the constant function $1$.

\Needspace{9\baselineskip}
\subsection{Quantities of interest}\label{sec:questions}
For the two sources in \eqref{eq:tubesources}, let $\Delta u=u_+^\eps-u_-^\eps$ and $p_\pm=\eps^{-1}Du_\pm^\eps$.
Define the scaled temperature difference $z_\eps=\chi_\parallel\Delta u$.
By \eqref{eq:sign}, the difference in parallel heat flux is
\begin{equation}\label{eq:tubediff}
 Q_\eps=\Delta Q_\parallel=b\cdot(\boldsymbol Q_+-\boldsymbol Q_-)
 =-\chi_\perp(p_+-p_-)=-Dz_\eps .
\end{equation}

For a single load, we measure the relative error in $p_N$ both globally and near the wall.
Using the first longitudinal mode's decay length $\delta=\sqrt{\eps}/\pi$ in the straight unit square as a reference scale, set
\[
 W_\delta=\{F(\xi,\tau)\in\Omega:\operatorname{dist}(\tau,\partial\Sigma)<4\delta\}.
\]
For $U\in\{\Omega,W_\delta\}$, write $\|\cdot\|_U=\|\cdot\|_{L^2(U)}$ and define
\[
 E_U(p_N)=\frac{\|p-p_N\|_U}{\|p\|_U},\qquad \|p\|_U>0 .
\]
The strip width is specified in label coordinates, whereas the norms use physical volume.
The parallel flux in $W_\delta$ measures transport \emph{along} the field inside the tube.
Only the transverse flux crosses the lateral wall, where we check power balance.

These quantities lead to three questions.
\begin{enumerate}[leftmargin=1.7em]
 \item As $\eps\downarrow0$, what determines the limit of $Q_\eps$ when $\Delta u\to0$? How does approximating $H$ affect the accuracy of this flux difference?
 \item As $\eps\downarrow0$, does $E_\Omega(p_N)\to0$ imply $E_{W_\delta}(p_N)\to0$? Which restrictions on the trial space prevent near-wall convergence?
 \item How should the flux error guide the allocation of new functions? Which integrals and factorizations can be reused as the space changes?
\end{enumerate}
\FloatBarrier

\section{Flux errors and adaptive micro--macro neural Galerkin discretization}\label{sec:theory}
\subsection{Batch enrichment for a prescribed heat flux accuracy}\label{sec:block}

\begin{figure}[!htb]
\centering
\resizebox{\linewidth}{!}{%
\begin{tikzpicture}[
 x=1cm,y=1cm,>=Stealth,
 every node/.style={font=\footnotesize,text=ink,inner sep=0pt,outer sep=0pt},
 frame/.style={rounded corners=2pt,line width=.6pt,draw=ink!48,fill=slate!3},
 heading/.style={font=\small\bfseries},
 main/.style={-{Stealth[length=2.0mm,width=1.52mm]},draw=ink,line width=.78pt},
 again/.style={-{Stealth[length=2.0mm,width=1.52mm]},draw=sea,line width=.87pt,rounded corners=3pt},
 branch/.style={-{Stealth[length=1.8mm,width=1.32mm]},line width=.78pt,rounded corners=2pt},
 rule/.style={draw=slate!45,line width=.35pt}
]
\draw[frame] (0,-.94) rectangle (3.38,.94);
\node[heading] at (1.69,.50) {Trial spaces};
\node at (1.69,0) {Field-line labels};
\node at (1.69,-.49) {$V_0=\HH_0\oplus\WW_0$};
\draw[frame,draw=ink,fill=ink] (4.06,-.94) rectangle (8.10,.94);
\node[heading,text=white] at (6.08,.50) {Micro--macro solve};
\node[text=white] at (6.08,0) {Quadrature and projection};
\node[text=white] at (6.08,-.49) {$u_N{=}g_N{+}\eps w_N,\; p_N{=}Dw_N$};
\draw[frame] (8.78,-.94) rectangle (12.16,.94);
\node[heading] at (10.47,.50) {Error checks};
\node at (10.47,0) {Residual and quadrature};
\node at (10.47,-.49) {Spatial error in outputs};
\draw[frame,draw=sea,fill=mist] (13.32,-.94) rectangle (16,.94);
\node[heading,text=sea] at (14.66,.50) {Outputs};
\node at (14.66,0) {Heat transport};
\node at (14.66,-.49) {$u_N,\ Q_{\parallel,N}$};
\draw[main] (3.38,0)--(4.06,0);
\draw[main] (8.10,0)--(8.78,0);
\draw[again] (12.16,0)--(13.32,0);
\node[text=sea] at (12.74,.28) {Pass};
\draw[frame] (12.38,-4.98) rectangle (16,-3.10);
\node[heading] at (14.19,-3.54) {Diagnose error};
\node at (14.19,-4.04) {Select components};
\node at (14.19,-4.53) {Wall or interior targets};
\draw[frame] (0,-4.98) rectangle (3.62,-3.10);
\node[heading] at (1.81,-3.54) {Batch enrichment};
\node at (1.81,-4.04) {Check rank and kernel};
\node at (1.81,-4.53) {Update operators};
\draw[again] (10.47,-.94)--(10.47,-1.82)--(14.19,-1.82)--(14.19,-3.10);
\node[text=sea] at (12.33,-1.54) {Tolerance exceeded};
\draw[again] (1.81,-3.10)--(1.81,-1.82)--(6.08,-1.82)--(6.08,-.94);
\node[text=sea] at (3.945,-1.54) {Solve again};
\draw[frame,draw=blue!70,fill=blue!3] (4.78,-3.86) rectangle (11.22,-2.31);
\begin{scope}[shift={(5.05,-3.60)}]
  \draw[rule] (0,1.06)--(0,0)--(1.62,0);
  \draw[slate!85,densely dashed,line width=.7pt]
       plot[domain=0:1.56,samples=40] (\x,{1-exp(-2.1*\x)});
  \draw[blue,line width=1.05pt]
       plot[domain=0:1.56,samples=54] (\x,{1-exp(-6.3*\x)});
\end{scope}
\draw[blue!35] (6.92,-3.62)--(6.92,-2.55);
\node[heading,text=blue] at (9.07,-2.81) {Wall layers};
\node at (9.07,-3.38) {Match modes to decay lengths};
\draw[frame,draw=ochre!70,fill=ochre!3] (4.78,-5.77) rectangle (11.22,-4.22);
\begin{scope}[shift={(5.07,-5.54)}]
 \clip (0,0) rectangle (1.57,1.09);
 \foreach \j in {1,2,3,4}{
  \draw[slate!20,line width=.28pt] ({.314*\j},0)--({.314*\j},1.09)
     (0,{.218*\j})--(1.57,{.218*\j});
 }
 \def\profilepath{(-.1,.11) .. controls (.62,.03) and (.44,.97) .. (1.66,.96)}
 \draw[ochre!16,line width=10pt] \profilepath;
 \draw[ochre!35,line width=5pt] \profilepath;
 \draw[ochre,line width=.9pt] \profilepath;
 \path \profilepath foreach \i in {.14,.35,.56,.77,.92}
    {node[pos=\i,circle,fill=white,draw=ochre,line width=.68pt,minimum size=2.9pt] {}};
\end{scope}
\draw[ochre!35] (6.92,-5.52)--(6.92,-4.46);
\node[heading,text=ochre] at (9.07,-4.72) {Interior heating band};
\node at (9.07,-5.29) {Place neurons along the band};
\foreach \yc/\tone in {-3.085/blue,-4.995/ochre}{
 \draw[branch,draw=\tone] (11.80,-4.04)--(11.80,\yc)--(11.22,\yc);
 \draw[draw=\tone,line width=.78pt,rounded corners=2pt] (4.78,\yc)--(4.20,\yc)--(4.20,-4.04);
}
\draw[ink,line width=.78pt] (12.38,-4.04)--(11.80,-4.04);
\draw[main] (4.20,-4.04)--(3.62,-4.04);
\fill[ink] (11.8,-4.04) circle[radius=1.15pt] (4.20,-4.04) circle[radius=1.15pt];
\end{tikzpicture}}
\caption{Flux-oriented enrichment. After the algebraic and quadrature checks, the error in the outputs determines whether to enrich. The dashed and solid curves show wall profiles for the first and a higher mode. Open circles indicate samples used to locate the heating band.}\label{fig:workflow}
\end{figure}
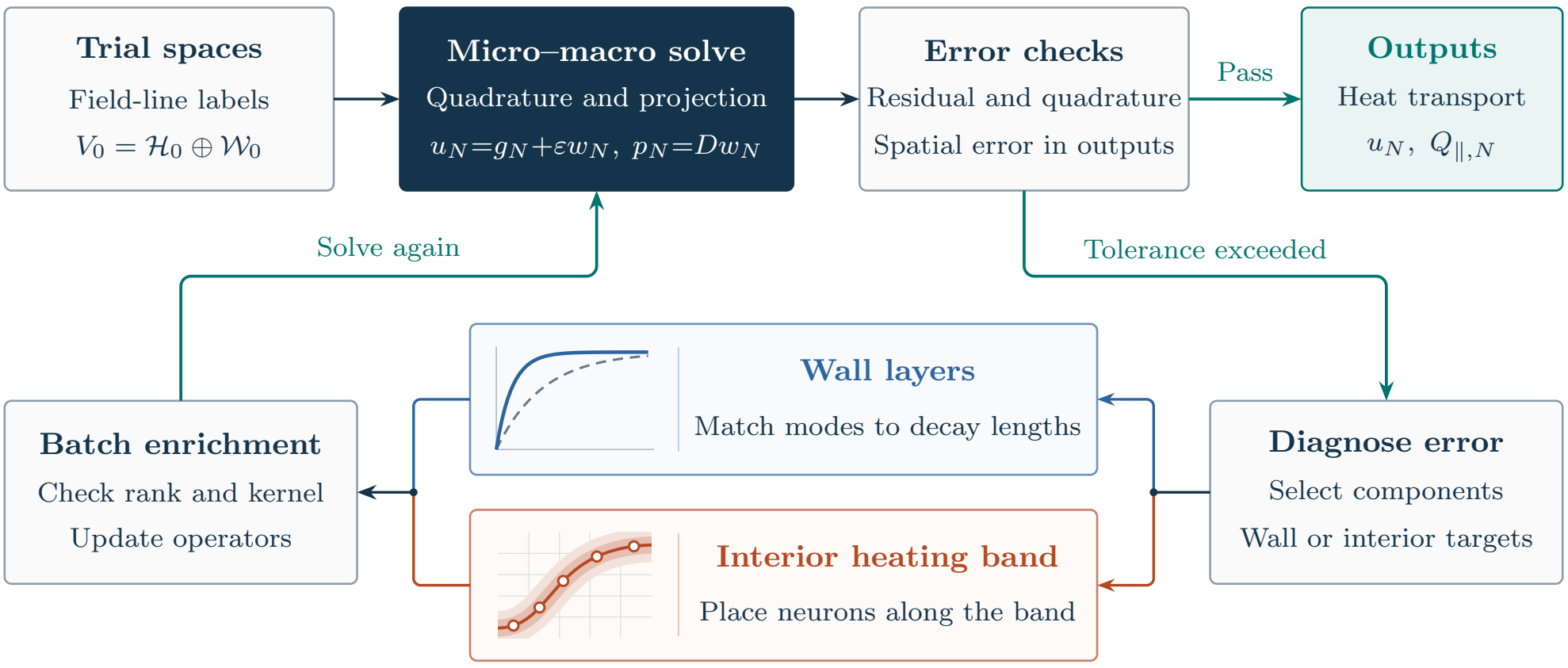

Let $\HH\subset\GG$ and $\WW\subset V$ be nonzero finite-dimensional spaces. If $D$ is injective on $\WW$, then $V_N=\HH\oplus\WW$ has the exact discrete kernel $V_N\cap\GG=\HH$. We write
\[
 u_N=g_N+\eps w_N,\qquad p_N=Dw_N,\qquad (g_N,w_N)\in\HH\times\WW .
\]
The macroscopic functions are constant along field lines by construction. A related strategy embeds the divergence constraint in linearized neural approximations of vector fields~\cite{heDiv}. The microscopic space determines which parallel fluxes the discretization can represent. \Cref{fig:workflow} illustrates the two enrichment options in \Cref{alg:flux}.

\begin{algorithm}[!htb]
\caption{Flux-oriented micro--macro neural Galerkin method}\label{alg:flux}
\small
\textbf{Input.} Field-line labels, boundary data, source, local geometry model, outputs, tolerances, and computational budget.
\begin{enumerate}[label=\arabic*.,leftmargin=1.7em,topsep=2pt,itemsep=1pt,parsep=0pt]
 \item Construct $\HH_0,\WW_0$. Check the discrete kernel and build the background operator and reference inverse.
 \item Solve \eqref{eq:block}. Recover $u_N,p_N$ and $Q_{\parallel,N}=-\chi_\perp p_N$.
 \item Check the algebraic residual and sensitivity to quadrature refinement. If both checks pass, estimate the spatial error in the outputs. Stop if the tolerances are met. Otherwise select the components to enrich.
 \item Match wall modes with decay lengths, or use residual marking and source samples to estimate the locations, orientations, and widths of interior features.
 \item Add a batch of functions. Check boundary traces, injectivity of $D$ on the microscopic space, and rank increase. Assemble cross moments, update the load, couplings, and preconditioner, and return to step~2.
\end{enumerate}
\textbf{Output.} The discrete solution and requested quantities, or a reason for termination if a check fails, enrichment fails, the error stagnates, or the budget is exhausted.
\end{algorithm}

We prescribe the wall modes in the refinement study of \Cref{sec:resolvedwall} and use the stopping test after each batch in \Cref{sec:local}. In \Cref{sec:tube} we locate the heating band once, using the upstream solution, and reuse the enriched space for both sources.

\subsubsection{The discrete kernel and the scaled equations}
Consider $\Omega=(0,1)^2$ with physical coordinates $(x,z)$, sidewalls $\Gamma_D=\{0,1\}\times(0,1)$, and
\begin{equation}\label{eq:tau}
 \tau=x+\frac{\beta}{\pi}(x^2-x)\cos(\pi z),\qquad
 b=\frac{(-\tau_z,\tau_x)^\tr}{|\nabla\tau|},\qquad |\beta|<\pi .
\end{equation}
Since $\tau_x\ge 1-|\beta|/\pi>0$, the map $(x,z)\mapsto(\tau,z)$ is bi-Lipschitz. The label $\tau$ identifies a unique field line joining the two ends. For a function $U(\tau,z)$, $DU=b_z\partial_z U|_\tau$, where $b_z$ denotes the second component of $b$. Thus $\GG=\{G(\tau):G\in H^1_0(0,1)\}$.

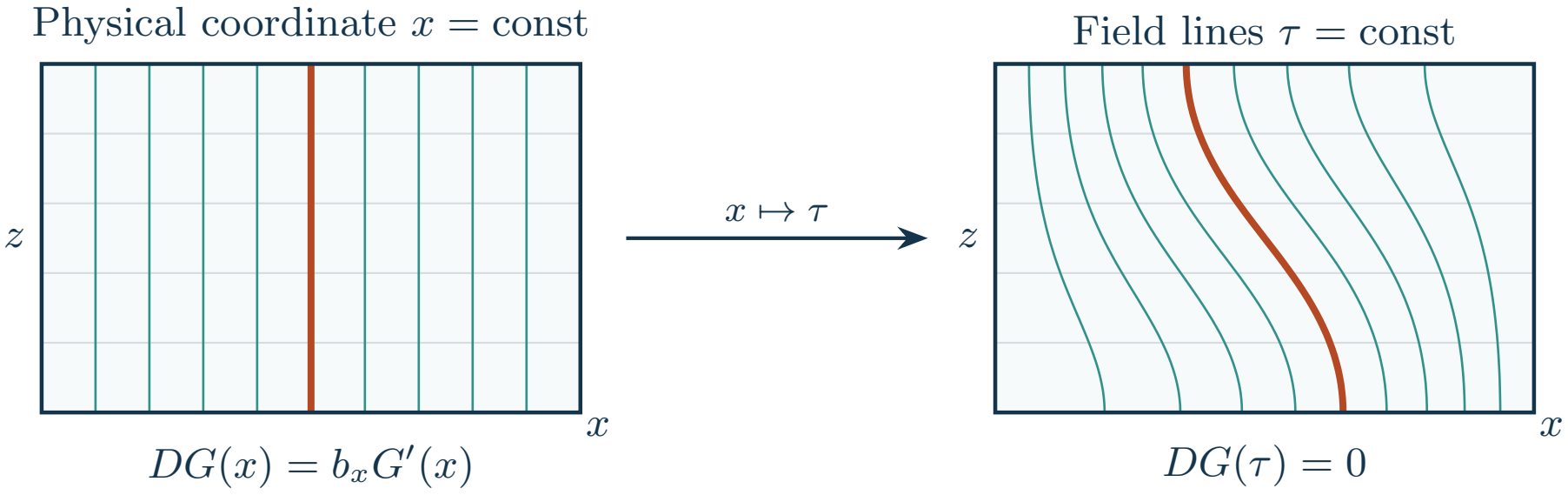
\begin{figure}[!htb]
\centering
\begin{tikzpicture}[x=4.1cm,y=2.65cm,>=Stealth,font=\small]
\foreach \off/\bend in {0/0,1.77/1}{
 \begin{scope}[shift={(\off,0)}]
  \fill[mist!45] (0,0) rectangle (1,1);
  \foreach \zval in {.2,.4,.6,.8}{\draw[slate!22,thin] (0,\zval)--(1,\zval);}
  \foreach \tval in {.1,.2,.3,.4,.6,.7,.8,.9}{
   \draw[sea!80,line width=.5pt] plot[domain=0:1,samples=50,variable=\zz]
    ({2*\tval/(1-\bend*2/pi*cos(180*\zz)+sqrt((1-\bend*2/pi*cos(180*\zz))^2+4*\bend*2/pi*cos(180*\zz)*\tval))},\zz);
  }
  \draw[ochre,line width=1.5pt] plot[domain=0:1,samples=50,variable=\zz]
    ({1/(1-\bend*2/pi*cos(180*\zz)+sqrt((1-\bend*2/pi*cos(180*\zz))^2+2*\bend*2/pi*cos(180*\zz)))},\zz);
  \draw[ink,line width=.85pt] (0,0) rectangle (1,1);
  \node[left,text=ink] at (0,.5) {$z$};
  \node[below right,inner sep=1pt,text=ink] at (1,0) {$x$};
 \end{scope}
}
\node[above,text=ink] at (.5,1.01) {Physical coordinate $x=\mathrm{const}$};
\node[above,text=ink] at (2.27,1.01) {Field lines $\tau=\mathrm{const}$};
\draw[->,ink,line width=.8pt] (1.085,.5) -- node[above,font=\footnotesize] {$x\mapsto\tau$} (1.645,.5);
\node[below,text=ink] at (.5,-.045) {$D G(x)=b_xG'(x)$};
\node[below,text=ink] at (2.27,-.045) {$D G(\tau)=0$};
\end{tikzpicture}
\caption{Level sets of $x$ and $\tau$ in the physical $(x,z)$ plane for $\beta=2$. The orange lines mark $x=1/2$ and $\tau=1/2$, respectively. Every curve on the right is tangent to the magnetic field.}\label{fig:line}
\end{figure}

As \Cref{fig:line} shows, $x$ generally varies along a field line while $\tau$ remains constant. Even for the same univariate function $G$, the two choices $G(x)$ and $G(\tau)$ therefore have different implications for the kernel.
\FloatBarrier

\begin{proposition}[locking of piecewise polynomials in physical coordinates]\label{prop:lock}
Let $0<|\beta|<\pi$ in \eqref{eq:tau}. Suppose $V_N\subset V$ is a fixed finite-dimensional conforming space of functions that are polynomials in $(x,z)$ on each open element. Then $\GG\cap V_N=\{0\}$. If $\ell_\eps\to\ell_0$ in $V'$ and $g^0\ne0$, the Galerkin solution with exact integration converges to zero.
\end{proposition}
\begin{proof}
For $v\in\GG\cap V_N$, write $v=P_0(x,z)$ on an arbitrary element. The constraint $Dv=0$ gives
\[
 \left[1+\frac{\beta}{\pi}(2x-1)\cos(\pi z)\right]\partial_z P_0
 +\beta(x^2-x)\sin(\pi z)\,\partial_x P_0=0 .
\]
The left-hand side is real analytic and vanishes on an open set, hence on all of $\R^2$. For integer $z$ the bracket is positive throughout $0<x<1$. For each such $x$ the polynomial $\partial_zP_0(x,\cdot)$ thus has infinitely many roots and vanishes identically. Taking $z=1/2$ gives $\partial_x P_0=0$. The function is constant on each element, so conformity and the zero trace on the sidewalls imply $v=0$.

By injectivity of $D$ and finite dimensionality, $\|v\|_{H^1}\le C_N\|Dv\|$ on $V_N$. Testing the discrete form of \eqref{eq:weak} with $u_N$ yields
\[
 \|u_N\|_{H^1}^2\le C_N^2\|Du_N\|^2
 \le \eps C_N^2\|\ell_\eps\|_{V'}\|u_N\|_{H^1}.
\]
Thus $\|u_N\|_{H^1}=O(\eps)$ on the fixed space, although $g^0\ne0$.
\end{proof}
The loss of the discrete kernel causes this locking~\cite{locking,accuracy} independently of the linear solver. Choosing $h_i=G_i(\tau)$ enforces $Dh_i=0$. In $\WW$ one may exclude field-line constants by imposing zero axial mean or a zero trace at one end. If the new functions and the background satisfy different constraints, injectivity on their sum requires a separate check.

Let $\{h_i\}$ and $\{v_a\}$ be the retained macroscopic and microscopic bases. With the sign convention of \eqref{eq:sign}, set
\begin{equation}\label{eq:flux}
 p_N=Dw_N,\qquad q_N=\nabla_\perp u_N+b p_N .
\end{equation}
The discrete weak form reads $(q_N,\nabla v)=\ell_\eps(v)$ for all $v\in\HH+\WW$. Define
\[
 \begin{aligned}
 G_{ik}&=(\nabla_\perp h_i,\nabla_\perp h_k), & B_{ia}&=(\nabla_\perp h_i,\nabla_\perp v_a),\\
 C_{ab}&=(\nabla_\perp v_a,\nabla_\perp v_b), & K_{ab}&=(Dv_a,Dv_b).
 \end{aligned}
\]
Denote the coefficients by $\mathbf g,\mathbf w$ and the corresponding load vectors by $F_g,F_w$. We obtain
\begin{equation}\label{eq:block}
 \begin{pmatrix}G&\eps B\\ B^\tr&K+\eps C\end{pmatrix}
 \binom{\mathbf g}{\mathbf w}=\binom{F_g}{F_w}.
\end{equation}
For $\eps>0$ this is the Galerkin discretization of \eqref{eq:weak} on $\HH\oplus\WW$. Scaling only the microscopic unknown leaves the microscopic test equations intact at $\eps=0$.

Set $R=C-B^\tr G^{-1}B$ and $S_\eps=K+\eps R$. Eliminating the first block of \eqref{eq:block} gives
\begin{equation}\label{eq:schur}
 \begin{aligned}
 S_\eps\mathbf w&=d,\qquad d=F_w-B^\tr G^{-1}F_g,\\
 \mathbf g&=G^{-1}(F_g-\eps B\mathbf w).
 \end{aligned}
\end{equation}
We apply $G^{-1}$ by triangular solves and write $\|\mathbf w\|_K^2=\mathbf w^\tr K\mathbf w$.

Since $\|\nabla_\perp h\|=\|\nabla h\|$ for $h\in\HH$, the boundary conditions and injectivity of $D$ on $\WW$ imply $G,K\succ0$. For $w$ with coefficient vector $\mathbf w$,
\begin{equation}\label{eq:R}
 \mathbf w^\tr R\mathbf w=\min_{h\in\HH}\|\nabla_\perp (w+h)\|^2\ge0.
\end{equation}
Thus $R$ measures the transverse energy left after projection onto macroscopic gradients. Since $K\succ0$, the Schur complement $S_\eps$ is symmetric positive definite. We apply conjugate gradients to this reduced system.

Invertible changes of basis within the two spaces induce the same congruence transformation on $S_\eps$ and on a reference matrix built by the same elimination. They preserve the exact solution and the generalized eigenvalues, although they may affect numerical rank in floating-point arithmetic.

\subsubsection{Background spaces and the asymptotic limit}\label{sec:families}
We use $\HH_0,\WW_0$ for the initial spaces. For $0<y<1$, set
\[
 \chi_\delta(y)=(1-e^{-y/\delta})(1-e^{-(1-y)/\delta}),\qquad
 \delta=\sqrt{\eps}/\pi .
\]
The corrected sine space augments the first few sines $\sin(i\pi y)$ with
\begin{equation}\label{eq:globalcorrections}
 (1-y)(1-e^{-y/\delta}),\quad y(1-e^{-(1-y)/\delta}),\quad
 y(1-y)^3,\quad (1-y)y^3 .
\end{equation}
In the straight-field tests of \Cref{sec:local}, we resolve an additional scale using the first two functions with $\delta/2$ in place of $\delta$. Tensor products over the transverse axes give a macroscopic space. Multiplying its functions by zero-mean axial modes gives a microscopic background. A convenient choice in a normalized axial coordinate $x$ is
\begin{equation}\label{eq:cos}
  Z_j(x)=\frac{\sqrt{2}}{j\pi}\cos(j\pi x),\qquad j\ge1 .
\end{equation}
The derivatives $Z'_j$ are orthonormal in $L^2(0,1)$. Curved fields introduce the physical volume element and the factor $|F_\xi|^{-2}$. Other background spaces include aligned piecewise polynomials and fixed neural features.

For example, let $\chi(y)=y(1-y)$. A Gaussian hidden layer of width $m\ge2$ and fixed shape parameter $\sigma>0$ gives
\begin{equation}\label{eq:gauss}
 H_m(y)=\Span\{\chi(y)e^{-\sigma(y-i/(m-1))^2}:0\le i<m\}.
\end{equation}
Direct assembly with closely spaced centers can lose numerical rank. Set $\alpha_m=\sigma/(m-1)$ and
$\xi_m(y)=(e^{(2y-1)\alpha_m}-\cosh\alpha_m)/\sinh\alpha_m$.
After removing the common factor $\chi(y)e^{-\sigma y^2}$, column $i$ is proportional to $(e^{2\alpha_m y})^i$. Since $\xi_m$ is affine in $e^{2\alpha_m y}$, the Chebyshev polynomials $\TT_i$ of the first kind give the equivalent representation~\cite{rbf,platte}
\begin{equation}\label{eq:stable}
 H_m(y)=\chi(y)e^{-\sigma y^2}
 \Span\{\TT_i(\xi_m(y)):0\le i<m\}.
\end{equation}
We evaluate the polynomials and their first derivatives by recurrence on $[-1,1]$ and solve for the coefficients in \eqref{eq:stable}. This identity also holds with $\chi_\delta$ in place of $\chi$. It preserves the full span. Truncation in the two bases can give different subspaces.

Following the order of limits in asymptotic-preserving schemes~\cite{jinAP}, we first fix the geometry, spaces, and bases and let $\eps\downarrow0$. We assume exact integration throughout the analysis below.

\begin{theorem}[asymptotic preservation at fixed discretization]\label{thm:limit}
Suppose $\HH\subset\GG$ and $\WW\subset V$ are finite dimensional and $D$ is injective on $\WW$. If $\ell_\eps\to\ell_0$ in $V'$, then \eqref{eq:block} has a unique solution for $0\le\eps\le1$. Its coefficients converge to those of the system at $\eps=0$, and $u_N^\eps\to g_N^0$ in $V$, where $g_N^0$ is the Galerkin approximation of \eqref{eq:limit} in $\HH$. For a parameter-independent load and $\lambda_N=\lambda_{\max}(R,K)$,
\begin{equation}\label{eq:bound}
 \|\mathbf w^\eps-\mathbf w^0\|_K\le
 \frac{\eps\lambda_N}{1+\eps\lambda_N}\|\mathbf w^0\|_K .
\end{equation}
\end{theorem}
\begin{proof}
By \eqref{eq:R}, $S_\eps\succeq K\succ0$. Continuity of the inverse in \eqref{eq:schur} gives a finite limit for the microscopic coefficients. The limiting macroscopic coefficients are $G^{-1}F_g^0$, where $F_g^0$ contains the moments of $\ell_0$. For a fixed load, express $\mathbf w^0$ in a $K$-orthonormal eigenbasis of $(R,K)$. Multiplying component $i$ by $(1+\eps\lambda_i)^{-1}$ gives the corresponding component of $\mathbf w^\eps$, which proves \eqref{eq:bound}.
\end{proof}

For the full Gaussian spaces $H_m(\tau)$ from \eqref{eq:gauss} on the curved field \eqref{eq:tau} with $\chi(y)=y(1-y)$, the limiting macroscopic solutions converge in $V$ to $g^0$ as $m\to\infty$. Indeed, $\|\nabla F(\tau)\|$ is equivalent to $\|F'\|_{L^2(0,1)}$. For $F\in C_c^\infty(0,1)$, approximate $F/(\chi e^{-\sigma y^2})$ in $C^1[0,1]$ by a polynomial $P$. Since $(1+\xi_m)/2\to y$ in $C^1$, the functions $\chi e^{-\sigma y^2}P((1+\xi_m)/2)$ lie in $H_m$ for large $m$ and approximate $F$ to arbitrary accuracy. Density and Galerkin best approximation give the claim.

Fixing the number of functions alone need not force $\eps\lambda_N\to0$ when layer widths change with $\eps$. In a straight field, subtract two left-wall corrections to obtain
$w=(1-y)(e^{-2y/\delta}-e^{-y/\delta})Z_j(x)$.
The axial mean vanishes. Substituting $y=\delta r$ gives
$\mathbf w^\tr K\mathbf w\sim\delta/12$ and
$\mathbf w^\tr R\mathbf w\sim1/(6\delta(j\pi)^2)$.
Thus $\eps\mathbf w^\tr R\mathbf w/(\mathbf w^\tr K\mathbf w)\to 2/j^2$.

For parameter-dependent conforming spaces, let $P_N^\eps$ be the energy projection onto $V_N$. Using $u_N^\eps=P_N^\eps u^\eps$ gives
\begin{equation}\label{eq:movinglimit}
\begin{aligned}
 \|u_N^\eps-g^0\|_\eps^2
 &=\|P_N^\eps(u^\eps-g^0)\|_\eps^2+\|(I-P_N^\eps)g^0\|_\eps^2\\
 &\le\|u^\eps-g^0\|_\eps^2+
     \inf_{h\in\HH}\|\nabla_\perp(g^0-h)\|^2 .
\end{aligned}
\end{equation}
By \eqref{eq:energylimit}, convergence of the macroscopic best approximation error to zero suffices for temperature convergence to $g^0$. The parallel flux requires a separate analysis. In computation we recover it directly as $Dw_N$ to avoid amplifying roundoff by $\eps^{-1}$ when differentiating $g_N+\eps w_N$.

\subsection{Microscopic approximation and transfer of transverse errors}\label{sec:transfer}

Fix $\eps>0$ and set $p=Du^\eps/\eps$ and $r=\nabla_\perp u^\eps$. Write $P_{\HH}$ and $\Pi$ for the $L^2$ orthogonal projections onto $\nabla_\perp\HH$ and $\QQ=D\WW$, respectively. To remove the part of a microscopic gradient represented by macroscopic functions, define
\[
 \BB:\QQ\longrightarrow(\nabla_\perp\HH)^\perp,\qquad
 \BB\xi=(I-P_{\HH})\nabla_\perp v,\quad Dv=\xi,\quad v\in\WW.
\]
Injectivity of $D$ on $\WW$ gives a unique $v$. By \eqref{eq:R}, $\|\BB\|^2=\lambda_N$. Thus the generalized eigenvalue controlling \eqref{eq:bound} also measures the largest transverse variation remaining per unit of parallel variation.

\begin{theorem}[orthogonal decomposition of the flux error]\label{thm:flux}
Under the space assumptions of \Cref{thm:limit}, let $p_N=Dw_N$, $r_N=\nabla_\perp u_N$, and
\[
 e_\perp=(I-P_{\HH})r-\eps\BB\Pi p,\qquad
 c_\eps=\max_{s\in\operatorname{sv}(\BB)}\frac{s}{1+\eps s^2},
\]
where $\operatorname{sv}(\BB)$ denotes the set of singular values of $\BB$.
Then
\begin{align}
 \|p-p_N\|^2
 &=\|(I-\Pi)p\|^2+
 \|(I+\eps\BB^*\BB)^{-1}\BB^*e_\perp\|^2,\label{eq:par}\\
 \|q^\eps-q_N\|^2
 &\le\|(I-\Pi)p\|^2+(1+c_\eps^2)\|e_\perp\|^2,\label{eq:total}\\
 c_\eps&\le\min\{\sqrt{\lambda_N},(2\sqrt\eps)^{-1}\}.\notag
\end{align}
\end{theorem}
\begin{proof}
Macroscopic tests give $P_{\HH}r_N=P_{\HH}r$, so $r_N=P_{\HH}r+\eps\BB p_N$. For $\xi\in\QQ$, take $v\in\WW$ with $Dv=\xi$. Testing the error equation with $v$ and using $r-r_N\perp\nabla_\perp\HH$ yields
\[
 (p_N-\Pi p,\xi)=(r-r_N,\BB\xi).
\]
With $\zeta=p_N-\Pi p$ we obtain
\[
\begin{aligned}
 (I+\eps\BB^*\BB)\zeta &=\BB^*e_\perp,\\
 r-r_N&=e_\perp-\eps\BB\zeta=(I+\eps\BB\BB^*)^{-1}e_\perp.
\end{aligned}
\]
Since $\zeta\in\QQ$ is orthogonal to $(I-\Pi)p$, Pythagoras gives \eqref{eq:par}. The map from $e_\perp$ to $\zeta$ has norm $c_\eps$ by singular value decomposition. The inverse in the second line is a contraction. Now use $\|q^\eps-q_N\|^2=\|p-p_N\|^2+\|r-r_N\|^2$ and maximize $s/(1+\eps s^2)$ over $s\ge0$.
\end{proof}

\paragraph{Choice of component to enrich}
The first term in \eqref{eq:par} is the squared distance to the microscopic flux space. Macroscopic enrichment leaves this term unchanged for fixed $\WW$. The second measures the transfer of transverse errors into flux directions already represented. It depends both on the transverse approximation and on $\Pi p$. The components are orthogonal over $\Omega$, but their cross term generally survives restriction to a wall layer.

The transfer operator is also part of the linear solver. If $w\in\WW$ has coefficient vector $\mathbf w$ and $\xi=Dw$, then \eqref{eq:R} gives
\begin{equation}\label{eq:fluxschur}
 \mathbf w^\tr S_\eps\mathbf w
 =\|\xi\|^2+\eps\|\BB\xi\|^2
 =\bigl((I+\eps\BB^*\BB)\xi,\xi\bigr).
\end{equation}
In flux coordinates the inverse in \eqref{eq:par} is precisely the inverse of the microscopic Schur complement. This identity motivates the elimination of macroscopic gradients in the reference energy in \Cref{sec:metric}.

Both terms in \eqref{eq:par} involve the exact solution. To assess them using an independent test flux $p^+$, let $A(v)=\|(I-\Pi)v\|$ and $T(v)=\|\Pi v-p_N\|$. The reverse triangle inequality and orthogonality yield
\begin{equation}\label{eq:fluxproxy}
 |A(p)-A(p^+)|^2+|T(p)-T(p^+)|^2\le\|p-p^+\|^2 .
\end{equation}
Thus $\|p-p^+\|\le\eta$ and $|A(p^+)-T(p^+)|>\sqrt2\,\eta$ suffice to identify the larger component. Without such a bound, the test solution provides guidance for allocating degrees of freedom.

Suppose a limiting flux $p^0\in L^2(\Omega)$ satisfies
$(\nabla_\perp g^0,\nabla_\perp v)+(p^0,Dv)=\ell_0(v)$ for every $v\in V$. The same argument at $\eps=0$ gives
\begin{equation}\label{eq:limitflux}
 \|p^0-p_N^0\|^2\le
 \|(I-\Pi)p^0\|^2+\lambda_N\|\nabla_\perp (g^0-g_N^0)\|^2 .
\end{equation}
If $g^0\in\HH$, then $p_N^0=\Pi p^0$. In general, growth of $\lambda_N$ can offset convergence of the macroscopic temperature in this estimate.

\subsection{A shared wall profile and the limiting near-wall error}\label{sec:walllimit}
On the unit square let $x$ be the axial coordinate of a straight field and $y$ the transverse coordinate. For an integer $j>1$ take $f=\sqrt2 j\pi\cos(j\pi x)$, zero end fluxes, and zero sidewall values. Assume $8\delta<1$. Separation of variables gives $u^\eps=\eps Z_j(x)w_j(y)$ and $p=Z'_j w_j$, where
\[
 w_j-(\delta/j)^2 w_j''=1,\qquad w_j(0)=w_j(1)=0,\qquad
 w_j=\frac{\chi_{\delta/j}}{1+e^{-j/\delta}} .
\]
The exact transverse decay length is $\delta/j$. We study the effect of assigning the first mode's profile $\chi_\delta$ to all modes.

\begin{theorem}[near-wall error under global convergence]\label{cor:wallsharp}
In this single-mode problem let $X\subset C^1[0,1]$ be a fixed finite-dimensional space containing the constants, with injective restriction to $I=[1/4,3/4]$. Suppose $p_N(x,y)=\chi_\delta(y)V_\delta(x,y)$, where $V_\delta(x,\cdot)\in X$ for almost all $x$. Write $E_U=E_U(p_N)$ as in \Cref{sec:questions}. If $E_\Omega\to0$, then
\begin{equation}\label{eq:wallsharp}
 \lim_{\eps\downarrow0} E_{W_\delta}
 =\frac{\|a_j-a_1\|_{L^2(0,4)}}{\|a_j\|_{L^2(0,4)}} ,
 \qquad a_k(r)=1-e^{-kr}.
\end{equation}
\end{theorem}
\begin{proof}
On $I$ both $\chi_\delta$ and $w_j$ converge uniformly to one and $\chi_\delta$ is bounded away from zero. Since $1\in X$, the norm equivalence implied by injective restriction applies to $V_\delta(x,\cdot)-Z'_j(x)$ for almost all $x$. Hence, for some $c>0$,
\[
 \|V_\delta-Z'_j\|_{L^2_xL^\infty_y}
 \le C_X\|V_\delta-Z'_j\|_{L^2((0,1)\times I)}
 \le C_{X,j}\bigl(E_\Omega+e^{-c/\delta}\bigr).
\]
Rescale each wall strip by $y=\delta r$ or $y=1-\delta r$, $0<r<4$. In either strip $p_N$ and $p$ converge in $L^2$ of $(x,r)$ to $Z'_j a_1$ and $Z'_j a_j$, respectively. Since $\|Z'_j\|=1$, dividing $\|p-p_N\|_{W_\delta}^2$ and $\|p\|_{W_\delta}^2$ by $2\delta$ gives $\|a_j-a_1\|_{L^2(0,4)}^2$ and $\|a_j\|_{L^2(0,4)}^2$, respectively.
\end{proof}

There is a weaker bound when $E_\Omega$ is merely bounded. Norm equivalence on $X$ gives $\|\partial_y V_\delta\|_{L^2_xL^\infty_y}\le C_X\|p_N\|$, so replacing $V_\delta$ by its endpoint values in the rescaled strips costs $O(\delta)$ in $L^2$ of $(x,r)$. Optimizing these amplitudes freely amounts to projecting $a_j$ onto $\Span\{a_1\}$ in $L^2(0,4)$. Thus
\[
 \liminf_{\eps\downarrow0} E_{W_\delta}^2
 \ge 1-\frac{(a_j,a_1)_{L^2(0,4)}^2}{\|a_j\|_{L^2(0,4)}^2\|a_1\|_{L^2(0,4)}^2}>0 .
\]
The profiles are linearly independent. Global convergence fixes the amplitudes at $Z'_j$, giving the larger limit in \Cref{tab:walllimits}.
\begin{table}[htbp]\centering\small
\caption{Relative near-wall flux error for a straight field with the shared profile $\chi_\delta$. Both rows follow by integration on $0<r<4$.}\label{tab:walllimits}
\begin{tabular}{@{}lrrr@{}}
\toprule
Mode $j$ & 2 & 3 & 4\\
\midrule
Projection bound with free amplitudes & $11.63\%$ & $17.23\%$ & $20.43\%$\\
Limit under global convergence & $16.00\%$ & $21.81\%$ & $24.90\%$\\
\bottomrule
\end{tabular}
\end{table}
The fixed space $X$ is the space left after factoring out $\chi_\delta$. A finite family of equal-width Gaussian translates generally lacks the constant function. Multiple $\eps$-dependent wall scales can also destroy uniform norm equivalence. Formula~\eqref{eq:wallsharp} concerns a single straight-field mode and does not account for coupling in curved fields.

\paragraph{Global rate}
Suppose that the entire microscopic flux space satisfies the profile restriction in \Cref{cor:wallsharp}, that $\chi_\delta Z_j\in\WW$, and that integration is exact. Then
\begin{equation}\label{eq:sharpfull}
 \lim_{\eps\downarrow0}\frac{E_\Omega}{\sqrt\delta}
 =\sqrt{2}\,\|a_j-a_1\|_{L^2(0,\infty)}
 =\frac{j-1}{\sqrt{j(j+1)}} .
\end{equation}
Indeed, let $h=u_N-\eps Z_j\chi_\delta$, $e=w_j-\chi_\delta$, and $\eta(y)=\int_0^1 Z'_j Dh\dd x/\eps$.
Then $\eta=\chi_\delta F$ with $F\in X$. Bounding $F$ first on $I$ and using norm equivalence and $\delta\|\chi'_\delta\|_\infty\le2$ gives
$\|\eta\|_\infty+\delta\|\eta'\|_\infty\le C_X\|Dh/\eps\|$.
Integrating by parts yields $\eta=(j\pi)^2\int_0^1 Z_jh\dd x/\eps$.
Galerkin orthogonality and the estimates $\|e\|_{L^1}=O(\delta)$ and $\|e'\|_{L^1}=O(1)$ yield
\[
 \|Dh/\eps\|^2\le\frac{\|h\|_\eps^2}{\eps}
 =(e,\eta)+(\delta/j)^2(e',\eta')\le C_{X,j}\delta\|Dh/\eps\| .
\]
Hence $\|p_N-Z'_j\chi_\delta\|=O(\delta)$. The two exponential tails have exponentially small overlap, so $\|e\|^2=2\delta\int_0^\infty(e^{-r}-e^{-jr})^2\dd r+o(\delta)$. Since $\|p\|\to1$, this proves \eqref{eq:sharpfull}. The global error thus decays as $\eps^{1/4}$ while the near-wall error approaches a positive constant. Using $\chi_{\delta/j}Z_j$ instead gives exact representation.

\subsection{Geometry-adapted wall corrections and interior neural enrichment}\label{sec:space}
The wall geometry suggests how to correct a known mismatch in decay lengths. For interior features of unknown location we use residual marking and local source samples. In both cases we retain the background functions and solve jointly for all coefficients.

\subsubsection{Modes from the frozen wall metric}\label{sec:wallgeo}
Generalize \eqref{eq:tau} to an integer frequency $m\ge1$ by setting
\begin{equation}\label{eq:multicurve}
 \tau=x+\frac{\beta}{\pi}(x^2-x)\cos(m\pi z),\qquad
 b=\frac{(-\tau_z,\tau_x)^\tr}{|\nabla\tau|},\qquad |\beta|<\pi .
\end{equation}
Let $U(\tau,z)=u(x,z)$ and $a=|\nabla\tau|^2/\tau_x$. The volume density is $1/\tau_x$ and $Du=\vartheta U_z$ with $\vartheta=\tau_x/|\nabla\tau|$. The chain rule gives the energy in field-line coordinates as
\[
 \int_0^1\!\!\int_0^1
 \left(a U_\tau^2+2\frac{\tau_z}{\tau_x}U_\tau U_z+
 \frac{\tau_z^2}{\tau_x|\nabla\tau|^2}U_z^2+
 \frac{1}{\eps a}U_z^2\right)\dd\tau\dd z .
\]
Denote the left and right walls by $-$ and $+$, and their distances in label space by $d_-=\tau$ and $d_+=1-\tau$. Since $\tau_z=0$ on either wall, freezing the coefficients there in the transverse direction gives the homogeneous layer equation
\[
 -a_\pm U_{dd}-\eps^{-1}\partial_z(a_\pm^{-1}U_z)=0,\qquad
 a_\pm(z)=1\pm\frac{\beta}{\pi}\cos(m\pi z).
\]
Substituting $U=e^{-\sqrt{\lambda/\eps}\,d}Z(z)$ yields
\begin{equation}\label{eq:wallpencil}
 -\frac{\dd}{\dd z}\left(a_\pm^{-1}\frac{\dd Z}{\dd z}\right)
   =\lambda a_\pm Z,\qquad Z'(0)=Z'(1)=0 .
\end{equation}
The change of variable $y_\pm(z)=\int_0^za_\pm(s)\dd s=z\pm\beta\sin(m\pi z)/(m\pi^2)$ maps $[0,1]$ onto itself and satisfies $a_\pm^{-1}\partial_z=\partial_{y_\pm}$. Hence $\lambda_j^\pm=(j\pi)^2$ and $Z_j^\pm=\cos(j\pi y_\pm)$. The decay length in $d_\pm$ is $\delta/j$. In terms of physical inward normal distance $n$, $d_\pm=a_\pm(z)n+O(n^2)$, so the physical thickness is approximately $\delta/(j a_\pm(z))$.

For a microscopic background with common factor $\chi_\delta$, we add the functions
\begin{equation}\label{eq:wallpatch}
 \psi_{j,\pm}=(1-d_\pm)\bigl(e^{-d_\pm/\delta}-e^{-j d_\pm/\delta}\bigr)
                  \cos(j\pi y_\pm(z)),\qquad j\ge2 .
\end{equation}
At $d_\pm=\delta r$ the exponential difference is $a_j(r)-a_1(r)$. It vanishes at the wall and vanishes identically for $j=1$. The linear factor enforces the opposite wall trace. The frozen model motivates these functions, whose coefficients we determine in the full variable-coefficient problem.

The modes $Z_j^\pm$ have zero mean with respect to $a_\pm\dd z$ but generally have nonzero mean with respect to $\dd z$. Subtracting the latter may change the trial space. We next show that retaining the original modes preserves injectivity.
\begin{lemma}[wall corrections and the discrete kernel]\label{lem:wallinj}
Suppose $\WW_0$ is spanned by finitely many products of transverse functions with ordinary cosine modes $\cos(k\pi z)$ for positive integers $k$. If $\WW$ augments $\WW_0$ by finitely many functions from \eqref{eq:wallpatch}, then $D$ is injective on $\WW$.
\end{lemma}
\begin{proof}
If $Dw=0$, then for almost every fixed $\tau$ the function $w(\tau,z)$ is constant in $z$. For $\beta=0$ this constant is zero by the zero-mean property. Otherwise collect the coefficients for each wall and frequency. Set $\zeta=e^{\mathrm i\pi z}$ and $c=\beta/(2m\pi)$. Constants and ordinary cosines are Laurent polynomials in $\zeta$, whereas
\[
 2\cos(j\pi y_\pm)=\zeta^j e^{\pm jc(\zeta^m-\zeta^{-m})}
                  +\zeta^{-j}e^{\mp jc(\zeta^m-\zeta^{-m})}.
\]
The identity expressing $w$ as a constant extends analytically to $\mathbb C\setminus\{0\}$. Suppose a wall coefficient is nonzero and choose the largest such frequency $j$. Divide by $e^{j|c|(\zeta^m-\zeta^{-m})}$ and let $\zeta\to+\infty$ on the real axis. All terms except $A\zeta^j+B\zeta^{-j}$ decay faster than any negative power. Thus $A=B=0$, contradicting the choice of $j$. Only ordinary cosines remain, so the constant is zero.
\end{proof}
\Cref{lem:wallinj} concerns the exact space. With quadrature we still check the numerical rank of the parallel derivatives and retain the macroscopic gradient projection in the reference inverse.

\subsubsection{Nonseparable neural enrichment}\label{sec:feature}
After $k$ batches, let
\[
 \HH_k=\HH_0\oplus\Span\{\phi_i\}_{i=1}^{m_g},\qquad
 \WW_k=\WW_0\oplus\Span\{\psi_i\}_{i=1}^{m_w}.
\]
We use these direct sums after verifying that the new functions increase the rank by $m_g$ and $m_w$ relative to the initial spaces. Pairing selected transverse profiles with prescribed axial modes avoids taking a Cartesian product over all new and old coordinates. Once the hidden parameters are fixed, the Galerkin system determines $m_g+m_w$ new linear coefficients together with the existing ones.

Take $\tau=(t,s)\in\Sigma=(0,1)^2$. For a unit normal $\boldsymbol\alpha=(\alpha_1,\alpha_2)$ define
\[
\begin{aligned}
 X&=\alpha_1(t-\tfrac12)+\alpha_2(s-\tfrac12),&
 Y&=-\alpha_2(t-\tfrac12)+\alpha_1(s-\tfrac12),\\
 \zeta&=\frac{X-C_*(Y)}{H_*(Y)},&
 H_*(Y)&>0.
\end{aligned}
\]
For a straight ridge of constant width, $C_*$ and $H_*$ are constant and $\zeta$ is affine in $\tau$. For a curved band or a varying width, we fit the centerline $C_*$ and width $H_*$ in the $X$ direction from local samples. We then fix the map $(X,Y)\mapsto\zeta$ and apply an activation $\sigma$. The microscopic features are
\begin{equation}\label{eq:microfeature}
 \psi_{j}(x,t,s)=Z_j(x)\,\chi_{\delta_j}(t)\chi_{\delta_j}(s)\,\sigma(\zeta),
 \qquad \delta_j=\frac{\sqrt\eps}{j\pi}.
\end{equation}
Lipschitz continuity of $C_*,H_*$ on the range of $Y$, $\inf H_*>0$, and local Lipschitz continuity of $\sigma$ give $H^1$ functions with zero sidewall trace. We use $\sigma(\zeta)=\exp(-\zeta^2)$. The new functions have zero axial mean, so adding them to a zero-mean background preserves injectivity. For a background constrained at one end, we must impose the same condition on the new functions or check injectivity separately.

To see the role of $\delta_j$, expand $u=g+\eps\sum_{j\ge1}w_j Z_j$ in a straight field. For $j\ge1$,
\[
 w_j-\frac{\eps}{(j\pi)^2}\Delta_\tau w_j=\int_0^1 f_\eps Z_j\dd x .
\]
When variation near a flat wall is predominantly normal, the decaying solution of the homogeneous half-space equation is proportional to $e^{-n/\delta_j}$. This is the modal decay in the straight-field expansion in \cite{linzhou}. Coupling in curved fields can modify this approximation.

The macroscopic equation is elliptic in the transverse variables. For a straight ridge we construct its correction from a second primitive of the source profile. Let $I_t,I_s$ denote linear interpolation at the two endpoints in the indicated coordinate, and set
\begin{equation}\label{eq:macrofeature}
 \phi(t,s)=h^2(I-I_t)(I-I_s)\Phi\big((X-c)/h\big),\qquad -\Phi''=\sigma .
\end{equation}
Before the trace correction, $-\Delta_\tau(h^2\Phi)=\sigma$ since $\boldsymbol\alpha$ has unit norm. Subtracting the edge interpolants and restoring the corner interpolant gives zero trace. Axial independence yields $D\phi=0$.

For curved profiles we differentiate the fitted map analytically. Writing $V_*=C_*'+(X-C_*)(\log H_*)'$, we have
\begin{equation}\label{eq:derivative}
  \nabla_{t,s}\zeta=\frac{1}{H_*}
  \begin{pmatrix}\alpha_1+\alpha_2V_*\\\alpha_2-\alpha_1V_*\end{pmatrix}.
\end{equation}
Normalizing this vector on the centerline gives the local unit normal. The local normal width is $H_*/\sqrt{1+(C_*')^2}$. We specify how to estimate these parameters in \Cref{sec:parameters}.

\subsection{Error indicators, marking, and stopping tests}\label{sec:adaptive}
Greedy dictionary methods use residuals to select individual functions~\cite{siegelgreedy}. Neural Galerkin methods for evolution problems combine tangent-space projection and active sampling~\cite{brunaNG}. We use a residual correction to locate unresolved regions and an independent test solution to estimate output errors.

\subsubsection{Errors resolved by a finite test space}\label{sec:adaptiveidentity}
Let $u_k$ be the Galerkin solution in the current trial space $V_k$. In an auxiliary finite-dimensional space $Y\subset V$, solve
\begin{equation}\label{eq:auxiliary}
 a_\eps(d_Y,z)=\ell_\eps(z)-a_\eps(u_k,z),\qquad z\in Y.
\end{equation}
If $Y\subseteq V_k$, exact integration and solution give a zero right-hand side. Thus a useful $Y$ must contain directions outside $V_k$.

\begin{proposition}[residual correction and enrichment]\label{prop:correction}
For $\eps>0$ and exact integration, let $P_U^\eps$ denote the energy projection onto $U$ and $e_k=u^\eps-u_k$. Then
\[
 d_Y=P_Y^\eps e_k,\qquad \|d_Y\|_\eps\le\|e_k\|_\eps .
\]
For a proposed enrichment space $E$, let $Z=(I-P_{V_k}^\eps)E$ and recompute the Galerkin solution in $V_{k+1}=V_k+E$. Then
\begin{equation}\label{eq:gain}
 \|e_k\|_\eps^2-\|e_{k+1}\|_\eps^2
 =\|u_{k+1}-u_k\|_\eps^2=\|P_Z^\eps e_k\|_\eps^2 .
\end{equation}
In particular, if $Y\subseteq V_{k+1}$, the decrease in squared energy error is at least $\|d_Y\|_\eps^2$.
\end{proposition}
\begin{proof}
The right-hand side of \eqref{eq:auxiliary} equals $a_\eps(e_k,z)$, which proves the first assertion. Since $e_k\perp_{a_\eps}V_k$ and $V_{k+1}=V_k\oplus_{a_\eps}Z$, we have $u_{k+1}-u_k=P_{V_{k+1}}^\eps e_k=P_Z^\eps e_k$. The result follows by orthogonality and monotonicity of the projection norm under inclusion.
\end{proof}
In practice $d_Y$ generates only a few new functions, so $Y\subseteq V_{k+1}$ rarely holds. Identity~\eqref{eq:gain} ensures monotonicity of the energy error for exact nested Galerkin solves. The parallel flux error and local relative errors can increase. If $u_Y$ is the Galerkin solution in $Y$, then $d_Y=u_Y-P_Y^\eps u_k$. Using $u_Y-u_k$ instead includes the extra term $-(I-P_Y^\eps)u_k$ when the existing local functions lie outside $Y$.

\subsubsection{Component selection and marking}\label{sec:marking}

For a straight field with the normalization \eqref{eq:cos}, the transverse bilinear form for mode $j$ is
\begin{equation}\label{eq:modeform}
\begin{aligned}
 b_j(v,z)&=\mu_j(v,z)_\Sigma+\lambda_j(\nabla_\tau v,\nabla_\tau z)_\Sigma,\\
 (\mu_j,\lambda_j)&=
 \begin{cases}(0,1),&j=0,\\(1,\eps/(j\pi)^2),&j\ge1.\end{cases}
\end{aligned}
\end{equation}
The index $j=0$ refers to the macroscopic component and $j\ge1$ to the microscopic modes.

Take $b=(1,0,0)^\tr$ and the axial basis $1,Z_1,Z_2$. Write $v_{0,k}=g_k$ and let $v_{j,k}$ be the microscopic coefficient functions. In an independent transverse test space solve
\[
\begin{aligned}
 b_j(d_j,z)&=(f_j,z)_\Sigma-b_j(v_{j,k},z),\qquad j=0,1,2,\\
 f_0&=\int_0^1 f_\eps\dd x,\qquad f_j=\int_0^1 f_\eps Z_j\dd x \quad (j>0).
\end{aligned}
\]
In the scaled variables $d_Y=d_0+\eps\sum_{j=1}^2d_j Z_j$. By orthogonality of the axial derivatives, $\|D d_Y/\eps\|^2=\sum_{j=1}^2\|d_j\|_\Sigma^2$. Any microscopic enrichment with zero axial mean leaves the macroscopic solution unchanged, and
\[
 \|\nabla_\perp (u^\eps-u_k)\|^2
 \ge\left\|\nabla_\tau\left(\int_0^1 u^\eps\dd x-g_k\right)\right\|_\Sigma^2 .
\]
Here $B=0$, so changes in the macroscopic space also leave $p_N$ unchanged. In this decoupled example we allocate degrees of freedom to meet joint accuracy targets for temperature, gradients, and flux. Curved fields can introduce macroscopic--microscopic coupling.

Let $\widehat e_v$ denote the relative difference between the current and independent test solutions for quantity $v$, normalized by the test solution norm. For the wall flux take the larger difference $\widehat e_{p,W}$ over two quadrature rules. We use the indicators
\begin{equation}\label{eq:allocation}
 \eta_g=\frac{\|\nabla_\tau d_0\|_\Sigma}{\|\nabla_\perp u_k\|},\qquad
 \eta_w=\max\left\{
 \frac{(\sum_{j=1}^2\|d_j\|_\Sigma^2)^{1/2}}{\|p_k\|},
 \widehat e_p,\widehat e_{p,W}\right\}.
\end{equation}
All denominators are nonzero in the tests. In \Cref{sec:local} we allocate eight degrees of freedom per batch. Let $\theta$ be the online tolerance. If both indicators fall at or below $\theta$ but a relative difference in temperature rise, transverse gradient, or energy exceeds $\theta$, reset $\eta_g$ to the largest of those three differences. Write $n_g,n_w$ for the numbers of macroscopic and microscopic transverse profiles. Each microscopic profile enters both axial modes, so $n_g+2n_w=8$. We choose
\[
 (n_g,n_w)=
 \begin{cases}
 (4,2),&\min(\eta_g,\eta_w)>\theta,\quad 1/2\le\eta_g/\eta_w\le 2,\\
 (8,0),&\text{otherwise if }\eta_g>\eta_w,\\
 (0,4),&\text{otherwise}.
 \end{cases}
\]
For component $\ell\in\{g,w\}$, define the cell mass by
\[
 \rho_g=|\nabla_\tau d_0|^2,\qquad
 \rho_w=|d_1|^2+|d_2|^2,\qquad
 m_\ell(T)=\int_T\rho_\ell\dd\tau .
\]
Partition the cross section into $12\times12$ equal squares. Exclude the outermost ring to reduce the influence of the wall layers on interior localization. For each selected component, mark the remaining cells in decreasing order of $m_\ell(T)$ until their combined mass reaches a prescribed fraction of the interior mass ($50\%$ for a single straight ridge). Let $\mathcal M_\ell$ be their union. We check the near-wall flux separately.

\subsubsection{From marked cells to neural parameters}\label{sec:parameters}
We first specify a geometric model, such as a straight ridge or a band centered on a graph. The correction identifies where to sample. Within the marked region we estimate the orientation, center, and width from the correction field or the local source values.

\paragraph{One straight ridge}
Set $I_g=\{0\}$ and $I_w=\{1,2\}$. For each selected component use the principal eigenvector of the gradient structure tensor on $\mathcal M_\ell$ as the ridge normal,
\begin{equation}\label{eq:ridgeaxis}
 A_\ell=\int_{\mathcal M_\ell}\sum_{j\in I_\ell}
 \nabla_\tau d_j\,(\nabla_\tau d_j)^\tr\dd\tau,\qquad
 \widehat{\boldsymbol\alpha}_\ell\in
 \operatorname*{arg\,max}_{|\boldsymbol a|=1}\boldsymbol a^\tr A_\ell\boldsymbol a .
\end{equation}
If the $d_j$ vary only in one common normal direction and at least one gradient is nonzero, the range of $A_\ell$ is exactly the line spanned by this normal. Choose the sign so that the component of largest magnitude is positive. Set $X=\widehat{\boldsymbol\alpha}_\ell^\tr(\tau-\tfrac12\mathbf1)$ and write
$\langle v\rangle_\ell=\int_{\mathcal M_\ell}v\rho_\ell\dd\tau/\int_{\mathcal M_\ell}\rho_\ell\dd\tau$.
The weighted mean and standard deviation give the center and baseline width,
\begin{equation}\label{eq:ridgewidth}
 \widehat c_\ell=\langle X\rangle_\ell,\qquad
 \widehat h_\ell=\min\left\{\tfrac15,\max\left\{\tfrac1{128},
 2\sqrt{\langle(X-\widehat c_\ell)^2\rangle_\ell}\right\}\right\}.
\end{equation}
We reject directions based on fewer than 16 quadrature points, mass below $10^{-24}$, or eigenvalues $\gamma_1\ge\gamma_2$ of $A_\ell$ satisfying $\gamma_1=0$ or $(\gamma_1-\gamma_2)/\gamma_1<0.15$.
Suppress the component index and let $k$ count earlier batches for this component. For candidate $i$ take $(c_i,h_i)=(\widehat c+a_i\widehat h,b_i\widehat h)$. Use the first $n_\ell$ pairs $(a_i,b_i)$ in the appropriate row below, taking the negative sign first in each pair of offsets. Write $r_k=2^{(1-k)/2}$.
\[
\begin{aligned}
 k=0:\quad &(0,\tfrac12),\ (0,1/\sqrt2),\ (0,1),\ (0,\sqrt2),\
             (\pm\tfrac12,\tfrac12),\ (\pm1,1),\\
 k\ge1:\quad &(\pm\tfrac14,\tfrac12 r_k),\ (\pm\tfrac12,r_k),\
             (\pm\tfrac34,\tfrac34 r_k),\ (\pm\tfrac54,r_k).
\end{aligned}
\]
Use \eqref{eq:macrofeature} or \eqref{eq:microfeature} with the resulting parameters and solve for all coefficients. Repeat marking and estimation after each batch.

\paragraph{Curved heating bands}
For a curved heating band parameterized as a graph $X=C_*(Y)$, we sample the local source along transverse slices through the marked region to estimate the centerline $C_*(Y)$ and width $H_*(Y)$, and differentiate the fitted map via \eqref{eq:derivative} to obtain the local normal. In the open flux tube of \Cref{sec:tubecase}, a known boundary factor allows direct estimation of the centerline and width from the peak position and full width at half maximum of the upstream source along each marked row.

\paragraph{Stopping test}
First check the algebraic residual and the change under quadrature refinement at fixed space as in \Cref{sec:discreteerror}. If both pass, let $\eta_\Omega$ be the maximum global relative difference in temperature rise, parallel flux, transverse gradient, total flux, and energy norm. Compute the relative differences $w_{16},w_{24}$ in the near-wall parallel flux with 16 and 24 quadrature points per subinterval. In the straight-field tests, accept the solution if
\begin{equation}\label{eq:accept}
 \eta_{\max}=\max\{\eta_\Omega,w_{16},w_{24}\}\le\theta,\qquad
 |w_{16}-w_{24}|\le\theta_W .
\end{equation}
Otherwise apply \eqref{eq:allocation}. Stop and report the cause if a direction is indeterminate, the enriched space loses numerical rank, the error stagnates, or the budget is exhausted. See \Cref{sec:local} for test spaces and tolerances. A finite test space can miss a feature absent from the trial space, so we validate the results separately against an independent reference.

\subsection{Equal-power heating and transverse source approximation}\label{sec:tubeverify}
In the sheared tube \eqref{eq:tubemap}, the cumulative power difference between the two sources \eqref{eq:tubesources} vanishes at both ends. Define
\begin{equation}\label{eq:tubetarget}
 Q_*(x,\tau)=\lambda(x)\int_0^x(S_+-S_-)(\xi,\tau)\dd\xi
 =\frac{2a}{\pi}\lambda(x)H(\tau)\sin(\pi x).
\end{equation}
\begin{proposition}[heat flux difference at finite anisotropy]\label{prop:tubebound}
Let $J_\eps(v)=\|Dv+Q_*\|^2+\eps\|\nabla_\perp v\|^2$. For any $v\in V$ such that $\rho=\sqrt{J_\eps(v)}/\|Q_*\|<1$,
\begin{equation}\label{eq:tubecert}
 \frac{\|-Dv-Q_\eps\|}{\|Q_\eps\|}\le\frac{\rho}{1-\rho^2}.
\end{equation}
If $H\in H^1_0(\Sigma)$, set
$w_0(x,\tau)=-\int_0^x\lambda(\xi)Q_*(\xi,\tau)\dd\xi$. Then
\begin{equation}\label{eq:tuberates}
 \|Q_\eps-Q_*\|\le\tfrac12\sqrt\eps\,\|\nabla_\perp w_0\|,\qquad
 0\le\|Q_*\|^2-(Q_\eps,Q_*)\le\eps\|\nabla_\perp w_0\|^2 .
\end{equation}
Under this zero-trace assumption, $\|u_+^\eps-u_-^\eps\|_{H^1(\Omega)}\asymp\eps$ as $\eps\downarrow0$.
\end{proposition}

\begin{proof}
Since $Q_*/\lambda$ vanishes at both ends, integration by parts gives $(S_+-S_-,v)=-(Q_*,Dv)$. Thus the scaled difference $z_\eps$ in \eqref{eq:tubediff} satisfies
\[
 (Dz_\eps,Dv)+\eps(\nabla_\perp z_\eps,\nabla_\perp v)=-(Q_*,Dv),\qquad v\in V .
\]
Using $Q_\eps=-Dz_\eps$ and expanding the squares yields
\[
 J_\eps(v)=\underbrace{\|Q_*\|^2-(Q_\eps,Q_*)}_{J_\eps(z_\eps)}
       +\|Dv+Q_\eps\|^2+\eps\|\nabla_\perp(v-z_\eps)\|^2 .
\]
By $J_\eps(z_\eps)\le J_\eps(v)$ and Cauchy--Schwarz,
$\|Q_\eps\|\ge(1-\rho^2)\|Q_*\|$. Bounding the numerator by $\sqrt{J_\eps(v)}$ proves \eqref{eq:tubecert}.

For $H\in H_0^1(\Sigma)$, $w_0\in V$ and $Dw_0=-Q_*$. Taking $v=w_0$ gives $0\le J_\eps(z_\eps)\le\eps\|\nabla_\perp w_0\|^2$. Returning to the identity for $J_\eps(w_0)$, substituting $J_\eps(z_\eps)=\|Q_*-Q_\eps\|^2+\eps\|\nabla_\perp z_\eps\|^2$ and completing the square gives
\[
 \|Q_\eps-Q_*\|^2+\eps\|\nabla_\perp(z_\eps-w_0/2)\|^2
 =\tfrac{\eps}{4}\|\nabla_\perp w_0\|^2 .
\]
It follows that $\|\nabla_\perp z_\eps\|$ remains bounded and $\|Dz_\eps\|\to\|Q_*\|>0$. The temperature estimate follows from the Poincar\'e inequality with zero sidewall trace and $u_+^\eps-u_-^\eps=z_\eps/\chi_\parallel$.
\end{proof}
With $v=\chi_\parallel(u_{N,+}-u_{N,-})$, estimate~\eqref{eq:tubecert} applies even if the two discrete temperatures belong to different conforming spaces. Using numerical quadrature for its right-hand side requires a quadrature error bound for rigorous certification.

By \eqref{eq:tuberates}, for $H\in H_0^1(\Sigma)$ the temperatures approach one another while their parallel heat fluxes differ by $Q_*\ne0$ in the limit. A signed integral check follows from \eqref{eq:tubetarget},
\[
 \int_\Omega Q_*/\lambda=\frac{4a}{\pi^2}\int_\Sigma H,\qquad
 \left|\int_\Omega (Q_\eps-Q_*)/\lambda\right|
 \le\tfrac12\sqrt\eps\,\|1/\lambda\|\|\nabla_\perp w_0\|.
\]
If the two loads share the spaces of \Cref{sec:block} and integration is exact, the macroscopic load difference vanishes. By \eqref{eq:schur}, for fixed spaces $-\chi_\perp(p_{N,+}-p_{N,-})$ then tends to the $L^2$ projection of $Q_*$ onto $D\WW$. We can solve the difference equation directly and check the result against subtraction of the two outputs.

\paragraph{Doubled rate for a weighted heat flux functional}
For fixed $\eps>0$ we measure the component of the heat flux difference along its limiting profile. Define
\begin{equation}\label{eq:weightedgoal}
 \mathcal F(Q)=(Q,Q_*),\qquad
 b_\eps(v,w)=\eps a_\eps(v,w)
 =(Dv,Dw)+\eps(\nabla_\perp v,\nabla_\perp w).
\end{equation}
Write $\|v\|_{b_\eps}^2=b_\eps(v,v)$. The difference equation in the proof of \Cref{prop:tubebound} gives
\[
 \mathcal F(-Dv)=(S_+-S_-,v)=b_\eps(z_\eps,v),\quad v\in V .
\]
Hence $\mathcal F(Q_\eps)=\|z_\eps\|_{b_\eps}^2>0$. The dual solution for this functional is $z_\eps$ itself. We apply the Galerkin output identity for symmetric, self-dual problems~\cite{pateraRozza}.

\begin{proposition}[weighted flux error and gain from enrichment]\label{prop:goal}
For the tube \eqref{eq:tubemap} and sources \eqref{eq:tubesources}, fix $\eps>0$. Assume exact integration and exact Galerkin solves in a common conforming space $V_N\subset V$. Let $z_{\eps,N}=\chi_\parallel(u_{N,+}-u_{N,-})$ and $Q_{\eps,N}=-Dz_{\eps,N}$. Then
\begin{align}
 \mathcal F(Q_\eps)-\mathcal F(Q_{\eps,N})
 &=\|z_\eps-z_{\eps,N}\|_{b_\eps}^2 \label{eq:goalerror}\\
 &=\|Q_\eps-Q_{\eps,N}\|^2+
 \eps\|\nabla_\perp(z_\eps-z_{\eps,N})\|^2 .\notag
\end{align}
If $V_N\subset V_{N'}$, then
\begin{equation}\label{eq:goalgain}
 \mathcal F(Q_{\eps,N'})-\mathcal F(Q_{\eps,N})
 =\|z_{\eps,N'}-z_{\eps,N}\|_{b_\eps}^2 .
\end{equation}
\end{proposition}
\begin{proof}
The discrete temperature difference satisfies the Galerkin equation for the difference of the sources. For $e=z_\eps-z_{\eps,N}$ we have $b_\eps(e,z_{\eps,N})=0$, whence
$\mathcal F(-De)=b_\eps(z_\eps,e)=b_\eps(e,e)$. On nested spaces, $b_\eps(z_{\eps,N'}-z_{\eps,N},z_{\eps,N})=0$ gives \eqref{eq:goalgain} by the same argument.
\end{proof}

Thus an $O(N^{-s})$ relative energy error gives an $O(N^{-2s})$ relative functional error. This doubling follows from the choice of weight. No such rate follows for the flux field in $L^2$ or for relative errors near the wall.

For any conforming approximation $v\in V$ define the residual $\mathcal R_v(w)=(S_+-S_-,w)-b_\eps(v,w)$. Expanding the square gives
\begin{equation}\label{eq:goalresidual}
\begin{aligned}
 \mathcal F(Q_\eps)-\mathcal F(-Dv)-\mathcal R_v(v)
 &=\|z_\eps-v\|_{b_\eps}^2\\
 &=J_\eps(v)-J_\eps(z_\eps).
\end{aligned}
\end{equation}
For an exact Galerkin solution $\mathcal R_v(v)=0$. Otherwise this term accounts explicitly for the residual.

If $H\in H_0^1(\Sigma)$, \eqref{eq:tuberates} gives two bounds independent of a reference solution,
\[
\begin{aligned}
 \max\{0,J_\eps(z_{\eps,N})-\eps\|\nabla_\perp w_0\|^2\}
 &\le \mathcal F(Q_\eps)-\mathcal F(Q_{\eps,N})\\
 &\le J_\eps(z_{\eps,N}).
\end{aligned}
\]
The upper bound retains the bias $J_\eps(z_\eps)$ even for negligible discretization error. In \Cref{sec:goalrates} we therefore check the doubled rate against an independent reference solution at the same $\eps$.

\paragraph{Resolution of the transverse source}
Define the axial primitive $\phi_\parallel$ by
\[
 \phi_\parallel'(x)=-\tfrac{2a}{\pi}\lambda(x)^2\sin(\pi x),\qquad
 \int_0^1\phi_\parallel(x)\dd x=0 .
\]
Set $q_*(x)=\tfrac{2a}{\pi}\lambda(x)\sin(\pi x)$ and $c=\|q_*\|_{L^2(0,1)}$. Then $Q_*=q_* H$ and $-D(\phi_\parallel h)=q_* h$ for every $h\in H_0^1(\Sigma)$.

\begin{theorem}[transverse approximation and the heat flux difference]\label{thm:tubeapprox}
Under the hypotheses of \Cref{prop:goal}, let $H\in L^2(\Sigma)$ and write $\|\cdot\|_\Sigma$ for the $L^2(\Sigma)$ norm. Suppose a finite-dimensional space $X\subset H_0^1(\Sigma)$ satisfies $\phi_\parallel X\subset V_N$ and, for all $v\in V_N$, $(Dv)(x,\cdot)\in X$ for almost every $x$. Set
\[
 d_X=\inf_{h\in X}\|H-h\|_\Sigma,\qquad
 U_X=\inf_{h\in X}\left(c^2\|H-h\|_\Sigma^2+
                 \eps\|\nabla_\perp(\phi_\parallel h)\|^2\right).
\]
Then $c^2d_X^2\le\|Q_*-Q_{\eps,N}\|^2\le J_\eps(z_{\eps,N})\le U_X$. If $H\in H_0^1(\Sigma)$, then
\begin{equation}\label{eq:tubebounds}
\begin{aligned}
 \left(c d_X-\tfrac12\sqrt\eps\,\|\nabla_\perp w_0\|\right)_+
 &\le \|Q_\eps-Q_{\eps,N}\|\\
 &\le \sqrt{J_\eps(z_{\eps,N})-J_\eps(z_\eps)}
 \le \sqrt{U_X}.
\end{aligned}
\end{equation}
For any $H\in L^2(\Sigma)$ as in \eqref{eq:tubesources}, if $X$ is fixed and both space conditions hold as $\eps\downarrow0$, then
\begin{equation}\label{eq:tubelimit}
 \lim_{\eps\downarrow0}\frac{\|Q_\eps-Q_{\eps,N}\|}{\|Q_\eps\|}
 =\frac{d_X}{\|H\|_\Sigma}.
\end{equation}
\end{theorem}
\begin{proof}
Let $P_X$ be the $L^2(\Sigma)$ orthogonal projection onto $X$. The volume element is $\dd x\dd\tau$, so projection on each cross section gives
\[
 \|Q_*-Q_{\eps,N}\|^2
 =c^2d_X^2+\|q_*P_XH-Q_{\eps,N}\|^2 .
\]
This proves the lower bound relative to $Q_*$. By \eqref{eq:goalresidual} and Galerkin best approximation, $z_{\eps,N}$ minimizes $J_\eps$ over $V_N$. Comparison with $\phi_\parallel h$ and minimization over $h\in X$ give the upper bound. The lower estimate in \eqref{eq:tubebounds} follows by the reverse triangle inequality and \eqref{eq:tuberates}, and the upper estimate by \eqref{eq:goalerror} and \eqref{eq:goalresidual}.

For $H\in L^2(\Sigma)$ take any $h\in C_c^\infty(\Sigma)$. By \eqref{eq:goalresidual},
\[
\begin{aligned}
 \|Q_\eps-Q_*\|^2\le J_\eps(z_\eps)
 &\le J_\eps(\phi_\parallel h)\\
 &=c^2\|H-h\|_\Sigma^2+\eps\|\nabla_\perp(\phi_\parallel h)\|^2 .
\end{aligned}
\]
Letting $\eps\downarrow0$ and then using density gives $Q_\eps\to Q_*$. For fixed $X$, taking $h=P_XH$ in $U_X$ and using the orthogonal decomposition above gives
\[
 \|q_*P_XH-Q_{\eps,N}\|^2\le\eps\|\nabla_\perp(\phi_\parallel P_XH)\|^2\to0.
\]
Since $\|Q_*\|=c\|H\|_\Sigma>0$, \eqref{eq:tubelimit} follows.
\end{proof}

\begin{corollary}[gain from transverse enrichment]\label{cor:tubegain}
Suppose $X\subset X'$ and the corresponding nested Galerkin spaces satisfy the assumptions of \Cref{thm:tubeapprox}. Let $A_X=\|\nabla_\perp(\phi_\parallel P_XH)\|^2$ and $\Delta\mathcal F=\mathcal F(Q_{\eps,N'})-\mathcal F(Q_{\eps,N})$. Then
\begin{equation}\label{eq:gainX}
 -\eps A_{X'}\le
 \Delta\mathcal F-c^2\|(P_{X'}-P_X)H\|_\Sigma^2
 \le\eps A_X .
\end{equation}
\end{corollary}
\begin{proof}
Taking $h=P_XH$ in $U_X$ gives $0\le J_\eps(z_{\eps,N})-c^2d_X^2\le\eps A_X$. Subtract the corresponding bounds for $X'$ and use $\Delta\mathcal F=J_\eps(z_{\eps,N})-J_\eps(z_{\eps,N'})$ and $d_X^2-d_{X'}^2=\|(P_{X'}-P_X)H\|_\Sigma^2$.
\end{proof}

Bounds~\eqref{eq:tubebounds} and~\eqref{eq:gainX} hold separately for each space. Even if $X$ varies with $\eps$, convergence of the heat flux difference follows from the bound $\sqrt{U_X}$ whenever some $h_\eps\in X$ satisfies
$\|H-h_\eps\|_\Sigma+\sqrt\eps\,\|\nabla_\perp(\phi_\parallel h_\eps)\|\to0$.

\begin{corollary}[transverse spaces with exponential endpoint corrections]\label{cor:movingsource}
In the sheared tube \eqref{eq:tubemap} with sources \eqref{eq:tubesources}, let $X_\eps$ be the tensor product of a fixed number of sines and the four corrections in \eqref{eq:globalcorrections} on each transverse axis. Replace the two functions containing exponentials by $1-y$ and $y$ to obtain the limiting space $X_0\subset L^2(\Sigma)$, used only for projection. Suppose $0\ne H\in H_0^1(\Sigma)$ and each $X_\eps$ satisfies the space conditions of \Cref{thm:tubeapprox}. Then
\begin{equation}\label{eq:movingsource}
 \frac{\|Q_\eps-Q_{\eps,N}\|}{\|Q_\eps\|}
 =\frac{\|(I-P_{X_0})H\|_\Sigma}{\|H\|_\Sigma}+O(\eps^{1/4}).
\end{equation}
The conclusion holds if the same fixed set of profiles in $H_0^1(\Sigma)$ is added to both $X_\eps$ and $X_0$, provided that the limiting columns are linearly independent and the enriched spaces still satisfy the space conditions.
\end{corollary}
\begin{proof}
Each exponential endpoint correction lies within $O(\sqrt\delta)$ of its limit in $L^2$, and its first derivative has norm $O(\delta^{-1/2})$. The product functions obey the same estimates. The four limiting univariate polynomials are linearly independent. A finite sine sum that equals a polynomial on $(0,1)$ agrees with it everywhere by analyticity. Periodicity and the endpoint values then force the polynomial to vanish. Thus the limiting product functions are independent. Write $L_\eps$ for the map from coefficients to transverse functions. With a fixed number of columns, $\|L_\eps-L_0\|_{\ell^2\to L^2}=O(\sqrt\delta)$ and $(L_\eps^*L_\eps)^{-1}$ is uniformly bounded for small $\eps$. Using $P_{X_\eps}=L_\eps(L_\eps^*L_\eps)^{-1}L_\eps^*$ gives
\[
 \|P_{X_\eps}-P_{X_0}\|_{L^2\to L^2}=O(\sqrt\delta),\qquad
 \|\nabla_\perp(\phi_\parallel P_{X_\eps}H)\|=O(\delta^{-1/2}).
\]
By the cross-sectional decomposition in the proof of \Cref{thm:tubeapprox},
\[
\begin{aligned}
 \|Q_{\eps,N}-q_*P_{X_0}H\|
 &\le \sqrt\eps\,\|\nabla_\perp(\phi_\parallel P_{X_\eps}H)\|
 +c\|(P_{X_\eps}-P_{X_0})H\|_\Sigma\\
 &=O(\eps^{1/4}).
\end{aligned}
\]
Now use \eqref{eq:tuberates} and $\|Q_*\|=c\|H\|_\Sigma>0$. The same argument applies after adding fixed profiles.
\end{proof}
This proof requires a nonsingular limiting Gram matrix. Additional corrections with distinct scales but identical limits at the same endpoint, or neural functions refitted as $\eps$ varies, require a separate stability and convergence analysis.

\FloatBarrier

\section{Fast quadrature, assembly, and preconditioning}\label{sec:implementation}

The background space admits a tensor representation. Enrichment changes the
operator in two ways. New microscopic functions introduce additional rows
and columns, whereas new macroscopic functions also modify the Schur
complement on the original microscopic space. We exploit the low rank of
the latter change and apply the macroscopic gradient projection in both
the physical and reference energies.

\subsection{Dimensionwise quadrature}\label{sec:assembly}
\subsubsection{Matrix-free stiffness action in a sheared tube}\label{sec:action}
For the map \eqref{eq:tubemap}, let $v=\boldsymbol d'(x)$ and $k=(1+|v|^2)^{-1}$.
At fixed field-line labels $\tau=(t,s)$, the physical gradient and
parallel derivative are $(u_x-v_1u_t-v_2u_s,u_t,u_s)^\tr$ and
$\sqrt{k}\,u_x$, respectively. Since $\det F'=1$, the transverse and
parallel gradient inner products pull back to the metrics
\[
 M_\perp(x)=
 \begin{pmatrix}1-k&-v^\tr\\-v&I+vv^\tr\end{pmatrix},
 \qquad M_\parallel(x)=\operatorname{diag}(k,0,0).
\]
Index the coordinates $x,t,s$ by $\ell=0,1,2$. Let $V_\ell,V'_\ell$ be
the matrices of basis values and derivatives at the quadrature nodes,
$W_\ell$ the diagonal matrix of positive weights, and
$M_\ell=V_\ell^\tr W_\ell V_\ell$. Write $V_{\ell i}=V'_\ell$ for
$\ell=i$ and $V_{\ell i}=V_\ell$ otherwise. For each pair $i,j$, form
\[
 T_\ell^{ij}=V_{\ell i}^\tr W_\ell A_\ell^{ij} V_{\ell j},
 \qquad A_0^{ij}=\operatorname{diag}((M_\perp)_{ij}),
 \qquad A_1^{ij}=A_2^{ij}=I ,
\]
where the diagonal entries of $A_0^{ij}$ sample the metric along $x$.
Ordering the constant axial mode first gives the macroscopic block.
With a common product rule,
\[
 \begin{aligned}
 \begin{pmatrix}G&B\\B^\tr&C\end{pmatrix}
 &=\sum_{i,j=0}^2 T_0^{ij}\otimes T_1^{ij}\otimes T_2^{ij},\\
 \operatorname{diag}(0,K)
 &=\big((V'_0)^\tr W_0\operatorname{diag}(k)V'_0\big)
   \otimes M_1\otimes M_2 .
 \end{aligned}
\]
We apply the factors successively along each axis~\cite{kronbichlerSum}.
If the transverse mixed moments are exact, the zero traces imply
$V_\ell^\tr W_\ell V'_\ell=-(V'_\ell)^\tr W_\ell V_\ell$ for
$\ell=1,2$, reducing the nine terms to six. For general quadrature we
retain all nine terms and the computed mass matrices.

With $n_\ell$ nodes and $m_\ell$ basis functions per axis, let
$N=m_0m_1m_2$. The one-dimensional moments cost
$O(\sum_\ell n_\ell m_\ell^2)$ operations to assemble. Each stiffness
application costs $O(N\sum_\ell m_\ell)$ operations, with
$O(\sum_\ell m_\ell^2+N)$ storage for the factors and work vectors.
These counts exclude basis evaluation, load integration, and output.
If the quadrature mean of $v_1v_2$ vanishes, $G$ contains only two
Kronecker products and admits fast diagonalization using the transverse
stiffness and mass matrices. This simplification depends on the geometry.

To apply $S_\eps$ to $\mathbf v$, compute $\mathbf h=G^{-1}B\mathbf v$
and apply the transverse stiffness matrix to $(-\mathbf h,\mathbf v)$.
Multiply the microscopic component by $\eps$ and add $K\mathbf v$.
This procedure avoids forming the dense product $B^\tr G^{-1}B$.

\subsubsection{Separable sources and rotating Gaussian loads}
For \eqref{eq:tubesources}, the load moment of $Z(x)V(\tau)$ is
\[
 \frac{1}{\chi_\perp}
 \left(\int_0^1 (1\pm a\cos\pi x)Z(x)\dd x\right)
 \left(\int_\Sigma H(\tau)V(\tau)\dd\tau\right).
\]
Both heating profiles and their difference share the transverse integral,
even for a nonseparable $V$. For the rotating Gaussian loads in
\Cref{sec:axiscost}, we separate each cross section by Mehler's formula
and accumulate outer products of one-dimensional moments, as in
dimensionwise integration for tensor neural networks~\cite{tensorquad}.

Consider one Gaussian of unit amplitude at a fixed axial node.
Center the transverse coordinates and scale them by their marginal
standard deviations to obtain $z,w$. For correlation $\rho$, set
\[
 r=\sqrt{1-\rho^2},\qquad \lambda=\frac{\rho}{1+r},\qquad
 (\xi,\eta)=(z,w)/\sqrt r,\qquad
 \varphi_j(y)=\frac{e^{-y^2/2}H_j(y)}{\sqrt{2^j j!}},
\]
where $\exp(2yh-h^2)=\sum_{j\ge0}H_j(y)h^j/j!$.

\begin{proposition}[separation of a rotated Gaussian]\label{prop:mehler}
For $|\rho|<1$,
\[
 G=\exp\!\left(-\frac{z^2-2\rho zw+w^2}{2r^2}\right)
  =\sqrt{1-\lambda^2}\sum_{j=0}^\infty\lambda^j\varphi_j(\xi)\varphi_j(\eta).
\]
Let $G_n$ retain the first $n$ terms. If $u=\sqrt{n/(n+1)}>|\lambda|$,
then $\|G-G_n\|_\infty\le\sqrt{n+1}(|\lambda|/u)^n$.
\end{proposition}
\begin{proof}
Substitute $2\lambda/(1+\lambda^2)=\rho$ and
$(1-\lambda^2)/(1+\lambda^2)=r$ in Mehler's identity~\cite{mehler}.
The same identity on the diagonal with parameter $u$ gives
\[
 \sum_{j\ge0}u^j\varphi_j(y)^2
 =(1-u^2)^{-1/2}\exp\!\left(-\frac{1-u}{1+u}y^2\right)
 \le (1-u^2)^{-1/2}.
\]
For $j\ge n$ use $|\lambda|^j\le (|\lambda|/u)^n u^j$.
Cauchy--Schwarz and the diagonal bound yield
$|G-G_n|\le\sqrt{1-\lambda^2}(|\lambda|/u)^n(1-u^2)^{-1/2}$,
which implies the claim.
\end{proof}

At fixed nodes with positive weights $\omega_i$, a peak of amplitude $A$
contributes at most $|A|\,\|G-G_n\|_\infty\sum_i\omega_i|v_i|$ to the
truncation error in the load moment of $v$. We choose $n$ using this
bound and check the quadrature error separately. Starting with
$\varphi_{-1}=0$ and $\varphi_0(y)=e^{-y^2/2}$, we evaluate
\[
 \varphi_{j+1}(y)=\sqrt{\frac{2}{j+1}}\,y\varphi_j(y)
           -\sqrt{\frac{j}{j+1}}\,\varphi_{j-1}(y).
\]
Multiplication by the two weighted basis transposes followed by $n$
outer products costs $O(n(m_1n_1+m_2n_2+m_1m_2))$ per peak and axial
node before axial projection. The required rank increases as $|\rho|$
approaches one.

\subsection{Assembly for nonseparable enrichment}\label{sec:cross}
\subsubsection{Cross moments with local functions}
For an equispaced Gaussian background we use the equivalent basis
\eqref{eq:stable}. In the discrete inner product induced by positive
quadrature weights, we project each candidate onto the corresponding
background space, subtract the projection, and factor the residual
columns to determine the numerical rank. We apply the same change of
basis to values, derivatives, and load moments. If truncation changes
the span, we recheck the discrete kernel and the target quantities in
the retained space.

For the straight-field mode \eqref{eq:modeform}, let $U_t,U_s$ and
$U'_t,U'_s$ denote the transverse background value and derivative
matrices. Store samples of a local profile and its derivatives in
$V,V_t,V_s$. With $[A,V,B]=A^\tr W_tVW_sB$, two successive
one-dimensional contractions give each term of the cross moment array
\[
 \mu_j[U_t,V,U_s]
 +\lambda_j\big([U'_t,V_t,U_s]+[U_t,V_s,U'_s]\big).
\]
For $n$ nodes and $m$ columns per transverse axis, coupling $r$ new
profiles to the background costs $O(r(n^2m+nm^2))$ operations. Direct
pairings among the new profiles cost $O(n^2r^2)$, and coupling them to
$r_0$ previous local profiles costs $O(n^2r_0r)$. We reuse existing
moments while the coordinates, quadrature, and existing basis remain
fixed. A change of quadrature requires evaluating the moments anew.

In the sheared tube a product of an axial mode and a transverse profile
still separates in $x$. We combine the transverse contractions with the
nine axial moments in \Cref{sec:action}. An axially varying profile
requires evaluation at each axial node or a further low-rank approximation.

\subsubsection{Updating the operator and load under macroscopic enrichment}\label{sec:macrochange}
Let $X,Z$ sample the macroscopic and microscopic transverse gradients,
respectively, and let $Y$ sample the microscopic parallel derivatives.
Scale each row by the square root of its physical quadrature weight,
using a common positive rule. Then
\[
 G=X^\tr X,\qquad B=X^\tr Z,\qquad C=Z^\tr Z,\qquad K=Y^\tr Y.
\]
Use subscripts $0,1$ for existing and new columns. Let $Q_0,Q_1$ have
orthonormal columns spanning the ranges of $X_0$ and
$(I-Q_0Q_0^\tr)X_1$, respectively, and set
$\Pi_X=Q_0Q_0^\tr+Q_1Q_1^\tr$. After elimination of all macroscopic
variables, the microscopic blocks and loads satisfy
\begin{equation}\label{eq:lift}
 L_i=\begin{bmatrix}Y_i\\ \sqrt\eps(I-\Pi_X)Z_i\end{bmatrix},\qquad
 S_{ij}=L_i^\tr L_j,\qquad d_i=F_{w,i}-Z_i^\tr XG^{-1}F_g .
\end{equation}
Denote the original microscopic Schur complement and load by
$S_{\mathrm{old}}$ and $d_{\mathrm{old}}$, and set $U=Z_0^\tr Q_1$.

\begin{proposition}[macroscopic enrichment]\label{prop:macro}
Suppose that the positive quadrature rule, existing columns, and
their load moments remain fixed, and that $G,K$ are positive definite
after enrichment. Then
\begin{equation}\label{eq:update}
 S_{00}=S_{\mathrm{old}}-\eps UU^\tr,\qquad
 d_0=d_{\mathrm{old}}-UQ_1^\tr XG^{-1}F_g .
\end{equation}
The rank of the matrix update is at most the dimension of the added
macroscopic gradient space. The load update lies in the range of $U$.
\end{proposition}
\begin{proof}
The projection in \eqref{eq:lift} removes the additional component
$Q_1Q_1^\tr Z_0$, giving the matrix update. Since
$X_0^\tr XG^{-1}F_g=F_{g,0}$, the orthogonal projection of
$XG^{-1}F_g$ onto the range of $X_0$ equals $X_0G_{00}^{-1}F_{g,0}$.
The remaining component is $Q_1Q_1^\tr XG^{-1}F_g$. Substitution in
\eqref{eq:lift} gives the load update.
\end{proof}
The load update has no factor of $\eps$ and may remain significant for
strong anisotropy. For an exact zero-mean decomposition in a straight
field, $B=0$ and the coupling vanishes.

\subsection{Macroscopic gradient projection and spectral bounds}\label{sec:metric}
 We construct the preconditioner from
the energy remaining after macroscopic elimination, guided by the
identity \eqref{eq:fluxschur}.

For the field-line map of \Cref{sec:model}, write
\[
 j_F=|\det F'|,\qquad M_F=j_F(F')^{-1}(F')^{-\tr},
 \qquad k=j_F/|F_\xi|^2 .
\]
All integrals below are over $(0,1)\times\Sigma$. For $a=1$ or $a=k$,
set $A_a=\operatorname{diag}(a,I_{d-1})$. The smooth bi-Lipschitz map
admits constants $0<c_a\le C_a$ such that almost everywhere
\begin{equation}\label{eq:metricbound}
 c_a a\le k\le C_a a,\qquad c_a A_a\preceq M_F\preceq C_a A_a .
\end{equation}
Define the unprojected and projected reference energies by
\begin{equation}\label{eq:metric}
\begin{aligned}
 P_a[w]&=\int a|\partial_\xi w|^2+\eps\int|\nabla_\tau w|^2,\\
 \widehat P_a[w]&=\int a|\partial_\xi w|^2+
       \eps\min_{h\in\HH}\int|\nabla_\tau(w+h)|^2 .
\end{aligned}
\end{equation}
The projected preconditioner eliminates the same macroscopic space as
the physical operator. The two minimizers may differ.

\begin{theorem}[geometric spectral bounds]\label{thm:metric}
Suppose $\HH\subset\GG$, $G,K$ are positive definite, and
\eqref{eq:metricbound} holds. For $0\le\eps\le1$,
\begin{equation}\label{eq:robust}
  c_a\widehat P_a\preceq S_\eps\preceq C_a\widehat P_a .
\end{equation}
The same bounds hold under a common positive quadrature rule for all
stiffness blocks and reference integrals if the metric bounds and
$Dh=0$ for $h\in\HH$ hold at the nodes and the quadrature matrices
$G,K$ are positive definite. The constants are independent of $\eps$,
the dimensions, and the choice of bases.
\end{theorem}
\begin{proof}
Write $\widehat\nabla=(\partial_\xi,\nabla_\tau^\tr)^\tr$. Subtracting
the parallel energy from the full gradient energy in \eqref{eq:R} gives
\[
 S_\eps[w]=(1-\eps)\int k|\partial_\xi w|^2+
 \eps\min_{h\in\HH}\int
 \widehat\nabla(w+h)^\tr M_F\,\widehat\nabla(w+h).
\]
Apply \eqref{eq:metricbound} for each $h$ before minimizing. Since
$\partial_\xi h=0$, the two axial terms in the comparison forms have
the same integrand with coefficients $1-\eps$ and $\eps$. This proves
\eqref{eq:robust}. The same argument applies pointwise at the nodes
before summation with positive weights.
\end{proof}

For any linear $T:\WW\to\HH$, replacing $w$ by $w+Tw$ and $g$ by
$g-\eps Tw$ leaves $u_N,p_N$ unchanged. Since $DTw=0$ and
$Tw+\HH=\HH$, both $S_\eps$ and $\widehat P_a$ are invariant in the
corresponding microscopic coordinates, whereas $P_a$ may change.
In particular, subtracting the axial mean preserves the combined
space precisely when the mean belongs to $\HH$, since
$(\HH+\WW)\cap\GG=\HH$.

If $\int_0^1w(\xi,\tau)\dd\xi=0$ for every microscopic function, taking
weak transverse derivatives gives $\widehat P_a=P_a$ under exact
integration. A continuous zero mean need not be zero under quadrature.
Let $\rho_Q$ be the largest absolute inner product between unit vectors
in the two transverse gradient spaces in the reference quadrature
inner product, with $\rho_Q=0$ if either space vanishes. Orthogonal
projection gives
\[
 (1-\rho_Q^2)P_a\preceq\widehat P_a\preceq P_a .
\]
The generalized eigenvalue bounds of \Cref{thm:metric} do not control
roundoff errors from nearly dependent basis functions.

\subsubsection{Condition number growth under an endpoint constraint}\label{sec:endpointgrowth}
Write $\kappa(S,P)=\kappa_2(P^{-1/2}SP^{-1/2})$. A zero trace at one
endpoint allows a microscopic function to coincide with a single
transverse profile everywhere beyond the first axial element. For a
rapidly varying profile, $P_1$ then overestimates the energy left after
macroscopic elimination.

\begin{theorem}[effect of omitting the projection]\label{thm:degrowth}
Consider the reference square $(0,1)_\xi\times(0,1)_\tau$. Assume
\eqref{eq:metricbound} with $a=1$ and uniform constants, including
at all quadrature nodes when applicable. Let $0<\eps\le 1/9$. Use $n$
equal axial elements and a transverse mesh whose first element satisfies
\[
 h_\xi=1/n,\qquad \tfrac34\sqrt\eps\,h_\xi\le h_\tau\le 3\sqrt\eps\,h_\xi .
\]
Use $C^3$ piecewise polynomials of degree at most seven on each axis.
Let $\HH$ be the transverse space with zero trace at both ends and
$\WW$ its tensor product with the axial space subject to a zero trace
at $\xi=0$. For exact integration or elementwise product Gauss
quadrature with $12$ points per axis,
\begin{equation}\label{eq:degrowth}
 \kappa(S_\eps,P_1)\asymp n,\qquad
 \kappa(S_\eps,\widehat P_1)\le C_1/c_1 ,
\end{equation}
with comparison constants independent of $n$, $\eps$, and the remaining
transverse element sizes.
\end{theorem}
\begin{proof}
The rule integrates the reference products exactly since their degree
in each variable is at most $14$. The axial derivative is injective on
$\WW$, as is the transverse derivative on $\HH$. Exactness for their
squared norms and the metric bounds imply that $G,K$ are positive
definite. By \Cref{thm:metric} it suffices to find the extreme orders of
$\widehat P_1[w]/P_1[w]$.

With polynomial degree $p=7$, set $\psi=\partial_\tau w$ and $\bar\psi=\int_0^1 \psi\dd\xi$.
Since $\bar w\in\HH$, projection reduces the transverse term to
$\|\psi-\bar\psi\|^2$. We have $\psi(0,\cdot)=0$. Applying the polynomial
endpoint estimate to $\psi-\bar\psi$ on the first axial element gives
\[
 \|\bar\psi\|_{L^2(0,1)}^2\le
 \frac{(p+1)^2}{h_\xi}\|\psi-\bar\psi\|_{L^2((0,h_\xi)\times(0,1))}^2 .
\]
Indeed, the squared endpoint values of the orthonormal shifted Legendre
basis sum to $\sum_{i=0}^p(2i+1)/h_\xi=(p+1)^2/h_\xi$. Apply
Cauchy--Schwarz at each $\tau$ and integrate. Thus
$P_1\preceq[1+(p+1)^2/h_\xi]\widehat P_1$.

To attain this order, take $w=ZV$, where
\[
 Z(\xi)=1-(1-\xi/h_\xi)_+^p,\qquad
 V(\tau)=(\tau/h_\tau)(1-\tau/h_\tau)_+^{p-1}.
\]
Both factors belong to the prescribed piecewise polynomial spaces. Direct integration yields
\[
 \mu=\|Z'\|^2=\frac{p^2}{(2p-1)h_\xi},\qquad
 \lambda=\frac{\|V'\|^2}{\|V\|^2}
 =\frac{p(p-1)(2p+1)}{(2p-3)h_\tau^2}.
\]
The numerator uses the variance of $Z$ and the denominator its second
moment, giving
\[
 \frac{\widehat P_1[w]}{P_1[w]}=
 \frac{\mu+\eps\lambda\{h_\xi/(2p+1)-h_\xi^2/(p+1)^2\}}
      {\mu+\eps\lambda\{1-2h_\xi/(p+1)+h_\xi/(2p+1)\}} .
\]
Since $\eps\lambda\asymp h_\xi^{-2}$, this ratio is $O(h_\xi)$.
In contrast, $Z(\xi)=\xi(\xi-2/3)$ has zero mean and attains
the maximum ratio of one. By \eqref{eq:robust},
$\lambda_{\min}(S_\eps,P_1)\asymp n^{-1}$ and
$\lambda_{\max}(S_\eps,P_1)\asymp1$, proving \eqref{eq:degrowth}.
\end{proof}

On the graded meshes of \Cref{sec:pctest}, $n=12\cdot2^\ell$ and
$h_\tau/h_\xi=2^{-2L}$ with
$L=\lceil\frac12\log_2(1/(3\sqrt\eps))\rceil$ for $\eps\le1/9$.
Hence $\tfrac34\sqrt\eps<2^{-2L}\le3\sqrt\eps$.
The iteration count for a given load also depends on the distribution
of eigenvalues and the initial error.

\subsection{Applying the reference inverse before and after enrichment}\label{sec:reference}
\subsubsection{A rank-one correction for the endpoint constraint}\label{sec:projected}
Suppose the two spaces share a transverse factor and use product
quadrature or exact integration. Let $Z_i$ be the axial basis functions,
$\eta_i=\int Z_i$, and $L=\int 1$, with all moments computed by the same
rule. Denote mass and stiffness matrices by $M$ and $K$ with subscripts
indicating the coordinate. The minimizer $h=-\bar w$ in \eqref{eq:metric}
gives
\begin{equation}\label{eq:centered}
 \widehat P_1=K_\xi\otimes M_\tau+
       \eps(M_\xi-\eta\eta^\tr/L)\otimes K_\tau .
\end{equation}
The correction preserves the endpoint constraint on the trial functions.
The corrected mass matrix is positive definite if adjoining the
constant column to the axial values gives full column rank.
Diagonalize this matrix in the $K_\xi$ inner product and, for each
eigenvalue $\mu_i$, solve with $M_\tau+\eps\mu_i K_\tau$. Locally
supported piecewise polynomial bases give banded systems in one
transverse dimension. Separable transverse factors also allow fast
diagonalization~\cite{sangalli}. When the two transverse spaces differ,
one must retain the gradient projection in \eqref{eq:metric}.

\subsubsection{A nonseparable axial weight}
When $k$ varies across the field, an approximate inverse of
$\widehat P_k$ can use two applications of $\widehat P_1^{-1}$.
Let $U$ sample $\partial_\xi$ with the square roots of the reference
quadrature weights and let $D_\tau$ denote the projected transverse
stiffness matrix multiplied by $\eps$. With $W=\operatorname{diag}(k)$
at the same nodes, set
\[
 \widehat P_k=U^\tr WU+D_\tau,\quad
 \widehat P_1=U^\tr U+D_\tau,\quad
 H_k=\widehat P_1^{-1}(U^\tr W^{-1}U+D_\tau)\widehat P_1^{-1}.
\]
\begin{proposition}[weighted reference inverse]\label{prop:inverse}
Under the quadrature assumptions of \Cref{thm:metric}, let
$0\prec\alpha I\preceq\mathcal A=\operatorname{diag}(W,I)\preceq\beta I$
and $\Gamma=(\alpha+\beta)^2/(4\alpha\beta)$. Then
\[
 \widehat P_k^{-1}\preceq H_k\preceq\Gamma\widehat P_k^{-1},
 \qquad
 \kappa_2(H_k^{1/2}S_\eps H_k^{1/2})\le\Gamma C_k/c_k .
\]
\end{proposition}
\begin{proof}
Set $Q=[U^\tr,D_\tau^{1/2}]^\tr \widehat P_1^{-1/2}$. Then $Q^\tr Q=I$.
Let $X=Q^\tr\mathcal A Q=\widehat P_1^{-1/2}\widehat P_k\widehat P_1^{-1/2}$ and
$Y=Q^\tr\mathcal A^{-1}Q$, so $H_k=\widehat P_1^{-1/2}Y\widehat P_1^{-1/2}$.
Compress the positive semidefinite matrix
$\left(\begin{smallmatrix}\mathcal A&I\\I&\mathcal A^{-1}\end{smallmatrix}\right)$
by $\operatorname{diag}(Q,Q)$ and take its Schur complement to obtain
$Y\succeq X^{-1}$. Since $t+\alpha\beta/t\le\alpha+\beta$ on
$[\alpha,\beta]$, we have $X+\alpha\beta Y\preceq(\alpha+\beta)I$.
Thus
\[
 \alpha\beta X^{1/2}YX^{1/2}\preceq
 (\alpha+\beta)X-X^2\preceq (\alpha+\beta)^2I/4 .
\]
Congruence gives the inverse bounds, and \eqref{eq:robust} completes the proof.
\end{proof}
Replacing quadrature moments by analytic moments in $\widehat P_1^{-1}$ alone may
destroy the identity $Q^\tr Q=I$. Such a diagonal approximation
requires a separate comparison of the two Gram matrices and their
associated projections.

\subsubsection{Eliminating the background block}\label{sec:schurupdate}
Partition $S_\eps$ and $P_*=\widehat P_a$ into existing and new
microscopic columns. For a symmetric positive definite block matrix $A$, let
$\mathcal C(A)=A_{11}-A_{10}A_{00}^{-1}A_{01}$.

\begin{corollary}[spectral bounds after enrichment]\label{cor:small}
Under the hypotheses of \Cref{thm:metric}, the matrices
$\calS=\mathcal C(S_\eps)$ and $\calP=\mathcal C(P_*)$ satisfy
\[
 c_a\calP\preceq\calS\preceq C_a\calP .
\]
\end{corollary}
\begin{proof}
Fix the new coefficients $v$ and minimize each quadratic form in
\eqref{eq:robust} at $(u,v)$ over the background coefficients $u$.
\end{proof}

If the macroscopic space, reference metric, and quadrature stay fixed,
the block $P_{*,00}$ is unchanged. For each new column $\psi_i$, solve
for $h_i\in\HH$ such that
\[
 (\nabla_\tau h_i,\nabla_\tau h)_{\mathrm{ref}}
 =(\nabla_\tau\psi_i,\nabla_\tau h)_{\mathrm{ref}}
 \quad(h\in\HH).
\]
Assemble the new reference blocks using $\nabla_\tau(\psi_i-h_i)$ and
$\partial_\xi\psi_i$. This projection leaves the physical trial functions
unchanged. If the macroscopic space changes, both existing blocks must
first be updated with their respective projections as in \eqref{eq:update}.

For $r$ new columns, apply the background inverse to the $r$ columns
of $P_{*,01}$ to form $T_0=P_{*,00}^{-1}P_{*,01}$ and factor $\calP$.
For each right-hand side $(b_0,b_1)$, apply the full inverse by
\[
 z=P_{*,00}^{-1}b_0,\qquad
 y_1=\calP^{-1}(b_1-P_{*,10}z),\qquad y_0=z-T_0y_1 .
\]
With $N_0$ original microscopic unknowns, storing $T_0$ requires
$O(N_0r)$ entries. The product $P_{*,10}T_0$ and the factorization of
$\calP$ cost $O(N_0r^2+r^3)$ operations in total. Each application then
costs one background solve and $O(N_0r+r^2)$ operations.

If $S_{00}$ itself admits a fast direct solver, the same procedure
applies to the physical system. For $V_0=S_{00}^{-1}S_{01}$,
\eqref{eq:lift} implies $L_0^\tr(L_1-L_0V_0)=0$, and hence
\[
 \calS=(L_1-L_0V_0)^\tr(L_1-L_0V_0).
\]
When the columns are nearly dependent, direct subtraction of the two
Schur terms can lose accuracy. Orthogonalizing the energy-normalized
columns by QR and applying a small singular value decomposition to the
triangular factor allows rank detection before forming the Gram matrix.

To quantify the cost of dropping the coupling, define
$D_A=\operatorname{diag}(A_{00},A_{11})$ and
$\gamma_A=\|A_{00}^{-1/2}A_{01}A_{11}^{-1/2}\|_2$.
Positivity of $\mathcal C(A)$ implies $\gamma_A<1$. Bounding the cross
term gives
\begin{equation}\label{eq:blockangle}
 (1-\gamma_A)D_A\preceq A\preceq(1+\gamma_A)D_A .
\end{equation}
For $A=S_\eps$ the exact block diagonal preconditioner therefore gives
a condition number at most $(1+\gamma_A)/(1-\gamma_A)$. A uniform
bound requires that $\gamma_A$ stay away from one. Approximate block
solves introduce their own spectral equivalence factors.

\subsection{Algebraic error and total cost}\label{sec:discreteerror}
Using a common positive verification rule $Q$, form the two residuals
$r_g,r_w$ in \eqref{eq:block} by subtracting the matrix action from
the load. Assume the discrete hypotheses of \Cref{thm:metric} and put
$r=r_w-B^\tr G^{-1}r_g$. The exact solution for this rule minus the
current iterate satisfies
\[
 \delta\mathbf w=S_\eps^{-1}r,\qquad
 \delta\mathbf g=G^{-1}(r_g-\eps B\delta\mathbf w).
\]
In the notation of \eqref{eq:lift}, the transverse flux difference is
$XG^{-1}r_g+\eps(I-\Pi_X)Z\delta\mathbf w$. Its two terms are
orthogonal. Adding the squared parallel flux difference and applying
$0\le\eps\le1$ and \eqref{eq:robust} gives
\begin{equation}\label{eq:qcheck}
 \begin{aligned}
 \|\delta q\|_Q^2
 &=r_g^\tr G^{-1}r_g+\delta\mathbf w^\tr(K+\eps^2R)\delta\mathbf w\\
 &\le r_g^\tr G^{-1}r_g+r^\tr S_\eps^{-1}r\\
 &\le r_g^\tr G^{-1}r_g+c_a^{-1}r^\tr\widehat P_a^{-1}r .
 \end{aligned}
\end{equation}
Every matrix and norm here uses the verification rule. When enlarging
the space, first embed the current approximation in the larger space.
If only the quadrature changes, \eqref{eq:qcheck} bounds the combined
discrepancy from the new discrete solution. Algebraic and quadrature errors may partly
cancel. A verification space cannot detect components missing from
both spaces.

For a target quantity $v$, a bound $\|\delta v\|_Q\le b_v<\|v\|_Q$
implies a relative change of at most $b_v/(\|v\|_Q-b_v)$ with respect
to the verification value $v+\delta v$. Without a positive lower
bound on the denominator one must check the target separately.
In \Cref{sec:global}, the total cost at a prescribed accuracy includes
space construction, quadrature, assembly, preconditioning, solution,
error checks, enrichment, and evaluation of physical quantities.
We charge reusable factorizations to the first solve and account for
independent reference solutions and retrospective error measurements
separately.

\FloatBarrier

\section{Numerical experiments and heat transport in a three-dimensional flux tube}\label{sec:global}

\paragraph{Errors and timings}
Let $N$ denote the number of retained linear coefficients.
For a computed quantity $v$ and an exact or independently refined reference
$v_{\mathrm r}$, we report
\[
 E_B(v)=\frac{\|v-v_{\mathrm r}\|_{L^2(B)}}{\|v_{\mathrm r}\|_{L^2(B)}},
 \qquad
 E_{\mathrm{en}}(u)=\frac{\|u-u_{\mathrm r}\|_\eps}{\|u_{\mathrm r}\|_\eps}.
\]
We recover $p$ directly as $Dw_N$ and evaluate the energy error from
$\nabla_\perp(u-u_{\mathrm r})$ and $\sqrt{\eps}(p-p_{\mathrm r})$. These reference solutions enter only the final error assessment. In the two-load tests in
\Cref{sec:resolvedwall,sec:axiscost}, we set $u_\Delta=u_2-u_1$ and use
the same difference for each flux. The global target is $J_\Omega\le1\%$,
where
\begin{equation}\label{eq:globaljoint}
 J_\Omega=\max_{i\in\{1,2,\Delta\}}
 \max\bigl\{E_\Omega(u_i), E_\Omega(p_i), E_\Omega(\nabla_\perp u_i),
 E_\Omega(q_i), E_{\mathrm{en}}(u_i)\bigr\}.
\end{equation}
For the second load we reuse the operator and its factorizations.
We check changes under quadrature refinement and residual correction in
an enlarged space, with relative tolerances $5\times10^{-4}$ and
$10^{-2}$, respectively. All methods evaluate $u,p,\nabla_\perp u,q$ at
the same $4096$ physical points.

We use double precision on an Apple M4 (10 CPU cores, 16~GiB of unified
memory), with Python 3.13.5, NumPy 2.3.4, SciPy 1.17.1, and single-threaded
execution (one thread each for OpenBLAS 0.3.30 and OpenMP). Unless stated otherwise, total times
include basis construction, assembly, preconditioning, solution, online
checks, and evaluation of physical quantities. We exclude independent
reference solves and subsequent error assessment. We report medians and
compute speedups before rounding. The timing tests in
\Cref{sec:resolvedwall,sec:local,sec:axiscost,sec:pctest,sec:tube}
use seven, three, five, three, and five runs, respectively; the two
solvers in \Cref{sec:nimperiodic} use three and five runs, respectively.

\subsection{Global and near-wall flux errors in a curved field}\label{sec:resolvedwall}
Take $(\beta,m)=(1.5,3)$ in \eqref{eq:multicurve}. We prescribe the
exact solution $u_1$ to define $f_1$ and specify $f_2$ directly,
\[
 u_1=\tau(1-\tau)e^\tau+\eps\cos(4\pi z)\sin(2\pi x),
 \qquad f_2=1+z(1-x).
\]
We use equispaced Gaussian centers with $\sigma=1$ in
\eqref{eq:gauss} and evaluate the basis via \eqref{eq:stable}.
There are $48$ macroscopic functions and $49$ microscopic transverse
functions paired with $32$ nonconstant axial cosines. Their respective
boundary factors are $\tau(1-\tau)$ and $\chi_\delta(\tau)$.
For comparison we use field-aligned $Q_4$ elements on $12$ equal
intervals per axis with additional transverse nodes at distances
$3^i\sqrt{\eps}/2<0.75/12$, $i=0,1,\ldots$, from either wall.
For the Gaussian solve we split the transverse quadrature at distances
$4\delta,32\delta$ from each wall (using $58$ central, $22$ wall-layer,
and $88$ axial Gauss points, with $16$ wall-layer points for
$\eps<10^{-4}$), and use $6$ Gauss points per element per axis for $Q_4$.
For $f_2$ we use a finest-level piecewise degree-seven polynomial solution
as the reference, which agrees with an independent $32$-interval $Q_8$
discretization within $2.64\times10^{-5}$ in \eqref{eq:globaljoint}.

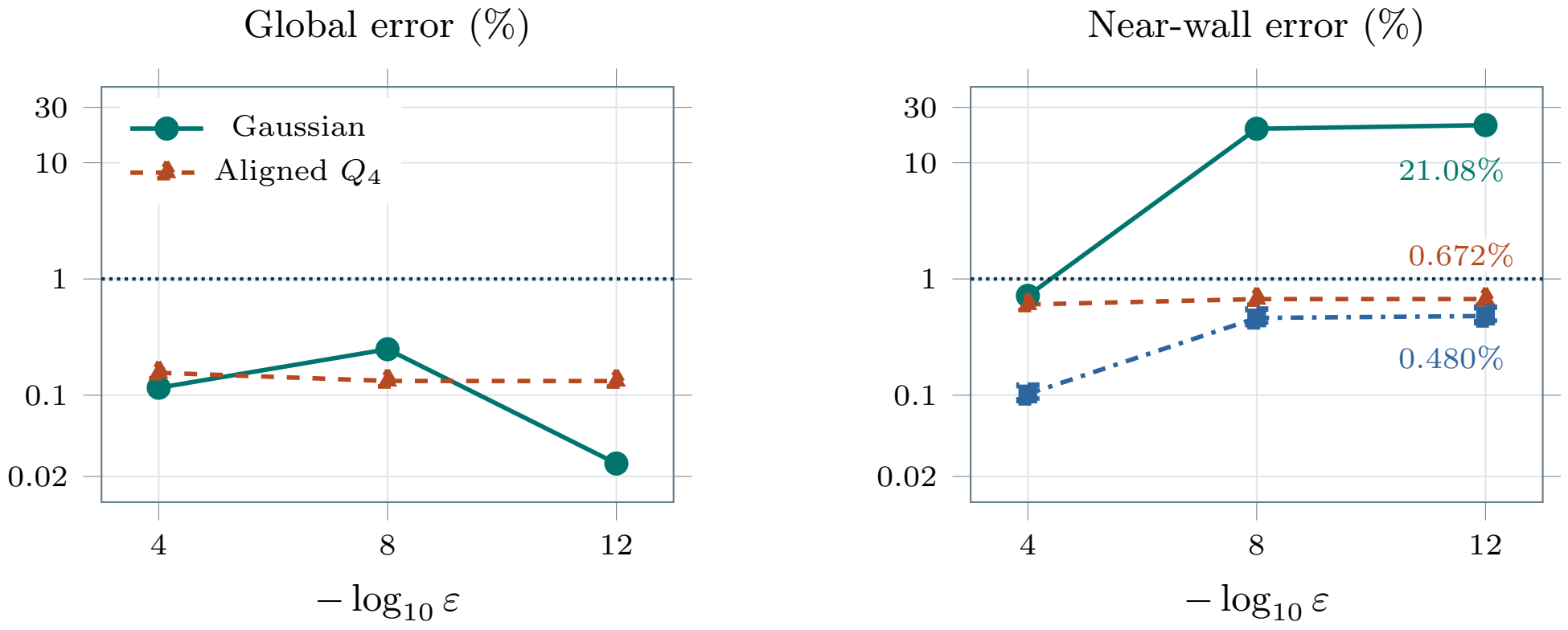
\begin{figure}[htbp]
\centering
\pgfplotsset{wallcompare/.style={panel,width=.483\linewidth,height=5.0cm,
xmin=3,xmax=13,xtick={4,8,12},xlabel={$-\log_{10}\eps$},
ymin=.012,ymax=45,ytick={.02,.1,1,10,30},yticklabels={0.02,0.1,1,10,30},
title style={font=\small},legend style={font=\scriptsize,draw=none,fill=white,at={(.03,.975)},anchor=north west}}}
\begin{tikzpicture}
\begin{semilogyaxis}[wallcompare,title={Global error (\%)}]
\addplot[sea,mark=*,mark size=2.3pt] coordinates {(4,0.115814)(8,0.248482)(12,0.0258115)};
\addlegendentry{Gaussian}
\addplot[ochre,dashed,mark=triangle*,mark size=2.6pt] coordinates {(4,0.155931)(8,0.132549)(12,0.132296)};
\addlegendentry{Aligned $Q_4$}
\draw[ink,densely dotted,thick] (axis cs:3,1)--(axis cs:13,1);
\end{semilogyaxis}
\end{tikzpicture}\hfill
\begin{tikzpicture}
\begin{semilogyaxis}[wallcompare,title={Near-wall error (\%)}]
\addplot[sea,mark=*,mark size=2.3pt] coordinates {(4,0.716618)(8,19.6232)(12,21.0821)};
\addplot[ochre,dashed,mark=triangle*,mark size=2.6pt] coordinates {(4,0.603398)(8,0.671153)(12,0.671953)};
\addplot[blue,dashdotted,mark=square*,mark size=2.2pt] coordinates {(4,0.10236)(8,0.461938)(12,0.479698)};
\draw[ink,densely dotted,thick] (axis cs:3,1)--(axis cs:13,1);
\node[sea,anchor=north east,font=\scriptsize] at (axis cs:12.6,15) {$21.08\%$};
\node[ochre,anchor=south east,font=\scriptsize,fill=white,inner sep=1pt] at (axis cs:12.6,1.15) {$0.672\%$};
\node[blue,anchor=north east,font=\scriptsize] at (axis cs:12.6,.36) {$0.480\%$};
\end{semilogyaxis}
\end{tikzpicture}
\caption{Relative parallel flux errors for $f_2$, each normalized by the reference norm on the indicated region. The vertical scales coincide. The dotted line marks $1\%$. Blue squares show the geometry-adapted wall correction in \Cref{sec:wallrepair}.}\label{fig:wallcompare}
\end{figure}

Both spaces meet the global target for all three values of $\eps$.
The median times for the two loads at $\eps=10^{-4},10^{-8},10^{-12}$ are
$33.4$, $29.9$, and $29.1$~ms for the Gaussian background with preconditioned conjugate gradients and $26.3$, $39.6$, and $55.3$~ms for the aligned elements with a sparse direct solver.
The latter space grows from $3479$ to $6615$ unknowns as layers are added to the mesh.
For $f_2$ at $\eps=10^{-12}$, the Gaussian space gives a global parallel
flux error of $0.0258\%$ and a near-wall error of $21.08\%$.
The corresponding $Q_4$ errors are $0.132\%$ and $0.672\%$
(\Cref{fig:wallcompare}). The ratio
$\|p_{\mathrm r}\|_{W_\delta}/\|p_{\mathrm r}\|$ is only $0.122\%$,
yet $W_\delta$ contains $99.6\%$ of the squared Gaussian flux error.
To isolate the effect of the wall profile, let $\Pi_W$ be the $L^2$
projection on each wall strip onto functions
$\vartheta\chi_\delta c_\pm(z)$ (where $\vartheta=\tau_x/|\nabla\tau|$) with arbitrary square-integrable $c_\pm$.
With $d(v)=\|(I-\Pi_W)v\|_{W_\delta}/\|p_{\mathrm r}\|_{W_\delta}$,
contractivity and the reverse triangle inequality give
\[
 E_{W_\delta}(p_N)\ge |d(p_{\mathrm r})-d(p_N)|
 \approx|0.1689-4.77\times10^{-6}|\approx16.89\%.
\]
Thus the profile mismatch alone accounts for most of the local error.

\subsubsection{Wall corrections at fixed dimension}\label{sec:wallrepair}
We add $28$ microscopic functions to the $1616$-dimensional Gaussian
space in four ways. The two-scale variants pair each of two fixed decay
lengths with the first seven nonconstant cosines at each wall. The
mode-dependent variants use $j=2,\ldots,15$ on each side in
\eqref{eq:wallpatch}, with axial coordinates $z$ and $y_\pm(z)$,
respectively. We scale the latter functions by $(j\pi\sqrt{\delta})^{-1}$.

\begin{table}[htbp]\centering\small
\caption{Near-wall parallel flux errors (\%) for $f_2$ at $(\beta,m)=(1.5,3)$. Each correction adds $28$ microscopic degrees of freedom to the Gaussian background.}\label{tab:wallpatch}
\setlength{\tabcolsep}{4.5pt}
\begin{tabular}{@{}lrrrr@{}}
\toprule
Space or correction & $N$ & $\eps=10^{-4}$ & $10^{-8}$ & $10^{-12}$\\
\midrule
Gaussian background & 1616 & 0.717 & 19.62 & 21.08\\
Two scales $\delta/2,\delta/4$ & 1644 & 0.189 & 1.28 & 1.31\\
Two scales $\delta/3,\delta/6$ & 1644 & 0.146 & 0.995 & 1.01\\
Mode-dependent, ordinary & 1644 & 0.150 & 2.27 & 2.37\\
Mode-dependent, adapted & 1644 & \textbf{0.102} & \textbf{0.462} & \textbf{0.480}\\
\bottomrule
\end{tabular}
\end{table}

At $\eps=10^{-12}$, changing only the axial modes from ordinary cosines
to the wall modes lowers the local error from $2.37\%$ to $0.480\%$
(\Cref{tab:wallpatch}). The global error after enrichment is $0.00136\%$.
We split the transverse quadrature at distances $\delta,4\delta,32\delta$
from each wall. Increasing the product Gauss rule from $51968$ to
$109188$ points changes the errors by less than $1.5\times10^{-6}$
percentage points. Replacing the piecewise degree-seven reference by an
independent $Q_8$ solution with the microscopic constraint at the opposite
end changes the near-wall errors by at most $0.0065$ percentage points.

The more strongly curved field $(\beta,m)=(2,4)$ separates the effects
of axial and wall resolution. With $28$ wall functions at $\eps=10^{-12}$,
doubling the background modes from $32$ to $64$ reduces the global error
from $0.0515\%$ to $0.00443\%$ while the near-wall error remains $4.09\%$.
Keeping $32$ modes and increasing the wall functions from $28$ to $60$
reduces the near-wall error to $0.810\%$ with little change in the
global error ($0.0513\%$).

\subsubsection{Refinement and dependence on anisotropy}\label{sec:spatialrates}
We return to $(\beta,m)=(1.5,3)$ and take
$L=8,12,16,24,32,48$ nonconstant axial modes. The transverse dimensions
are $3L/2$ and $3L/2+1$ for the macroscopic and microscopic spaces,
respectively. The wall modes $j=2,\ldots,L/2-1$ add $L-4$ coefficients
in total. Redistribution of the Gaussian centers gives nonnested spaces.
For the aligned $Q_4$ elements we take $n=4,6,8,10,12,16$ intervals per
axis and replace $0.75/12$ by $0.75/n$ in the grading rule.
We report the slopes with respect to the retained dimension,
\begin{equation}\label{eq:obsrate}
 s_k(E)=\frac{\log(E_{k-1}/E_k)}{\log(N_k/N_{k-1})}.
\end{equation}
For $f_2$ we use a $C^4$ piecewise degree-nine reference on $48$ intervals
per axis with extra transverse layers of ratio $\sqrt{2}$.
The relative differences from a $C^3$ degree-seven solution on this
partition are below $4.12\times10^{-8}$ globally and
$1.98\times10^{-7}$ near the wall for the parallel flux.

\begin{figure}[htbp]\centering
\includegraphics[width=.97\linewidth]{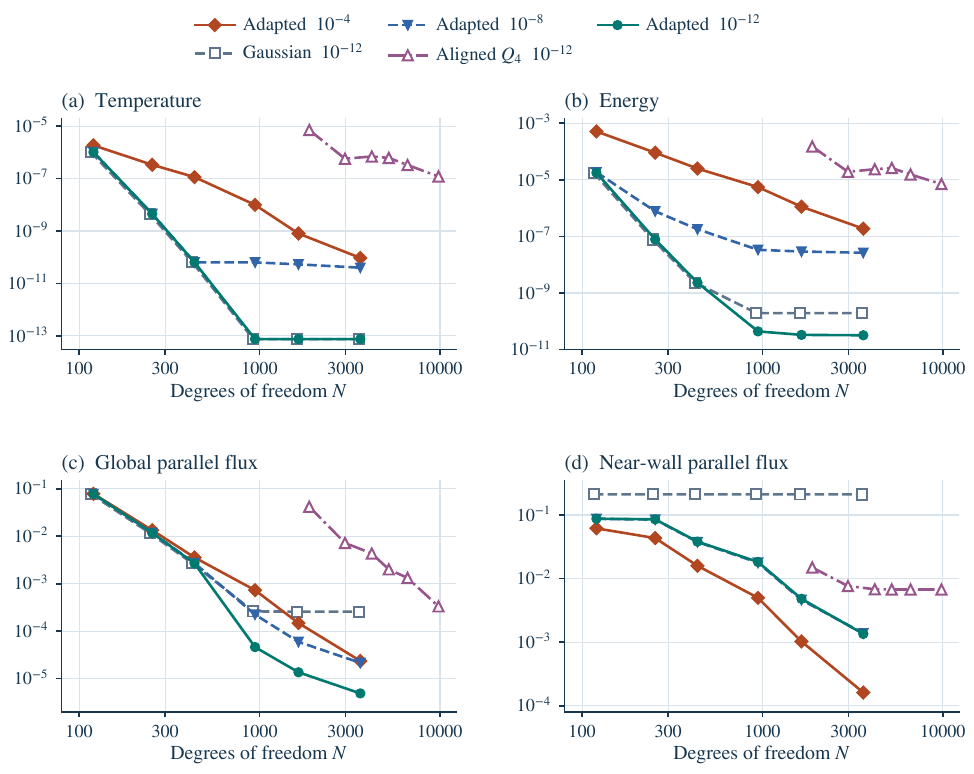}
\caption{Relative errors for $f_2$ in the curved field. The enriched
spaces use geometry-adapted wall modes at three values of $\eps$.
The Gaussian background and aligned $Q_4$ elements are shown at
$\eps=10^{-12}$.}\label{fig:wallrates}
\end{figure}

\begin{table}[htbp]\centering\small
\caption{Observed slopes \eqref{eq:obsrate} for $f_2$ after wall enrichment. The subscripts $\Omega$ and $W$ indicate global and near-wall parallel flux errors.}\label{tab:wallrates}
\setlength{\tabcolsep}{6pt}
\begin{tabular}{@{}crrrrrr@{}}
\toprule
&\multicolumn{2}{c}{$\eps=10^{-4}$}&\multicolumn{2}{c}{$\eps=10^{-8}$}&\multicolumn{2}{c}{$\eps=10^{-12}$}\\
\cmidrule(lr){2-3}\cmidrule(lr){4-5}\cmidrule(lr){6-7}
$N_{k-1}\to N_k$ & $s_\Omega$ & $s_W$ & $s_\Omega$ & $s_W$ & $s_\Omega$ & $s_W$\\
\midrule
$120\to 254$ & 2.35 & 0.47 & 2.52 & 0.04 & 2.52 & 0.03\\
$254\to 436$ & 2.45 & 1.86 & 2.72 & 1.50 & 2.74 & 1.49\\
$436\to 944$ & 2.06 & 1.50 & 3.23 & 0.97 & 5.25 & 0.95\\
$944\to 1644$ & 2.87 & 2.85 & 2.39 & 2.43 & 2.21 & 2.41\\
$1644\to 3620$ & 2.33 & 2.34 & 1.29 & 1.53 & 1.30 & 1.61\\
\bottomrule
\end{tabular}
\end{table}

Both flux errors decrease under enrichment and refinement
(\Cref{fig:wallrates,tab:wallrates}). For $f_2$ at $\eps=10^{-12}$,
adding $44$ wall functions to the finest Gaussian space ($N=3576$)
reduces the near-wall error from $21.06\%$ to $0.135\%$. The plateau
for $Q_4$ reflects the fixed first layer width $\sqrt{\eps}/2$ in this
mesh family. For $f_1$ the finest enriched space gives a global error of
$1.23\times10^{-9}$. The near-wall relative error of $5.95\%$ corresponds
to an absolute error of order $10^{-9}$ because
$\|p_{\mathrm r}\|_{W_\delta}=9.92\times10^{-8}$.

The Schur complement retains all couplings. The block diagonal
preconditioner combines a Cholesky factorization of the wall block with
an approximate background inverse. In a mass-orthonormal transverse
stiffness eigenbasis with eigenvalues $\lambda_i$, paired with
\eqref{eq:cos}, this inverse takes the form
\[
 L_0\big[U^\tr\operatorname{diag}(k^{-1})U+\eps\Lambda\big]L_0,
 \qquad L_0=(I+\eps\Lambda)^{-1},
 \quad\Lambda_{ij,ij}=\lambda_i/(j\pi)^2 .
\]
Here $k=\tau_x/|\nabla\tau|^2$ and $U$ samples the axial derivatives
with the square roots of the quadrature weights. The diagonal
approximation uses continuous axial moments, whereas the stiffness
action uses quadrature. Omitting the coupling from the preconditioner
can be costly, as suggested by \eqref{eq:blockangle}. The finest solve
for $f_2$ at $\eps=10^{-4}$ requires $385$ conjugate gradient (CG) steps.
\Cref{sec:tube} examines a reference inverse that retains the coupling.

\subsection{Adaptive neural enrichment in a straight field}\label{sec:local}
On the unit cube, let $b=(1,0,0)^\tr$, $\eps=10^{-8}$,
$c_j=\cos(j\pi x)$, $\xi=t-1/2$, and $\eta=s-1/2$. Take
\begin{equation}\label{eq:stripdata}
\begin{aligned}
 f&=1+t+0.3s+(1+0.2s)c_1+0.35c_2+18\,A(x)\Phi_{\mathrm{loc}}(t,s),\\
 A(x)&=1+0.7c_1-0.35c_2,\qquad
 P(\zeta)=(1+\kappa\zeta^2)^{-4},\qquad
 \kappa=(2^{1/4}-1)/\log 2 .
\end{aligned}
\end{equation}
The rational profile $P$ matches the height and full width at half
maximum of the Gaussian activation. We retain all three axial modes
of $f$. Each transverse basis comprises $m-6$ sines, two quartics, and
two pairs of endpoint corrections with scales $\delta$ and $\delta/2$
as in \eqref{eq:globalcorrections}, giving $3m^2$ coefficients.
We integrate axial mode products exactly and use product Gauss--Legendre
quadrature for the load, with $32$ axial and $196$ points per transverse
axis. The refined rule uses $52$ and $316$ points, respectively.

For this single load let $J$ be the maximum of the five errors in
\eqref{eq:globaljoint} and $E_{W_\delta}(p)$. The target is $J\le1\%$.
We compute the residual corrections using $60$ corrected sine functions
per transverse axis. For the online check we precompute an independent
continuous piecewise degree-$16$ solution on six equal intervals per
transverse axis with extra nodes at distance $12\delta$ from both ends
($127$ unknowns per axis). We use $\theta=0.009$ and $\theta_W=0.001$
in \eqref{eq:accept}, with relative tolerances $10^{-8}$ for the block
residuals and $10^{-3}$ for quadrature refinement. We allow at most
three batches of eight coefficients each. We stop early if two successive
batches each reduce the indicator by less than $1\%$, if the direction
is indeterminate, or if the smallest singular value after orthogonalization
is at most $10^{-10}$. For independent assessment, we solve a degree-$16$
problem on twelve equal intervals per axis with extra nodes at distances
$4\delta,12\delta,32\delta$ from either end.

\subsubsection{Allocation between components and choice of wall scale}\label{sec:obliqueridge}
For a single oblique ridge we prescribe
\[
 \Phi_{\mathrm{loc}}=P\big((\xi\cos\alpha+\eta\sin\alpha-c)/h\big),
 \qquad (\alpha,c,h)=(-27^\circ,-0.146,0.024).
\]
The algorithm knows only the geometric family. For $m=28$ we mark $50\%$ of the interior correction
mass separately for each component and estimate the ridge parameters
by \eqref{eq:ridgeaxis}--\eqref{eq:ridgewidth}.

\begin{table}[htbp]\centering\small
\caption{Single oblique ridge. Errors are percentages, with $p_\Omega$ and $p_W$ denoting global and near-wall flux errors. The first four rows track one adaptive solve. The last two rows give final results for two variants. The increments $\Delta N_g,\Delta N_w$ are cumulative.}\label{tab:splitridge}
\setlength{\tabcolsep}{3.4pt}
\begin{tabular}{@{}lrrrrrrl@{}}
\toprule
Space & $N$ &$\Delta N_g$ & $\Delta N_w$ &  $p_\Omega$ & $\nabla_\perp u$ & $p_W$ & Decision\\
\midrule
Initial     &2352&0&0 &17.56&1.365&24.08&Enrich\\
Batch 1  &2360&0&8 &0.911&1.365&1.448&Enrich\\
Batch 2  &2368&4&12&0.610&0.786&1.147&Enrich\\
Batch 3  &2376&4&20&0.500&0.786&0.827&Accept\\
\midrule
Fixed geometry     &2368&4&12&0.468&0.786&0.817&Accept\\
Microscopic only   &2376&0&24&0.424&1.365&0.711&Unmet\\
\bottomrule
\end{tabular}
\end{table}

In this straight field the zero-mean microscopic modes decouple from
the macroscopic space. At $N=2376$ allocating four of the $24$ new
coefficients to the macroscopic component reduces the transverse gradient
error from $1.365\%$ to $0.786\%$, bringing all targets within tolerance
(\Cref{tab:splitridge}). Keeping the first geometry estimate and updating
only the allocation suffices in two batches. In the resulting space
of dimension $2368$, changing the wall scale of the second mode alone
from $\delta$ to $\delta/2$ reduces the near-wall error from $1.050\%$
to $0.817\%$.

\subsubsection{Local enrichment versus background refinement}\label{sec:ridgerates}
We start independently at each $m=16,22,28,36,44,52,60$, and also
test the background alone at $m=68,76$. Adaptive enrichment refits the
geometry and reallocates coefficients in each batch. For a prescribed
alternative, map the first $14$ unscrambled Sobol points
$(a_1,a_2,a_3)$, starting at the origin, to
$(\alpha,c,h)=(\pi(a_1-1/2),0.8a_2-0.4,2^{2a_3-6})$.
Points five through eight yield macroscopic functions. Each other point
yields two microscopic modes, giving successive increments
$(0,8),(4,4),(0,8)$ in the two dimensions.

\begin{figure}[htbp]\centering
\includegraphics[width=.97\linewidth]{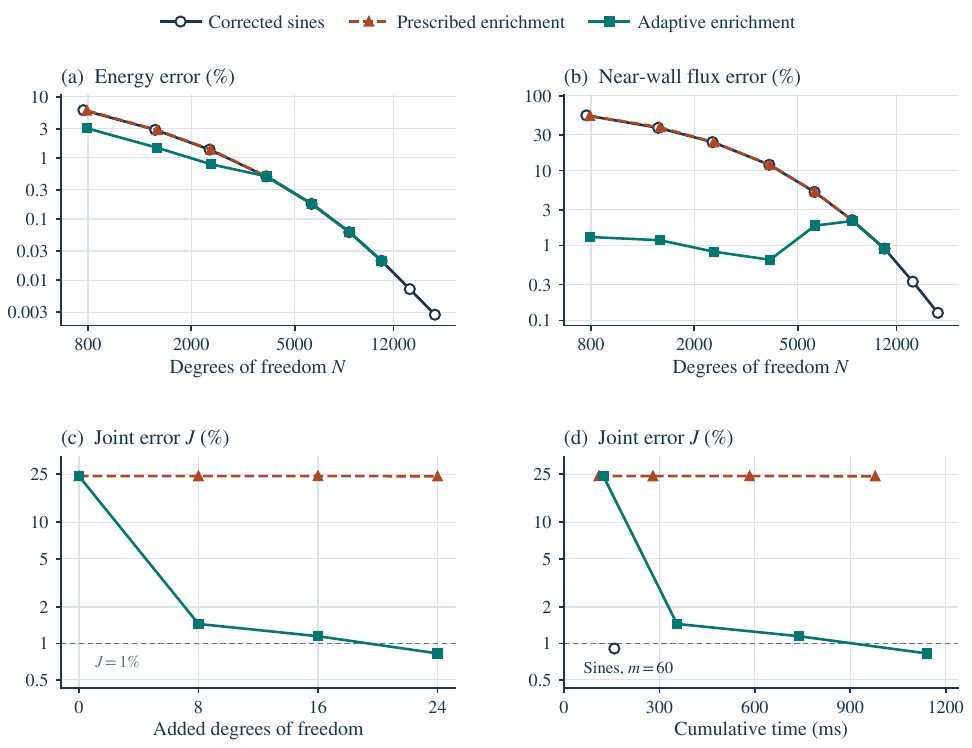}
\caption{Single oblique ridge. Top, errors at termination for each
background resolution (prescribed enrichment uses the Sobol parameters).
Bottom, joint error $J$ against added degrees of freedom
and cumulative time for $m=28$. The dashed line marks $1\%$. The isolated
point shows the first background resolution meeting the target
($m=60$).}\label{fig:ridgerates}
\end{figure}

\begin{table}[htbp]\centering\small
\caption{Single oblique ridge. Joint error $J$ (\%) at background dimension $N_0$ and after either enrichment at dimension $N$. The adaptive slopes $s_{\mathrm{en}}$ and $s_W$ use $N$ and correspond to the energy and near-wall flux errors.}\label{tab:ridgerates}
\setlength{\tabcolsep}{4.5pt}
\begin{tabular}{@{}rrrrrrrr@{}}
\toprule
$m$ & $N_0$ & $N$ & Background & Sobol & Adaptive & $s_{\mathrm{en}}$ & $s_W$\\
\midrule
16 & 768 & 792 & 54.66 & 53.95 & 3.05 & --- & ---\\
22 & 1452 & 1476 & 37.31 & 37.90 & 1.47 & $1.18$ & $0.16$\\
28 & 2352 & 2376 & 24.08 & 23.97 & 0.827 & $1.31$ & $0.74$\\
36 & 3888 & 3912 & 11.98 & 11.97 & 0.645 & $0.93$ & $0.50$\\
44 & 5808 & 5832 & 5.19 & 5.18 & 1.84 & $2.59$ & $-2.63$\\
52 & 8112 & 8136 & 2.18 & 2.16 & 2.13 & $3.19$ & $-0.43$\\
60 & 10800 & 10800 & 0.908 & 0.908 & 0.908 & $3.81$ & $3.00$\\
\bottomrule
\end{tabular}
\end{table}

At $m=28$ the adaptive method reduces $J$ from $24.08\%$ to $0.827\%$
with $24$ additional coefficients, compared with $23.97\%$ for the
prescribed functions (\Cref{fig:ridgerates,tab:ridgerates}).
The background alone first meets the target at $N=10800$.
The online and independent acceptance decisions agree throughout.
In this separable problem the inexpensive background inverse makes
background refinement faster ($158.2$ versus $1140.8$~ms).
Reconstructing the online check solution and integrating the discrepancies
at each step account for $609.1$~ms of the adaptive time.

The independently fitted spaces are nonnested. As $m$ increases from
$36$ to $44$ and $52$, the energy error decreases from $0.496\%$ to
$0.176\%$ and $0.061\%$. The interior residual weakens and the fitted
profiles shift. The near-wall errors rise to $1.84\%$ and $2.13\%$,
respectively, illustrating the need for a separate local check.

\subsection{Dimensionwise quadrature for rotating Gaussian sources}\label{sec:axiscost}
In the sheared tube \eqref{eq:tubemap}, set $\boldsymbol d(0)=0$ and
\[
 d'_1=0.46\sin(\pi x)-0.16\sin(3\pi x),\qquad
 d'_2=0.34\sin(2\pi x)+0.12\sin(4\pi x).
\]
We impose zero temperature rise on the walls and zero normal flux at
the ends. Let $\Phi(c,\sigma,\theta)$ denote a Gaussian of unit peak
height on the cross section, centered at $c$, with covariance
$R_\theta\operatorname{diag}(\sigma_1^2,\sigma_2^2)R_\theta^\tr$,
where $R_\theta$ is a planar rotation. In the reference coordinates,
using $c_j=\cos(j\pi x)$, set
\begin{align*}
 r_1&=(0.39+0.071c_1,0.67+0.063c_2),\\
 r_3&=(0.68+0.041c_1,0.34+0.027c_2),\\
 \Phi_1&=\Phi\bigl(r_1,(0.081,0.035),0.31+0.92c_1\bigr),\\
 \Phi_2&=\Phi\bigl((0.72,0.29),(0.062,0.046),-0.18\bigr),\\
 \Phi_3&=\Phi\bigl(r_3,(0.066,0.039),0.61-0.35c_1\bigr),\\
 f_1&=23\Phi_1+32(1+0.78c_2)\Phi_2,\qquad
 f_2=f_1-16(1+0.55c_3)\Phi_3 .
\end{align*}
We introduce the third peak after solving for $f_1$, reusing the first
two sets of load moments.

Each space includes the axial constant. We pair $32$ nonconstant
cosines with either $28$ sines and the four functions in
\eqref{eq:globalcorrections} per transverse axis or $38$ shifted
Legendre polynomials weighted by $y(1-y)$ and the two exponential
corrections. We also pair $24$ nonconstant cosines with aligned $Q_7$
elements on six equal intervals per transverse axis, adding nodes at
distance $12\delta$ from both walls. For the global bases we use $52$
axial midpoints and split each transverse interval at $24\delta$ from
the walls, using $90$ Gauss points in the center and $17$ (sines) or
$33$ (polynomials) in each wall interval. The $Q_7$ rule uses $48$ axial
midpoints and $11$ Gauss points per transverse interval. For the check
we add $22$ midpoints, $30$ central and six outer Gauss points per
interval for the global bases, and four points per interval for $Q_7$.
To enlarge the spaces we add ten axial modes, then either add eight
functions per transverse axis or raise the element degree to nine.

For each space we vary only the evaluation of the load moments.
Direct quadrature samples the entire cross section at each axial node.
Dimensionwise quadrature uses \Cref{prop:mehler} with $33,10,22$ terms
for the three peaks, respectively, bounding the unit-peak truncation
error by $10^{-12}$. We solve to a relative CG tolerance of
$3\times10^{-11}$. The reference uses transverse piecewise polynomials
of degree $16$ and $56$ nonconstant axial cosines. Comparisons with a
degree-$13$ solution with $44$ cosines and an independent discretization
using axial finite elements and transverse Legendre antiderivatives give
relative differences below $2.67\times10^{-5}$ in the quantities in
\eqref{eq:globaljoint}.

\begin{table}[htbp]
\centering\footnotesize
\caption{Rotating Gaussian sources. Direct and dimensionwise (Dim.) columns report median two-load times in ms, including checks and point evaluation. The errors, CG counts for $f_1/f_2$, time range (ms), and peak resident set size (RSS, MiB) use dimensionwise quadrature.}\label{tab:twoloadcost}
\setlength{\tabcolsep}{3.0pt}
\begin{tabular}{@{}clrrrrrrr@{}}
\toprule
$\eps$ & Basis & $N$ & $10^3J_\Omega$ & CG & Direct & Dim. & Range & RSS\\
\midrule
$10^{-4}$ & Corrected sines          & 33792 & 2.10 & 5 / 5 & 291.6 & 147.2 & 143.2--149.3 & 147.8\\
          & Weighted polynomials        & 52800 & 2.29 & 6 / 6 & 492.9 & 256.7 & 252.1--316.6 & 158.9\\
          & Aligned $Q_7$ & 75625 & 1.98 & 6 / 6 & 225.4 & 168.6 & 161.2--182.9 & 170.5\\
\midrule
$10^{-8}$ & Corrected sines          & 33792 & 0.837 & 3 / 3 & 268.0 & 136.5 & 131.3--165.1 & 148.5\\
          & Weighted polynomials        & 52800 & 2.67 & 3 / 3 & 448.5 & 227.5 & 216.1--251.6 & 169.5\\
          & Aligned $Q_7$ & 75625 & 1.93 & 5 / 5 & 219.7 & 163.2 & 154.3--178.5 & 169.9\\
\bottomrule
\end{tabular}
\end{table}

All six initial spaces pass the checks in \Cref{tab:twoloadcost}.
The largest relative discrepancy between the two implementations at the
physical evaluation points is below $1.06\times10^{-13}$.
The overall speedup ranges from $1.34$ to $1.98$.
For corrected sines at $\eps=10^{-8}$, the two loads take $4.0$ instead
of $32.1$~ms to integrate, and $7.2$ instead of $107.6$~ms under
quadrature refinement. Error checks and point evaluation account for
$59.4$ and $43.8$~ms of the $136.5$~ms total. With dimensionwise
quadrature, corrected sines give the shortest total time for both values
of $\eps$. We use this background in \Cref{sec:tube}.

\subsection{The projected preconditioner with an endpoint constraint}\label{sec:pctest}
Take $(\beta,m)=(0.8,2)$ in \eqref{eq:multicurve} with the boundary
conditions of \Cref{sec:resolvedwall}. We prescribe
$u_1=\sin(\pi\tau)+\eps\cos(2\pi z)\sin(\pi x)$ to define $f_1$
and take $f_2=1+z(1-x)$. We use $C^3$ piecewise polynomials of degree
seven in both directions and impose $w(\tau,0)=0$. At level
$\ell=0,1,2$, subdivide each axis into $n=12\cdot2^\ell$ equal
intervals. Insert additional transverse nodes at distances
\[
 n^{-1}2^{-2^{1-\ell}i},\qquad i=1,\ldots,2^\ell L,\qquad
 L=\left\lceil \tfrac12\log_2\frac{1}{3\sqrt{\eps}}\right\rceil
\]
from each wall. We use the same $12$-point Gauss rule per interval for
the mean and the mass matrix in \eqref{eq:centered}. At each level
the trial space and stiffness action are fixed. The two preconditioners
differ only by the rank-one correction to the axial mass matrix.
We set the relative CG tolerance to $2\times10^{-11}$.

\begin{table}[htbp]
\centering\small
\caption{Preconditioning with an endpoint constraint. Counts refer to $f_1/f_2$. Times include both solves, checks of the macroscopic and microscopic residuals, and point evaluation.}\label{tab:projpaired}
\setlength{\tabcolsep}{5pt}
\begin{tabular}{@{}crrrrrr@{}}
\toprule
& & &\multicolumn{2}{c}{CG iterations}&\multicolumn{2}{c}{Total time (s)}\\
\cmidrule(lr){4-5}\cmidrule(l){6-7}
$\eps$ & $n$ & $N$ & $P_1$ & $\widehat P_1$ & $P_1$ & $\widehat P_1$\\
\midrule
$10^{-4}$  & 12 & 3848   & 39 / 77  & 12 / 13 & 0.089 & 0.029\\
           & 24 & 14600  & 49 / 134 & 12 / 13 & 0.657 & 0.142\\
           & 48 & 56840  & 63 / 221 & 12 / 13 & 4.697 & 0.525\\
\midrule
$10^{-12}$ & 12 & 6760   & 12 / 64  & 12 / 13 & 0.134 & 0.057\\
           & 24 & 25800  & 12 / 110 & 12 / 13 & 0.929 & 0.270\\
           & 48 & 100744 & 15 / 165 & 12 / 13 & 5.501 & 0.941\\
\bottomrule
\end{tabular}
\end{table}

For $f_2$, refinement increases the unprojected iteration count from
$77$ to $221$ at $\eps=10^{-4}$ and from $64$ to $165$ at
$\eps=10^{-12}$ (\Cref{tab:projpaired}). The projected solver takes
$12$ iterations for $f_1$ and $13$ for $f_2$ at every level.
At $\eps=10^{-12}$ and $N=100744$, projection reduces the two-load
time from $5.501$ to $0.941$~s, a speedup of $5.85$. Relative residuals
before and after elimination are below $2\times10^{-11}$ for both
methods. \Cref{thm:degrowth} predicts the behavior of the condition
number. The iteration count for each load also depends on the spectral
distribution of the initial error.
\FloatBarrier

\subsection{Localized heating in a three-dimensional open flux tube}\label{sec:tube}

We return to the equal-power experiment of \Cref{sec:tubeheat}.
Take the shear of \Cref{sec:axiscost}, $\chi_\perp=1$, and $a=0.8$ in \eqref{eq:tubesources}.
For $Y=s-1/2$ we use the rational profile $P$ in \eqref{eq:stripdata} and set
\[
 \begin{aligned}
 H(t,s)&=16t(1-t)s(1-s)\,P\big((t-C(Y))/h\big),\\
 C(Y)&=0.49+0.26Y-0.55Y^2,\qquad h=0.036 .
 \end{aligned}
\]
The algorithm knows the axial modulation, the boundary factor, and the polynomial degree of the centerline.
It estimates the coefficients of $C$ and the width $h$ from upstream heating alone.

\subsubsection{One trial space for both heating profiles}\label{sec:tubecase}
Each transverse axis has $14$ sines and the four corrections in \eqref{eq:globalcorrections}.
The constant and $14$ cosines in the axial direction give a background dimension of $4860$.
Let $\mathcal R_+$ be the upstream weak residual, $E_{ij}=2\sin(i\pi t)\sin(j\pi s)$, and $K_{11}=\int_0^1\lambda^{-2}|Z'_1|^2\dd x$.
Testing with the first cosine mode gives the transverse field
\begin{equation}\label{eq:tubemark}
 d=\sum_{i,j=1}^{64}
 \frac{\mathcal R_+(Z_1E_{ij})}
 {K_{11}+\eps\pi^2(i^2+j^2)\int_0^1 Z_1^2\dd x}\,E_{ij}.
\end{equation}
The numerator includes all geometric couplings, while the denominator uses a separable reference energy.
We therefore use $d$ only to locate the band. The exact projection identity of \Cref{prop:correction} need not hold for this approximation.
If $\sqrt{K_{11}}\|d\|_\Sigma/\|p_{N,+}\|>0.005$, we sort all cells of a $12\times12$ grid by decreasing $\int_T d^2$ and mark cells until they contain at least $85\%$ of the mass.

In each marked row we fix $s$ at the row midpoint.
At $x=1/4$ we sample the upstream source in $t$ over the marked span extended by one cell on either side, using interior points spaced by $\Delta=1/384$.
Let $F_s(t)$ be the sampled source divided by $16t(1-t)s(1-s)$.
For the largest sample at $t_0$, put $L_\pm=\log(F_s(t_0\pm\Delta)/F_s(t_0))$.
We interpolate the log profile by a parabola through these three points and locate the two crossings $t_-,t_+$ of half the fitted peak height by linear interpolation of the samples.
This gives
\begin{equation}\label{eq:tubefit}
 \widehat t_s=t_0+\frac{\Delta(L_--L_+)}{2(L_-+L_+)},\qquad
 \widehat h_s=\frac{t_+-t_-}{2\sqrt{\log 2}} .
\end{equation}
We fit a quadratic $\widehat C$ to $(s-1/2,\widehat t_s)$ by least squares and take the median of the widths $\widehat h_s$.
The normal is parallel to $(1,-\widehat C'(Y))^\tr$.
For each of the three anisotropy ratios, we marked $34$ cells and evaluated the source at $1738$ additional points, obtaining
$\widehat C(Y)\approx0.4900+0.2600Y-0.5500Y^2$ and $\widehat h\approx0.03602$.

With $r=(t-\widehat C(Y))/\widehat h$, the transverse features are
\[
 16t(1-t)s(1-s)\exp\!\big(-((r-c)/w)^2\big).
\]
At $c=0$ we take $w=1,1/\sqrt2,\sqrt2,2,1/2$ in this order and then add the pair $(c,w)=(\pm1,1.25)$.
Pairing all seven profiles with the $15$ axial functions adds $105$ degrees of freedom in one batch.
The shear in \Cref{sec:axiscost} makes $\lambda^2$ a sum of cosines of orders $0,2,4,6,8$.
The corresponding primitive $\phi_\parallel$, up to an additive constant, uses orders $1,3,5,7,9$.
Both spaces thus contain $\phi_\parallel X$ for their respective transverse spaces $X$, as required in \eqref{eq:tubebounds} and \eqref{eq:gainX}.
\Cref{cor:movingsource} covers the parameter-dependent background corrections.
For the refitted columns we use the estimates at each fixed parameter value.

The upstream, downstream, and difference problems share the final space, operator, and preconditioner factorization.
We eliminate the macroscopic block in the physical system.
Here the axial cosines have zero mean, so the macroscopic projection vanishes in the continuous reference energy.
The relevant solver feature in this test is the retained coupling between background and new functions.

\subsubsection{Heating location and parallel heat flux}\label{sec:tuberesults}
\begin{figure}[htbp]
\centering
\begingroup
\definecolor{ink}{HTML}{13354D}
\definecolor{sea}{HTML}{00766D}
\definecolor{ember}{HTML}{B04A1F}
\definecolor{pale}{HTML}{B6DBD8}
\definecolor{ash}{HTML}{BFCED4}
\pgfplotstableread{
t up down qpair qinit qref
0.0800 0.001111597809 0.001111597291 7.233452324e-07 0.01711610052 9.539905721e-08
0.0905 0.001260285664 0.001260285081 -1.084212578e-06 0.005283973228 1.323717863e-07
0.1010 0.001410101279 0.001410100629 -2.405899737e-06 -0.008211947096 1.813327041e-07
0.1115 0.001561209565 0.001561208847 -2.728339517e-06 -0.01911801594 2.463278833e-07
0.1220 0.001713753252 0.001713752465 -1.919440513e-06 -0.02428446687 3.328323036e-07
0.1325 0.001867849574 0.001867848716 -2.424825082e-07 -0.02236209842 4.483258984e-07
0.1430 0.002023593396 0.002023592464 1.754159416e-06 -0.01399576968 6.031607483e-07
0.1535 0.002181065607 0.002181064602 3.433597422e-06 -0.001529082811 8.116820905e-07
0.1640 0.002340344519 0.002340343439 4.293646057e-06 0.01167138608 1.093937706e-06
0.1745 0.002501517433 0.002501516278 4.150175699e-06 0.02209519884 1.478426535e-06
0.1850 0.002664689672 0.002664688443 3.224416354e-06 0.02696252649 2.00408936e-06
0.1955 0.00282998905 0.002829987747 2.103904195e-06 0.02489794842 2.730397556e-06
0.2060 0.00299756492 0.002997563545 1.582925239e-06 0.01625875322 3.73975269e-06
0.2165 0.00316758223 0.003167580783 2.426682991e-06 0.003052114146 5.154219276e-06
0.2270 0.003340212131 0.003340210611 5.134763294e-06 -0.01153389397 7.154566681e-06
0.2375 0.003515621359 0.003515619766 9.795347098e-06 -0.02387706502 1.001177033e-05
0.2480 0.003693962712 0.003693961044 1.611629418e-05 -0.0307778822 1.41334528e-05
0.2585 0.003875368359 0.003875366615 2.369114066e-05 -0.03023512275 2.01513655e-05
0.2690 0.004059946871 0.004059945048 3.251066075e-05 -0.02196573995 2.904004793e-05
0.2795 0.004247783842 0.004247781937 4.367260938e-05 -0.007547863427 4.234889637e-05
0.2900 0.004438945438 0.004438943449 6.018831938e-05 0.009855343301 6.255436785e-05
0.3005 0.004633484256 0.004633482181 8.776077312e-05 0.02614490382 9.370397497e-05
0.3110 0.004831447607 0.004831445442 0.0001354684358 0.03718246841 0.0001425092432
0.3215 0.005032888952 0.005032886698 0.0002165527152 0.03975306211 0.0002203259293
0.3320 0.005237882654 0.005237880312 0.0003502107078 0.03239418762 0.0003466992746
0.3425 0.005446538961 0.005446536535 0.000566771192 0.0159123949 0.0005560489355
0.3530 0.005659010319 0.005659007815 0.0009210342737 -0.006534240826 0.0009098546842
0.3635 0.005875474823 0.00587547225 0.001521270787 -0.02982669919 0.001520591713
0.3740 0.006096084114 0.006096081478 0.002583068699 -0.04769575201 0.002597900391
0.3845 0.00632087535 0.006320872647 0.00451946991 -0.05381664026 0.004536906069
0.3950 0.00654966154 0.006549658751 0.008095286638 -0.04299290135 0.008092994704
0.4055 0.006781905992 0.006781903088 0.01472904316 -0.01221216534 0.01470782933
0.4160 0.007016530734 0.00701652769 0.02709961978 0.03862498527 0.0270963458
0.4265 0.007251519872 0.00725151669 0.05013127303 0.1064463227 0.05015418961
0.4370 0.007483140042 0.007483136771 0.09193347965 0.1852799597 0.09192969774
0.4475 0.007704731166 0.007704727907 0.1632771694 0.2670231636 0.1632511725
0.4580 0.007905316251 0.007905313142 0.2724581855 0.3425856276 0.2724715969
0.4685 0.008068681625 0.008068678842 0.4115898014 0.403218378 0.4115919214
0.4790 0.008174647195 0.00817464499 0.540815417 0.4418070841 0.5408030902
0.4895 0.008204956309 0.008204955014 0.5986803243 0.4539156545 0.598702814
0.5000 0.00815189502 0.008151894947 0.5512074594 0.4384107965 0.5511977501
0.5105 0.008022674653 0.0080226759 0.4266315324 0.3975719625 0.426630218
0.5210 0.007835717154 0.007835719543 0.2861906849 0.3366799718 0.2862082542
0.5315 0.007612034502 0.007612037682 0.1731391172 0.2631653699 0.1731170437
0.5420 0.007368784107 0.007368787708 0.09809672324 0.1854686777 0.09809037766
0.5525 0.007117611322 0.007117615061 0.05368891495 0.1118070385 0.0537132589
0.5630 0.00686550944 0.006865513146 0.02907672415 0.04904892103 0.02907661238
0.5735 0.006616294464 0.006616298066 0.01581985187 0.001870630479 0.01579711961
0.5840 0.006371929149 0.00637193263 0.008701531804 -0.02768811987 0.008694735283
0.5945 0.006133386662 0.006133390028 0.004859413171 -0.04022608008 0.004874240124
0.6050 0.005901083083 0.005901086342 0.002775948142 -0.03857336552 0.002790602433
0.6155 0.00567507587 0.005675079021 0.00163313533 -0.02707555468 0.001633324804
0.6260 0.005455191946 0.005455194984 0.0009878445496 -0.01071401363 0.000977223128
0.6365 0.005241145523 0.005241148442 0.0006075740704 0.005776024715 0.0005973180991
0.6470 0.005032636232 0.005032639025 0.0003752407102 0.01864108952 0.0003725862421
0.6575 0.004829406248 0.004829408914 0.0002318266856 0.02558844445 0.0002368957828
0.6680 0.004631253827 0.004631256367 0.0001449718211 0.02595277039 0.0001533617306
0.6785 0.004438018228 0.004438020649 9.426931763e-05 0.02055513606 0.0001009418988
0.6890 0.004249555082 0.004249557393 6.550324088e-05 0.01131319949 6.747388958e-05
0.6995 0.004065715492 0.004065717699 4.871213616e-05 0.000700650134 4.574905688e-05
0.7100 0.003886334256 0.003886336366 3.744741085e-05 -0.00882827086 3.142960921e-05
0.7205 0.003711227003 0.003711229021 2.81779334e-05 -0.01533831442 2.185437177e-05
0.7310 0.003540193555 0.003540195483 1.957107392e-05 -0.01775096975 1.536616126e-05
0.7415 0.003373024491 0.003373026329 1.16874611e-05 -0.01597326009 1.091395792e-05
0.7520 0.003209508531 0.003209510281 5.212086876e-06 -0.01081448761 7.824404752e-06
0.7625 0.003049439162 0.003049440822 8.372268839e-07 -0.003728524755 5.656378485e-06
0.7730 0.002892619581 0.00289262115 -1.130393875e-06 0.00355076473 4.120570774e-06
0.7835 0.002738865547 0.002738867027 -9.190477275e-07 0.009398851756 3.022107549e-06
0.7940 0.00258800606 0.002588007452 7.717387034e-07 0.01263482576 2.229845373e-06
0.8045 0.002439882107 0.002439883414 2.981573479e-06 0.01273818408 1.653961208e-06
0.8150 0.002294343946 0.002294345171 4.761434702e-06 0.009913480362 1.232327196e-06
0.8255 0.002151247603 0.002151248751 5.423979398e-06 0.005000356314 9.212182474e-07
0.8360 0.002010451313 0.002010452387 4.706019925e-06 -0.0007433638065 6.907540424e-07
0.8465 0.001871812592 0.001871813595 2.806670187e-06 -0.005935124627 5.188053721e-07
0.8570 0.001735186468 0.001735187401 2.986585215e-07 -0.009375523801 3.899157139e-07
0.8675 0.001600425067 0.00160042593 -2.058327302e-06 -0.01030897358 2.928669333e-07
0.8780 0.001467378487 0.00146737928 -3.550781551e-06 -0.008586976701 2.195052155e-07
0.8885 0.001335896574 0.001335897296 -3.729649838e-06 -0.00470336445 1.638671429e-07
0.8990 0.001205831045 0.001205831695 -2.556476419e-06 0.0003057454826 1.215475395e-07
0.9095 0.001077037338 0.001077037916 -4.367182197e-07 0.005081548142 8.928536765e-08
0.9200 0.0009493757118 0.0009493762172 1.875425301e-06 0.008247218997 6.465763672e-08
}\tubedata
\pgfplotsset{tubeaxis/.style={
width=4.88cm,height=4.30cm,scale only axis,
axis line style={ink!65},tick align=outside,tick style={ink!65},
tick label style={font=\small,text=ink},label style={font=\small,text=ink},
grid=major,major grid style={ash!55,thin},xlabel={$t$},
xmin=0,xmax=1,xtick={0,.25,.5,.75,1},xticklabels={$0$,$0.25$,$0.5$,$0.75$,$1$},
legend style={draw=none,fill=none,font=\footnotesize,text=ink,
at={(.5,-.30)},anchor=north,legend cell align=left,
column sep=2pt,/tikz/every even column/.append style={column sep=3pt}},
legend image post style={xscale=.73},
axis on top}}

\begin{lrbox}{\tubeimage}%
\begin{tikzpicture}[text=ink]
\node[font=\normalsize\bfseries] at (2.15,4.83) {(a)\quad Marked cells and centerline};
\node[font=\normalsize\bfseries] at (8.65,4.83) {(b)\quad Temperature rise};
\node[font=\normalsize\bfseries] at (15.15,4.83) {(c)\quad Parallel heat flux difference};
\begin{axis}[tubeaxis,at={(0,0)},anchor=south west,width=4.30cm,ymin=0,ymax=1,
ytick={0,.25,.5,.75,1},yticklabels={$0$,$0.25$,$0.5$,$0.75$,$1$},
ylabel={$s$},grid=none,legend columns=2]
\fill[pale] (axis cs:{3/12},{1/12}) rectangle (axis cs:{4/12},{2/12});
\fill[pale] (axis cs:{3/12},{2/12}) rectangle (axis cs:{4/12},{3/12});
\fill[pale] (axis cs:{3/12},{3/12}) rectangle (axis cs:{4/12},{4/12});
\fill[pale] (axis cs:{3/12},{5/12}) rectangle (axis cs:{4/12},{6/12});
\fill[pale] (axis cs:{4/12},{1/12}) rectangle (axis cs:{5/12},{2/12});
\fill[pale] (axis cs:{4/12},{2/12}) rectangle (axis cs:{5/12},{3/12});
\fill[pale] (axis cs:{4/12},{3/12}) rectangle (axis cs:{5/12},{4/12});
\fill[pale] (axis cs:{4/12},{4/12}) rectangle (axis cs:{5/12},{5/12});
\fill[pale] (axis cs:{4/12},{5/12}) rectangle (axis cs:{5/12},{6/12});
\fill[pale] (axis cs:{4/12},{6/12}) rectangle (axis cs:{5/12},{7/12});
\fill[pale] (axis cs:{4/12},{7/12}) rectangle (axis cs:{5/12},{8/12});
\fill[pale] (axis cs:{5/12},{2/12}) rectangle (axis cs:{6/12},{3/12});
\fill[pale] (axis cs:{5/12},{3/12}) rectangle (axis cs:{6/12},{4/12});
\fill[pale] (axis cs:{5/12},{4/12}) rectangle (axis cs:{6/12},{5/12});
\fill[pale] (axis cs:{5/12},{5/12}) rectangle (axis cs:{6/12},{6/12});
\fill[pale] (axis cs:{5/12},{6/12}) rectangle (axis cs:{6/12},{7/12});
\fill[pale] (axis cs:{5/12},{7/12}) rectangle (axis cs:{6/12},{8/12});
\fill[pale] (axis cs:{5/12},{8/12}) rectangle (axis cs:{6/12},{9/12});
\fill[pale] (axis cs:{5/12},{9/12}) rectangle (axis cs:{6/12},{10/12});
\fill[pale] (axis cs:{5/12},{10/12}) rectangle (axis cs:{6/12},{11/12});
\fill[pale] (axis cs:{6/12},{3/12}) rectangle (axis cs:{7/12},{4/12});
\fill[pale] (axis cs:{6/12},{4/12}) rectangle (axis cs:{7/12},{5/12});
\fill[pale] (axis cs:{6/12},{5/12}) rectangle (axis cs:{7/12},{6/12});
\fill[pale] (axis cs:{6/12},{6/12}) rectangle (axis cs:{7/12},{7/12});
\fill[pale] (axis cs:{6/12},{7/12}) rectangle (axis cs:{7/12},{8/12});
\fill[pale] (axis cs:{6/12},{8/12}) rectangle (axis cs:{7/12},{9/12});
\fill[pale] (axis cs:{6/12},{9/12}) rectangle (axis cs:{7/12},{10/12});
\fill[pale] (axis cs:{6/12},{10/12}) rectangle (axis cs:{7/12},{11/12});
\fill[pale] (axis cs:{7/12},{5/12}) rectangle (axis cs:{8/12},{6/12});
\fill[pale] (axis cs:{7/12},{6/12}) rectangle (axis cs:{8/12},{7/12});
\fill[pale] (axis cs:{7/12},{7/12}) rectangle (axis cs:{8/12},{8/12});
\fill[pale] (axis cs:{7/12},{8/12}) rectangle (axis cs:{8/12},{9/12});
\fill[pale] (axis cs:{7/12},{9/12}) rectangle (axis cs:{8/12},{10/12});
\fill[pale] (axis cs:{8/12},{7/12}) rectangle (axis cs:{9/12},{8/12});
\pgfplotsinvokeforeach{1,...,11}{
\draw[ash!80,thin] (axis cs:0,{#1/12})--(axis cs:1,{#1/12});
\draw[ash!80,thin] (axis cs:{#1/12},0)--(axis cs:{#1/12},1);}
\draw[ink,dashed,line width=.7pt] (axis cs:.08,.5)--(axis cs:.92,.5);
\addlegendimage{area legend,fill=pale,draw=sea!60}
\addlegendentry{Marked}
\addplot[ember,line width=1.4pt,domain=0:1,samples=81] ({0.48999994+0.26000023*(x-.5)-0.54999991*(x-.5)^2},x);
\addlegendentry{Fit}
\end{axis}
\begin{axis}[tubeaxis,at={(6.21cm,0cm)},anchor=south west,ylabel={$u_\pm$},
scaled y ticks=false,ytick={0,.002,.004,.006,.008},yticklabels={$0$,$0.002$,$0.004$,$0.006$,$0.008$},
ymin=0,ymax=.0089,legend columns=2]
\addplot[sea,no marks,line width=1.5pt] table[x=t,y=up]{\tubedata};
\addlegendentry{Upstream}
\addplot[ember,only marks,mark=o,mark repeat=4,mark size=1.9pt,mark options={line width=.75pt}] table[x=t,y=down]{\tubedata};
\addlegendentry{Downstream}
\end{axis}
\begin{axis}[tubeaxis,at={(12.71cm,0cm)},anchor=south west,ylabel={$\Delta Q_\parallel$},
ymin=-.08,ymax=.65,ytick={0,.2,.4,.6},legend columns=3]
\addplot[ember,dashed,line width=1pt,no marks] table[x=t,y=qinit]{\tubedata};
\addlegendentry{Initial}
\addplot[sea,no marks,line width=1.35pt] table[x=t,y=qpair]{\tubedata};
\addlegendentry{Enriched}
\addplot[ink,only marks,mark=o,mark size=1.5pt,mark repeat=3,mark options={line width=.62pt}] table[x=t,y=qref]{\tubedata};
\addlegendentry{Reference}
\end{axis}
\end{tikzpicture}%
\end{lrbox}
\resizebox{.995\linewidth}{!}{\usebox{\tubeimage}}
\endgroup
\caption{Heating band and flux reconstruction in the open tube at $\eps=10^{-6}$.
The dashed line in (a) marks $s=1/2$. Panels (b) and (c) use $81$ equally spaced samples at $x=s=1/2$. The flux difference is upstream minus downstream.}\label{fig:tubeline}
\end{figure}
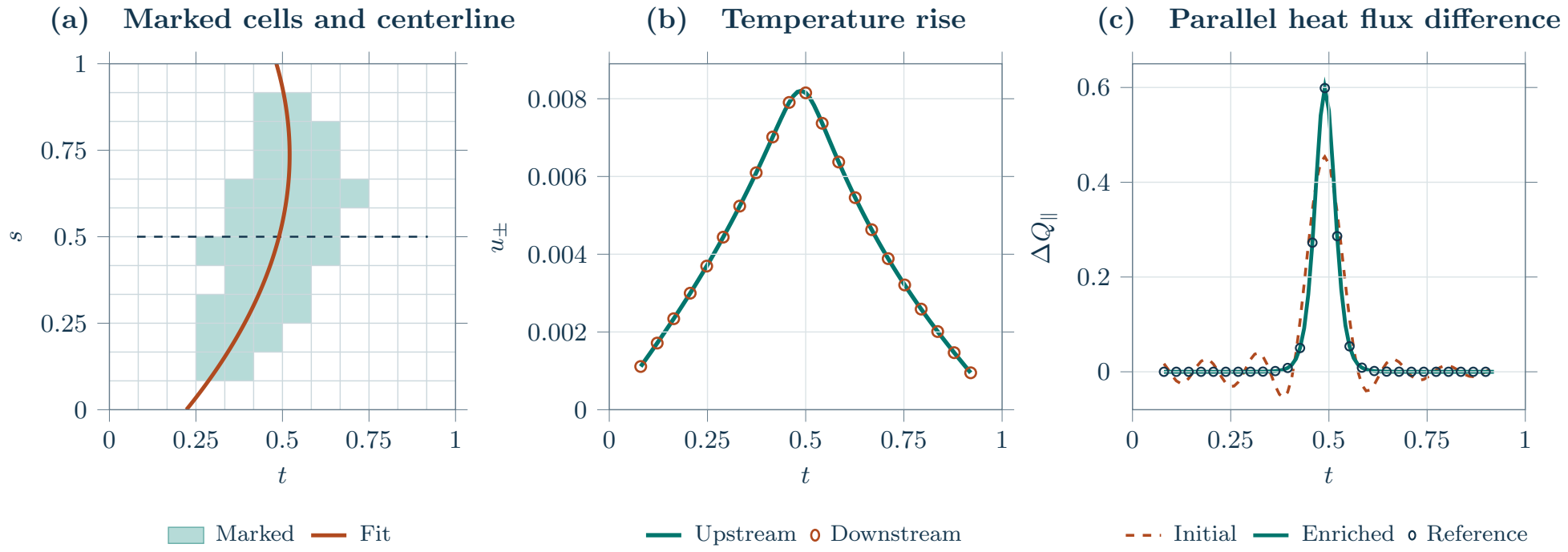

At $\eps=10^{-6}$ the two temperature curves almost coincide, whereas the parallel heat flux difference peaks sharply inside the band (\Cref{fig:tubeline}).
The background relative error is only $0.373\%$ for the upstream temperature rise but $28.25\%$ for the parallel heat flux difference.
With $105$ additional neural degrees of freedom, the relative discrepancy in the latter quantity falls to approximately $0.0069\%$ against a high-order reference solution.

Let $\Delta u_N=u_{N,+}-u_{N,-}$ and $Q_{\eps,N}=-\chi_\perp(p_{N,+}-p_{N,-})$.
In \Cref{tab:tubephysics} the ratio $\|\Delta u_N\|_{H^1}/\eps$ stabilizes, and $\|Q_{\eps,N}\|$ approaches $\|Q_*\|\approx0.06168$.
The discrepancy from $Q_*$ includes the effect of finite $\eps$.
At $\eps=10^{-8}$, numerical evaluation of \eqref{eq:tubecert} gives an estimated upper bound of $0.102\%$ for the relative error with respect to $Q_\eps$.

\begin{table}[htbp]\centering\small
\caption{Equal-power heating in a sheared tube. The last column reports the larger relative imbalance between deposited power and net outward heat flow through the wall for the two sources.}
\label{tab:tubephysics}
\setlength{\tabcolsep}{4pt}
\begin{tabular}{@{}crrrrr@{}}
\toprule
$\eps$ & $\|\Delta u_N\|/\|u_{N,+}\|$ & $\|\Delta u_N\|_{H^1}/\eps$ & $\|Q_{\eps,N}\|$ & $\|Q_{\eps,N}-Q_*\|/\|Q_*\|$ & Imbalance\\
\midrule
$10^{-4}$ & $\EE{6.85}{-4}$ & 0.612 & 0.06106 & $\EE{1.81}{-2}$ & $\EE{1.09}{-3}$\\
$10^{-6}$ & $\EE{6.92}{-6}$ & 0.633 & 0.06167 & $\EE{2.03}{-4}$ & $\EE{1.06}{-3}$\\
$10^{-8}$ & $\EE{6.92}{-8}$ & 0.633 & 0.06168 & $\EE{6.61}{-5}$ & $\EE{1.06}{-3}$\\
\bottomrule
\end{tabular}
\end{table}

\subsubsection{Joint accuracy and total cost}\label{sec:tubecost}
For each heating profile we measure relative errors in the temperature rise, parallel and transverse heat fluxes, total heat flux, and energy norm.
We also measure relative errors in the differences of temperature, parallel heat flux, and total heat flux.
All errors except the energy errors use the physical $L^2$ norm.
We denote the largest of the $13$ errors by $J_{\mathrm{tube}}$ and evaluate it only after the computation.

We compare a single local enrichment with a prescribed refinement to $44$ functions per transverse axis.
We also test a narrower oblique band with $C(Y)=0.53-0.45Y$ and $h=0.028$.
For quadrature we split each transverse axis at the sixths and at a distance $12\sqrt\eps/\pi$ from each endpoint.
The numbers of Gauss points in the axial direction, a wall interval, and an interior interval are $(36,18,20)$ and $(52,26,32)$ for assembly and verification, respectively.
The independent reference solutions use continuous piecewise polynomials of degree $20$ with $28$ nonconstant axial modes for the curved band and degree $24$ with $32$ modes for the oblique band.
The joint relative discrepancies against checks of degrees $16$ and $20$ are below $9.1\times10^{-5}$ for the curved band and approximately $1.5\times10^{-4}$ for the oblique band.

\begin{table}[htbp]\centering\small
\caption{Joint errors and total time in the open tube. The initial, locally enriched, and refined spaces have dimensions $4860$, $4965$, and $29040$, respectively. Times include localization where applicable, assembly, preconditioning, solves, quadrature checks, and point evaluation.}
\label{tab:tubecost}
\begin{tabular}{@{}lcrrrrr@{}}
\toprule
& &\multicolumn{3}{c}{$J_{\mathrm{tube}}$ (\%)}&\multicolumn{2}{c}{Total time (ms)}\\
\cmidrule(lr){3-5}\cmidrule(l){6-7}
Band & $\eps$ & Initial & Enriched & Refined & Enriched & Refined\\
\midrule
Curved ($h=0.036$) & $10^{-4}$ & 26.97 & 0.719 & 0.585 & 233.6 & 378.0\\
 & $10^{-6}$ & 28.25 & 0.621 & 0.731 & 215.2 & 340.2\\
 & $10^{-8}$ & 28.28 & 0.614 & 0.734 & 198.8 & 303.4\\
\midrule
Oblique ($h=0.028$) & $10^{-6}$ & 40.19 & \textbf{0.268} & 2.970 & --- & ---\\
\bottomrule
\end{tabular}
\end{table}

For the curved band both paths meet the $1\%$ target, and background refinement costs $1.53$--$1.62$ times as much as local enrichment (\Cref{tab:tubecost}).
At $\eps=10^{-6}$ marking and fitting take about $1.6$~ms, while the refined quadrature check, including reassembly, solution, and evaluation, takes $129.3$~ms of the $215.2$~ms total.
In the enriched space at $\eps=10^{-6}$, dimensionwise evaluation with cross moments reduces the median time per stiffness action from $26.94$ to $0.592$~ms (a speedup of $45.5$) compared with full-grid direct quadrature.
The coupled reference inverse reduces the upstream CG iteration count from $9$ (unpreconditioned) to $4$.
For the narrower band the refined background misses the target at the tested dimension, so we report errors only.

\subsubsection{Convergence of the weighted heat flux functional}\label{sec:goalrates}
For the curved band at $\eps=10^{-6}$ we solve the scaled difference problem directly.
The source and geometry determine $Q_*$ in \eqref{eq:tubetarget}. We use it only as an integration weight.
For a high-order solution $z_{\mathrm r}$ at the same $\eps$, let $Q_{\mathrm r}=-Dz_{\mathrm r}$ and compute
\[
 E_b=\frac{\|z_{\mathrm r}-z_{\eps,N}\|_{b_\eps}}{\sqrt{\mathcal F(Q_{\mathrm r})}},\qquad
 E_{\mathcal F}=\frac{(Q_{\mathrm r}-Q_{\eps,N},Q_*)}{\mathcal F(Q_{\mathrm r})}.
\]
We integrate the gradient error and the signed flux discrepancy separately.
In the order used in \Cref{sec:tubecost}, the Gauss point counts for trial assembly, reference assembly, and error integration are $(80,36,42)$, $(100,46,52)$, and $(98,42,46)$, respectively.
The reference uses degree $28$ on each of the eight transverse intervals and $36$ nonconstant axial modes.
Changing to degree $24$ and $32$ modes changes the solution in the energy norm and the functional by relative amounts $5.07\times10^{-7}$ and $2.58\times10^{-13}$.

The first sequence has $m-4$ sines and four corrections per transverse axis and $L+1$ axial functions including the constant. Its dimension is $m^2(L+1)$, with
\[
 (m,L)=(8,6),(12,10),(18,14),(26,18),(36,22),(48,26).
\]
The second sequence fixes $(m,L)=(18,14)$ and locates the band once.
We add the five centered profiles of \Cref{sec:tubecase} successively and the two shifted profiles together, with $15$ new functions per profile.
Both sequences are nested. The first space in the first sequence lacks the full primitive $\phi_\parallel$, which is unnecessary for the Galerkin identity in \Cref{prop:goal}.

\begin{figure}[!htb]\centering
\includegraphics[width=.99\linewidth]{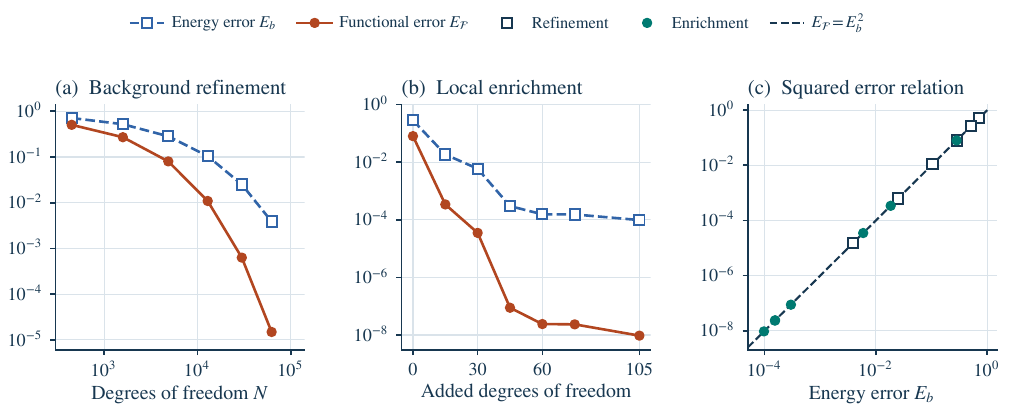}
\caption{Energy error and weighted heat flux error for the curved band. Panels (a) and (b) show the two refinement paths. Panel (c) tests the square relation \eqref{eq:goalerror} using independently integrated errors.}\label{fig:goalrates}
\end{figure}

For background refinement the successive observed orders in dimension are $0.25,0.54,1.03,1.69,2.54$ in energy and $0.49,1.09,2.05,3.39,5.09$ for the functional (\Cref{fig:goalrates}).
As local enrichment increases the dimension from $4860$ to $4965$, $E_b$ falls from $0.283$ to $9.74\times10^{-5}$ and $E_{\mathcal F}$ from $7.99\times10^{-2}$ to $9.48\times10^{-9}$.
Both paths satisfy $|E_{\mathcal F}/E_b^2-1|<2.0\times10^{-6}$.
For all $11$ nested pairs, the functional increments are positive and agree with the squared energy norm of the solution increments in \eqref{eq:goalgain} to relative error below $1.35\times10^{-7}$.
The latter check requires no reference solution.
\FloatBarrier

\subsection{Equilibrium preservation in the three-dimensional NIMROD test}\label{sec:nimperiodic}

We use the three-dimensional test of \cite[Section 5.3]{wimmeropen}, based on the two-dimensional benchmark in \cite{gunter,sovinec}.
On $(0,1)^2\times(0,5)$, solve \eqref{eq:heat} with periodicity in $z$ and zero temperature on the lateral boundary.
Set $\chi_\perp=1$, $R=\chi_\parallel/\chi_\perp=\eps^{-1}$, and
\begin{equation}\label{eq:nimtest}
 \begin{aligned}
 \psi&=\sin(\pi x)\sin(\pi y),\qquad
 \boldsymbol B=(-\partial_y\psi,\partial_x\psi,5)^\tr,\\
 T(0)&=\psi,\qquad S=2\pi^2\psi .
 \end{aligned}
\end{equation}
Since $D\psi=0$ and $-\Delta\psi=S$, the exact solution remains at $T=\psi$ with zero parallel heat flux.
This periodic test probes equilibrium preservation outside the open-line setting of \Cref{sec:model}.

The known magnetic surface label $\psi$ gives the kernel space
\[
 G_m=\Span\{\psi\exp[-8(\psi-j/(m-1))^2]:0\le j<m\}.
\]
We use \eqref{eq:stable} with $y=\psi$, $\sigma=8$, and the boundary factor $\chi(y)=y$.
With $\chi_{\mathrm b}=16x(1-x)y(1-y)$, we add the four functions $\chi_{\mathrm b}(2x-1)^{2i}(2y-1)^{2j}$ for $i,j=0,1$ and the $16$ periodic functions
\[
 \chi_{\mathrm b}\exp\!\left[-\frac{(x-x_k)^2+(y-y_k)^2}{2(0.18)^2}
       +\cos(2\pi z/5-2\pi k\alpha)-1\right].
\]
Here $\alpha=(\sqrt5-1)/2$, $k=4i+j$, $(x_k,y_k)=(i+1/2,j+1/2)/4$, and $0\le i,j<4$.
The resulting space $V_N$ has $N=m+20$ degrees of freedom.
We retain the full three-dimensional derivative, including the $z$ component.
We integrate on a $64^2\times24$ quadrature grid; refining the assembly and error grids to $90^2\times36$ and $118^2\times49$ changes $\overline e_T$ and $\overline e_Q$ by relative amounts below $1.2\times10^{-8}$ and $1.34\times10^{-5}$, respectively.

We compare two initial states, the $L^2$ projections of $\psi$ onto $V_N$ and onto $G_m$.
In both cases we advance in $V_N$ for $100$ implicit midpoint steps with $\Delta t=10^{-3}$, reusing the Cholesky factors of the macroscopic block and the microscopic Schur complement.
We average the norms at the last two steps to obtain a relative temperature error and an absolute parallel heat flux error,
\begin{equation}\label{eq:nimscore}
 \overline e_T=\frac12\sum_{n=99}^{100}\frac{\|T_N^n-\psi\|}{\|\psi\|},
 \qquad \overline e_Q=\frac12\sum_{n=99}^{100}\|RDT_N^n\|.
\end{equation}

\begin{figure}[!htb]\centering
\resizebox{.985\linewidth}{!}{%
\begingroup
\definecolor{nmid}{HTML}{6185AF}
\definecolor{nnavy}{HTML}{254E78}
\definecolor{nlight}{HTML}{8EA6B6}
\definecolor{nteal}{HTML}{00756E}
\definecolor{nrust}{HTML}{BE5027}
\pgfplotsset{nimaxis/.style={scale only axis,width=6.30cm,height=4.15cm,
  tick label style={font=\small,text=ink},title style={font=\bfseries\small,text=ink,yshift=1.5pt},
  axis line style={slate!80},axis on top=false,tick style={slate!70},
  axis lines=left,axis line style={-},xmin=2.5,xmax=9.55,
  xtick={3,6,9},xticklabels={$10^3$,$10^6$,$10^9$},
  xlabel={Anisotropy ratio $R$},xlabel style={font=\small,text=ink},
  minor tick length=0pt,ymajorgrids=true,
  grid style={slate!20,line width=.32pt},tick align=outside,
  every axis plot/.append style={line width=1.05pt,mark size=2.35pt},
  clip=false}}
\begin{tikzpicture}
\begin{semilogyaxis}[nimaxis,anchor=south west,at={(0,0)},title={(a) Relative temperature error $\overline e_T$},
  xmax=11.66,ymin=2e-6,ymax=.19,ytick={.00001,.0001,.001,.01,.1}]
\addplot[nlight,mark=triangle*,dashed] coordinates {(3,5.90535e-4)(6,1.01125e-3)(9,8.04651e-2)};
\addplot[nmid,mark=square*,densely dashed] coordinates {(3,1.24089e-4)(6,2.32415e-4)(9,8.24994e-3)};
\addplot[nnavy,mark=diamond*,dashed,mark size=3pt] coordinates {(3,2.65022e-5)(6,3.33842e-5)(9,6.71813e-4)};
\addplot[nteal,mark=*] coordinates {(3,6.56507e-6)(6,6.59008e-6)(9,6.59010e-6)};
\node[text=nnavy,fill=white,anchor=west,font=\footnotesize,inner sep=0.9pt] at (axis cs:9.32,8.04651e-2){DG $1/7$};
\node[text=nnavy,fill=white,anchor=west,font=\footnotesize,inner sep=0.9pt] at (axis cs:9.32,8.24994e-3){DG $1/14$};
\node[text=nnavy,fill=white,anchor=west,font=\footnotesize,inner sep=0.9pt] at (axis cs:9.32,6.71813e-4){DG $1/28$};
\node[text=nteal,anchor=west,font=\footnotesize,inner sep=1pt] at (axis cs:9.32,6.59e-6){$N=32$};
\end{semilogyaxis}
\begin{semilogyaxis}[nimaxis,anchor=south west,at={(8.05cm,0cm)},title={(b) Absolute parallel flux error $\overline e_Q$},
  ymin=2e-4,ymax=2.8e4,ytick={.001,.1,10,1000},yticklabels={$10^{-3}$,$10^{-1}$,$10^1$,$10^3$}]
\addplot[nrust,mark=square*,mark size=2.8pt,dashed] coordinates {(3,9.88283e-4)(6,3.91827)(9,3969.05)};
\addplot[nteal,mark=*,mark size=2.0pt] coordinates {(3,9.88284e-4)(6,2.04954e-3)(9,2.08671e-3)};
\node[text=nrust,anchor=south east,font=\footnotesize,inner sep=1pt] at (axis cs:8.92,4350){Project onto $V_N$};
\node[text=nteal,anchor=south,font=\footnotesize,inner sep=1pt] at (axis cs:6.55,2.65e-3){Project onto $G_m$};
\draw[slate!85,{Latex[length=1.6mm]}-{Latex[length=1.6mm]}] (axis cs:9,.004)--(axis cs:9,1820);
\node[text=ink,anchor=east,font=\footnotesize,inner sep=2.5pt] at (axis cs:9,1.2){Factor $1.90\times10^6$};
\end{semilogyaxis}
\end{tikzpicture}
\endgroup%
}
\caption{NIMROD equilibrium. (a) Temperature errors for upwind mixed DG at three mesh sizes (dashed, digitized from \cite[Figure 5.1]{wimmeropen}) and for the micro--macro space with initial projection onto $G_m$ (solid). (b) Parallel heat flux errors for the two initial projections at $N=32$.}\label{fig:nimthree}
\end{figure}
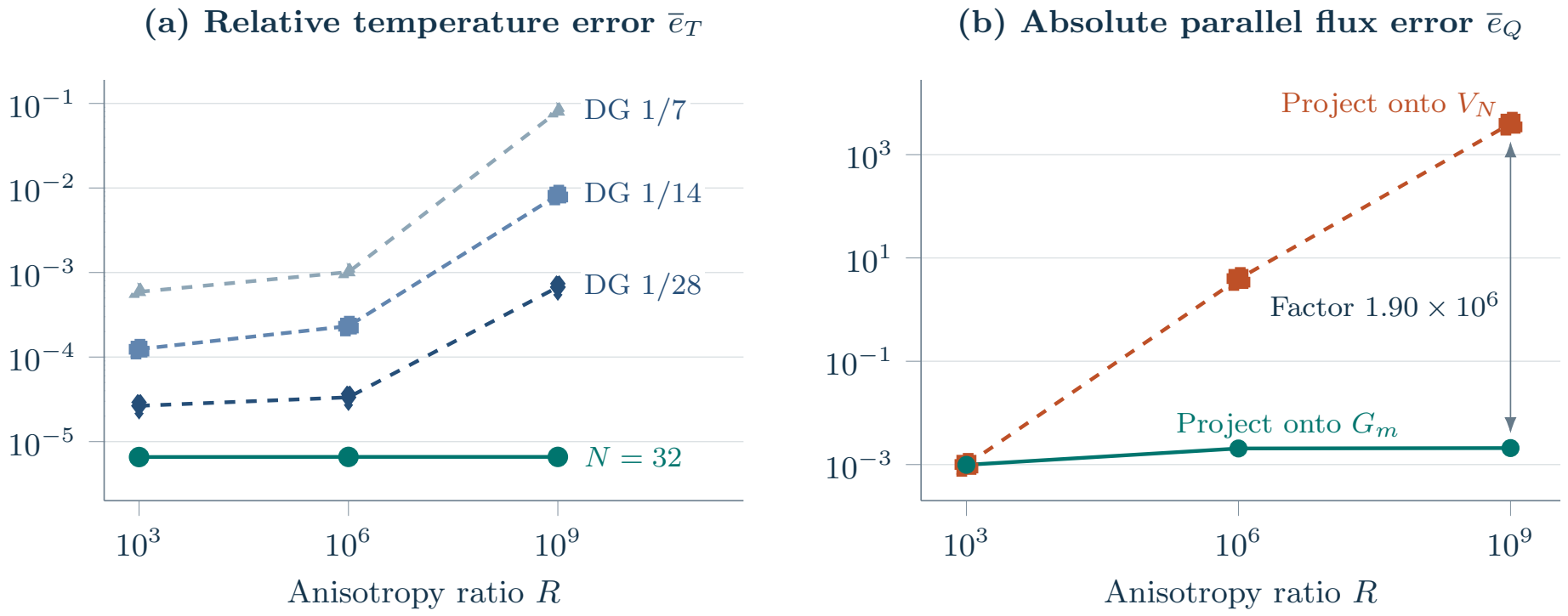

\begin{table}[!htb]\centering\small
\caption{Relative temperature error $\overline e_T$ in the periodic test. Both finite element results use $h=1/28$. The mixed DG values are digitized from \cite[Figure 5.1]{wimmeropen}. The continuous $P_2$ prism method uses the analytic field. The last four columns use initial projection onto $G_m$.}\label{tab:nimthree}
\setlength{\tabcolsep}{3pt}
\begin{adjustbox}{max width=\linewidth}
\begin{tabular}{@{}crrrrrr@{}}
\toprule
$R$ & Mixed DG & $P_2$ prisms & $N=24$ & $N=28$ & $N=32$ & $N=36$\\
\midrule
$10^3$ & $\EE{2.65}{-5}$ & $\EE{6.98}{-5}$ & $\EE{3.37}{-4}$ & $\EE{6.27}{-5}$ & $\EE{6.57}{-6}$ & $\EE{3.11}{-8}$\\
$10^6$ & $\EE{3.34}{-5}$ & $\EE{1.34}{-2}$ & $\EE{4.50}{-3}$ & $\EE{6.98}{-4}$ & $\EE{6.59}{-6}$ & $\EE{3.11}{-8}$\\
$10^9$ & $\EE{6.72}{-4}$ & $\EE{9.30}{-1}$ & $\EE{2.23}{-2}$ & $\EE{7.14}{-4}$ & $\EE{6.59}{-6}$ & $\EE{3.11}{-8}$\\
\bottomrule
\end{tabular}
\end{adjustbox}
\end{table}

At $N=32$ the temperature errors in \Cref{fig:nimthree,tab:nimthree} are smaller than the displayed DG values at all three anisotropy ratios.
The field representations differ. The mixed DG results in \cite{wimmeropen} use a second-order $H(\mathrm{div})$-conforming approximation of the magnetic field.
We use the analytic field and a magnetic surface label that coincides with the exact equilibrium.
Although $\psi$ is not itself a basis function, at $m=12$ and $R=10^9$ we obtain $\overline e_T\approx6.59\times10^{-6}$ with $0$, $16$, or $36$ local three-dimensional Gaussians.
The low-dimensional accuracy in this example comes primarily from the known magnetic surfaces.

At $R=10^9$ and $N=32$, projecting the initial state onto $G_m$ changes $\overline e_T$ only from $6.62\times10^{-6}$ to $6.59\times10^{-6}$.
Yet $\overline e_Q$ drops from $3.97\times10^3$ to $2.09\times10^{-3}$.
A small initial variation along the field is amplified by $R$.
For a stiff mode with decay rate $\mu$, the midpoint amplification factor $(1-\mu\Delta t/2)/(1+\mu\Delta t/2)$ approaches $-1$, so the mode alternates in sign with little damping \cite{apheat}.
Averaging the fields before taking the norm would conceal this error.
For the full-space projection the flux norm at the last midpoint is only $7.78\times10^{-4}$.

For timing we use the analytic magnetic field and full-space initial projection for both the continuous $P_2$ prism and micro--macro methods.
The prism meshes follow \cite[Appendix C]{wimmeropen} with a transverse perturbation of $0.06/7$ and have $1460$, $6052$, and $24644$ unknowns. We use a sparse direct solver for these meshes.
At $R=10^3$ the first tested spaces meeting $\overline e_T\le 10^{-3}$ have $6052$ and $24$ unknowns, respectively.
Their median times are $150.30$~ms over three runs and $20.66$~ms over five runs, including assembly, projection, factorization, time stepping, and independent error evaluation.
These timings concern the two implementations with the analytic field. The published DG data in \Cref{tab:nimthree} provide an accuracy comparison only.

\FloatBarrier
\Needspace{9\baselineskip}
\section{Conclusions}\label{sec:conclusion}

This paper has developed a flux-oriented micro--macro neural Galerkin method in field-line coordinates for strongly anisotropic diffusion.
We separated the parallel flux error into orthogonal contributions from microscopic approximation and transverse error transfer.
The analysis guided the construction of geometry-adapted wall modes and residual-based enrichment with nonseparable neural functions.
Dimensionwise quadrature and cross moments enabled efficient assembly of the new couplings.
The macroscopic gradient projection that governs error transfer also yielded a Schur complement preconditioner with spectral bounds independent of anisotropy and discretization size.
For a curved heating band, local enrichment reduced the total cost at the prescribed accuracy.

Our broader goal is to make neural discretizations as practical and reliable as adaptive finite element methods across a wide range of PDEs.
Inexpensive error estimates for quantities of interest could guide basis enrichment, quadrature refinement, and the choice of solver tolerances.
A key open question is whether neural trial spaces can slow the growth of computational cost with dimension at fixed accuracy.

\raggedbottom
\bibliographystyle{siamplain}
\bibliography{main}
\end{document}